\documentclass[11pt,a4paper]{article}

\usepackage[T1,OT1]{fontenc}
\usepackage[utf8]{inputenc}
\DeclareTextSymbolDefault{\guillemetleft}{T1}
\DeclareTextSymbolDefault{\guillemetright}{T1}
\usepackage[left=3cm,right=3cm,top=2.6cm,bottom=2.6cm]{geometry}
\usepackage{amsmath,amsfonts,amssymb,amsthm,stmaryrd}

\usepackage{enumitem}
\usepackage{tikz}

\usepackage[bottom]{footmisc}

\usepackage[pdfusetitle,
  bookmarks=true,
  bookmarksdepth=2]{hyperref}
\usepackage[nameinlink,capitalise,noabbrev]{cleveref}
\hypersetup{
  colorlinks=true,
  linkcolor=blue!70!black,
  citecolor=red!70!black,
  urlcolor=blue!50!black,
}

\definecolor{pslbleu}{HTML}{24388D}     
\definecolor{pslbleuvif}{HTML}{1C43B1}  
\definecolor{pslgris}{HTML}{E6E6E6}     

\newcommand{\pslfont}{\fontencoding{T1}\fontfamily{phv}\selectfont}

\newcommand{\pslsize}[1]{%
  \fontsize{#1bp}{\fpeval{1.3214*#1}bp}\selectfont}

\newcommand{\pslword}{%
  \frenchspacing
  \hyphenpenalty=10000 \exhyphenpenalty=10000
  \rightskip=0pt plus 40bp \parfillskip=0pt plus 1fil
  \tolerance=10000 \pretolerance=-1}

\newcommand{\pslbox}[5][]{%
  \node[anchor=north west, inner sep=0pt, outer sep=0pt,
        text width=#4bp, align=left, #1]
    at ([xshift=#2bp, yshift=-#3bp]current page.north west)
    {\pslfont\pslword #5};}

\newenvironment{pslpage}{%
  \clearpage
  \thispagestyle{empty}%
  \null
  \begin{tikzpicture}[remember picture, overlay]}{%
  \end{tikzpicture}%
  \clearpage}

\newcommand{\funnysubsection}[2]{
	\subsection[#1]{#1\hfill {\normalfont\normalsize\itshape #2}}
}

\newtheorem{proposition}{Proposition}[section]
\newtheorem{theorem}[proposition]{Theorem}

\newtheorem{definition}[proposition]{Definition}
\newtheorem{corollary}[proposition]{Corollary}
\newtheorem{lemma}[proposition]{Lemma}
\newtheorem{remark}[proposition]{Remark}
\numberwithin{equation}{section}
\newtheorem{example}[proposition]{Example}
\newtheorem{counterexample}[proposition]{Counterexample}
\crefname{counterexample}{Counterexample}{Counterexamples}

\newcommand{\N}{\mathbb{N}}
\newcommand{\C}{\mathbb{C}}
\newcommand{\R}{\mathbb{R}}

\newcommand{\dd}{\,\mathrm{d}}
\newcommand{\B}{\mathcal{B}}
\newcommand{\bb}{\mathfrak{b}}
\newcommand{\eval}{\textnormal{\textsc{e}}}
\newcommand{\ad}{\operatorname{ad}}
\newcommand{\Br}{\operatorname{Br}}
\newcommand{\vect}{\operatorname{span}}
\newcommand{\codim}{\operatorname{codim}}
\newcommand{\Lie}{\operatorname{Lie}}

\newcommand{\seed}{\operatorname{seed}}
\newcommand{\End}{\operatorname{End}}
\newcommand{\Fac}{\operatorname{Fac}}
\newcommand{\shuff}{\mathbin{\sqcup\!\sqcup}}
\newcommand{\id}{\operatorname{id}}
\newcommand{\bad}{\mathrm{bad}}
\newcommand{\good}{\mathrm{good}}
\newcommand{\abs}[1]{\lvert #1 \rvert}
\newcommand{\norm}[1]{\lVert #1 \rVert}
\newcommand{\intset}[1]{\llbracket #1 \rrbracket}

\title{Small-time local controllability of nonlinear ODEs}
\author{Frédéric Marbach}

\usepackage{etoolbox}
\usepackage{enumitem}

\newcommand{\DeclarePaper}[7]{%
  \csgdef{pubnum#1}{#2}%
  \csgdef{pubarx#1}{#3}%
  \csgdef{pubtit#1}{#4}%
  \csgdef{pubaut#1}{#5}%
  \csgdef{pubref#1}{#6}%
  \csgdef{pubbibaut#1}{#7}%
  \csgdef{pubpag#1}{}%
}

\newcommand{\Mpages}[2]{\csgdef{pubpag#1}{#2}}

\newcommand{\Mlabel}[1]{M\ifnum\csuse{pubnum#1}<10 0\fi\csuse{pubnum#1}}

\newcommand{\M}[2][]{%
  \ifcsundef{pubnum#2}
    {\textbf{[M??#2??]}}
    {%
      \ifstrempty{#1}
        {\hyperlink{pub:#2}{[\Mlabel{#2}]}}
        {\hyperlink{pub:#2}{[\Mlabel{#2}, #1]}}%
    }%
}

\newcommand{\Mfinalitem}[1]{%
  \bibitem[\Mlabel{#1}]{mypub:#1}%
  \hypertarget{pub:#1}{}%
  \csuse{pubbibaut#1}. %
  \ifcsempty{pubarx#1}
    {\csuse{pubtit#1}}
    {\href{https://arxiv.org/abs/\csuse{pubarx#1}}{\csuse{pubtit#1}}}%
  \ifcsempty{pubref#1}{}{. \emph{\csuse{pubref#1}}}%
}

\newlist{papers}{itemize}{1}
\setlist[papers]{label={}, align=left,
  leftmargin=3.4em, labelwidth=3.0em, labelsep=0.4em,
  parsep=0.2em,
  before=\raggedright}

\DeclarePaper{JDE}{4}{1705.07991}
  {Quadratic obstructions to STLC for scalar-input systems}
  {with K.\ Beauchard}
  {Journal of Differential Equations, 264(5):3704--3774, 2018}
  {Karine Beauchard, Frédéric Marbach}
\DeclarePaper{P1}{8}{2012.15653}
  {On expansions for nonlinear systems, error estimates and convergence issues}
  {with K.\ Beauchard and J.\ Le Borgne}
  {Comptes Rendus. Mathématique, 361:97--189, 2023}
  {Karine Beauchard, Jérémy Le Borgne, Frédéric Marbach}
\DeclarePaper{A1}{9}{2111.14398}
  {Growth of structure constants of free Lie algebras relative to Hall bases}
  {with K.\ Beauchard and J.\ Le Borgne}
  {Journal of Algebra, 612:281--378, 2022}
  {Karine Beauchard, Jérémy Le Borgne, Frédéric Marbach}
\DeclarePaper{P2}{11}{2205.14114}
  {A unified approach of obstructions to STLC for scalar-input systems}
  {with K.\ Beauchard}
  {Journal of Dynamical and Control Systems, 32, 2026}
  {Karine Beauchard, Frédéric Marbach}
\DeclarePaper{INT}{12}{2306.06668}
  {A family of interpolation inequalities involving products of low-order derivatives}
  {}
  {preprint, arXiv:2306.06668}
  {Frédéric Marbach}
\DeclarePaper{SPL}{13}{2407.02127}
  {Control theory and splitting methods}
  {with K.\ Beauchard and A.\ Busnot Laurent}
  {Mathematics of Computation (in revision)}
  {Karine Beauchard, Adrien Busnot Laurent, Frédéric Marbach}
\DeclarePaper{H1}{16}{2606.14500}
  {Local convergence of Sussmann's infinite product for analytic vector fields}
  {with J.\ Le Borgne}
  {preprint, arXiv:2606.14500}
  {Jérémy Le Borgne, Frédéric Marbach}
\DeclarePaper{G1}{17}{2607.06490}
  {Convergent realizations of Lie subalgebras}
  {with K.\ Beauchard and J.\ Le Borgne}
  {Journal of Lie Theory (to appear)}
  {Karine Beauchard, Jérémy Le Borgne, Frédéric Marbach}
\DeclarePaper{P2Q}{18}{2608.28582}
  {Some quartic control results for scalar-input systems}
  {with K.\ Beauchard}
  {preprint, arXiv:2608.28582}
  {Karine Beauchard, Frédéric Marbach}
\DeclarePaper{ODD}{19}{2609.04056}
  {Factor-parity Hall sets and controllability}
  {with K.\ Beauchard}
  {preprint, arXiv:2609.04056}
  {Karine Beauchard, Frédéric Marbach}

\DeclarePaper{PAR}{6}{1712.09790}
  {Unexpected quadratic behaviors for the STLC of scalar-input parabolic equations}
  {with K.\ Beauchard}
  {Journal de Mathématiques Pures et Appliquées, 136:22--91, 2020}
  {Karine Beauchard, Frédéric Marbach}
\DeclarePaper{PHA}{7}{1801.01860}
  {Controllability of the Navier--Stokes equation in a rectangle with a little help of a distributed phantom force}
  {with J.-M. Coron, F. Sueur and P. Zhang}
  {Annals of PDE, 5(17), 2019}
  {Jean-Michel Coron, Frédéric Marbach, Franck Sueur, Ping Zhang}
\DeclarePaper{SCH}{14}{2501.03882}
  {STLC of a Schrödinger equation: a negative and a positive quadratic result}
  {with K.\ Beauchard and T. Perrin}
  {Annales de l'Institut Fourier (to appear)}
  {Karine Beauchard, Frédéric Marbach, Thomas Perrin}
\DeclarePaper{TIM}{15}{2602.19272}
  {Time-iteration methods for controllability}
  {}
  {Annales de la Faculté des Sciences de Toulouse (to appear)}
  {Frédéric Marbach}

\DeclarePaper{IBL}{5}{1710.04510}
  {High frequency analysis of the unsteady Interactive Boundary Layer model}
  {with A.-L.\ Dalibard, H.\ Dietert and D.\ Gérard-Varet}
  {SIAM Journal on Mathematical Analysis, 50(4):4203--4245, 2018}
  {Anne-Laure Dalibard, Helge Dietert, David Gérard-Varet, Frédéric Marbach}
\DeclarePaper{FWB}{10}{2203.11067}
  {Linear and nonlinear parabolic forward-backward problems}
  {with A.-L.\ Dalibard and J.\ Rax}
  {Memoirs of the European Mathematical Society, vol.\ 25, 2026}
  {Anne-Laure Dalibard, Frédéric Marbach, Jean Rax}

\DeclarePaper{BURG}{1}{1301.2987}
  {Small-time global null controllability for a viscous Burgers' equation despite the presence of a boundary layer}
  {}
  {Journal de Mathématiques Pures et Appliquées, 102(2):364--384, 2014}
  {Frédéric Marbach}

\DeclarePaper{OBSBURG}{2}{1511.04995}
  {An obstruction to small-time local null controllability for a viscous Burgers' equation}
  {}
  {Annales Scientifiques de l'\'Ecole Normale Sup\'erieure, 51(5):1129--1177, 2018}
  {Frédéric Marbach}

\DeclarePaper{NS}{3}{1612.08087}
  {Small-time global exact controllability of the Navier--Stokes equation with Navier slip-with-friction boundary conditions}
  {with J.-M.\ Coron and F.\ Sueur}
  {Journal of the European Mathematical Society, 22(5):1625--1673, 2020}
  {Jean-Michel Coron, Frédéric Marbach, Franck Sueur}

\Mpages{BURG}{21}
\Mpages{OBSBURG}{52}
\Mpages{NS}{49}

\Mpages{JDE}{71}
\Mpages{P1}{94}   
\Mpages{A1}{98}  
\Mpages{P2}{95}
\Mpages{INT}{14}   
\Mpages{SPL}{43}   
\Mpages{H1}{17}   
\Mpages{G1}{32}
\Mpages{P2Q}{68}   
\Mpages{ODD}{35}
\Mpages{PAR}{70}   
\Mpages{PHA}{49}   
\Mpages{SCH}{55}  
\Mpages{TIM}{62}
\Mpages{IBL}{43}  
\Mpages{FWB}{150}

\makeatletter
\newcommand{\sectionwithpapers}[2]{%
  \let\sectionpapers@savedaddcontentsline\addcontentsline
  \def\addcontentsline##1##2##3{%
    \sectionpapers@savedaddcontentsline{##1}{sectionpapers}{%
      \protect\tocsectionpaperstitle{\thesection}{#1}{#2}}}%
  \section{#1}%
  \let\addcontentsline\sectionpapers@savedaddcontentsline
}
\def\toclevel@sectionpapers{1}

\newcommand*{\l@sectionpapers}[2]{%
  \begingroup
    \let\Hy@toclinkstart\@empty
    \let\Hy@toclinkend\@empty
    \l@section{#1}{#2}%
  \endgroup
}
\DeclareRobustCommand{\tocsectionpaperstitle}[3]{%
  \hyperlink{\Hy@tocdestname}{\numberline{#1}#2}%
  \unskip\nobreak\hspace{0.8em}%
  {\normalfont\small\itshape\color{gray}
    \def\paperseparator{}%
    \renewcommand*{\do}[1]{%
      \paperseparator[\Mlabel{##1}]\def\paperseparator{,\space}}%
    (from \docsvlist{#3})}%
}
\makeatother
\providecommand{\tocpapers}[1]{}
\providecommand{\tocsectionpapers}[1]{}

\begin{document}


\newcommand{\pslLogoCadre}{%
  \node[anchor=west, inner sep=0pt]
    at ([xshift=59.1bp, yshift=-784.25bp]current page.north west)
    {\includegraphics[width=120.2bp, height=53.9bp, keepaspectratio]{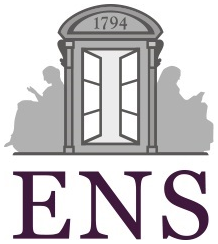}};}

\newcommand{\pslJure}[3]{%
  {\pslsize{10}#1\par}%
  {\pslsize{9}\makebox[177bp][l]{#2}\textit{#3}\par}%
  \vspace{6.8bp}}

\begin{pslpage}
  \begin{scope}
    \clip ([xshift=34.6bp, yshift=-7.8bp]current page.north west)
      rectangle ++(325.5bp, -100bp);
    \node[anchor=north west, inner sep=0pt]
      at ([xshift=34.6bp, yshift=-7.8bp]current page.north west)
      {\includegraphics[width=325.5bp, height=222.9bp]{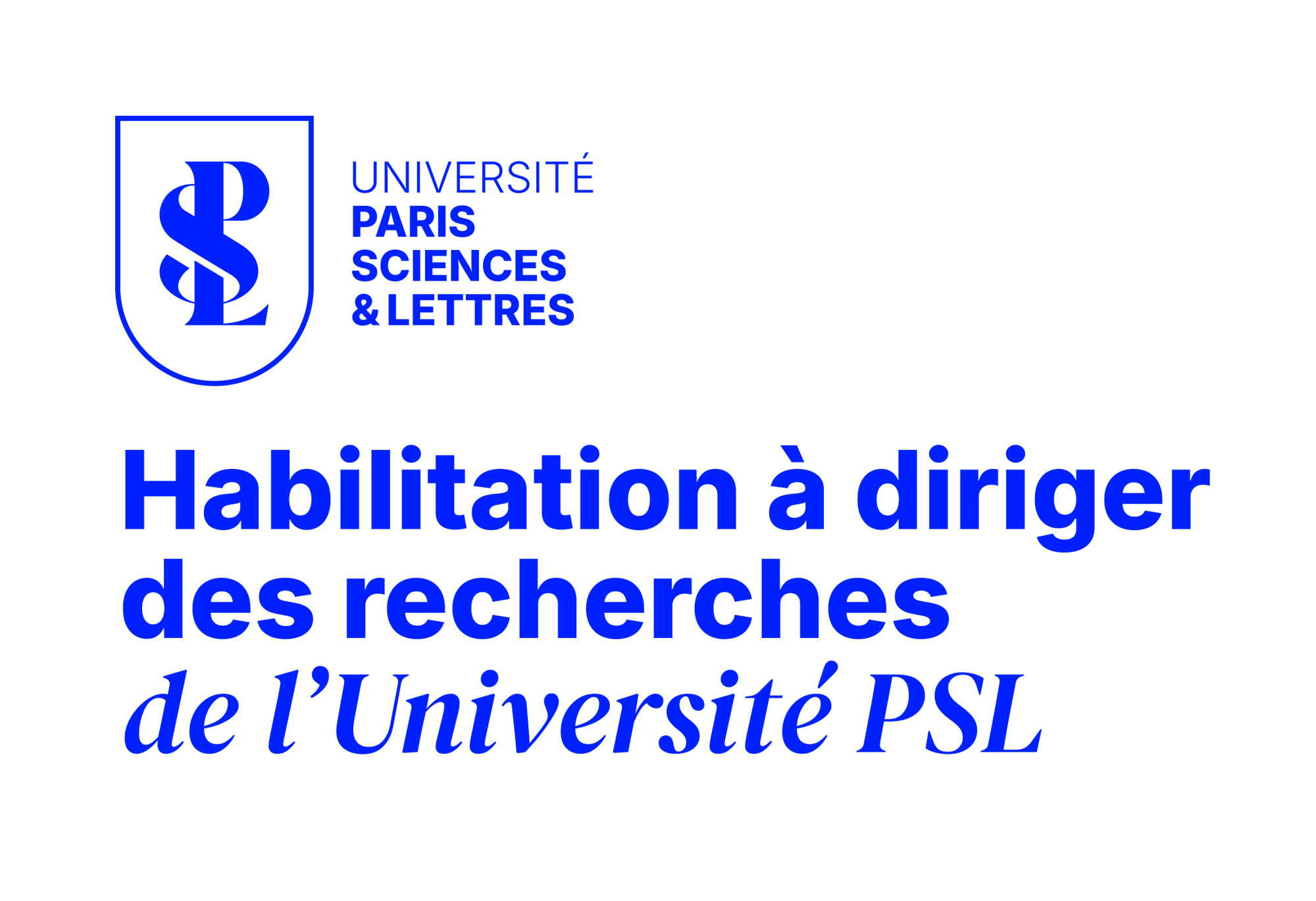}};
  \end{scope}
  \node[anchor=base west, inner sep=0pt, text=pslbleu]
    at ([xshift=63.4bp, yshift=-138.5bp]current page.north west)
    {\pslfont\pslsize{27}\bfseries Habilitation to};
  \node[anchor=base west, inner sep=0pt, text=pslbleu]
    at ([xshift=63.4bp, yshift=-165.7bp]current page.north west)
    {\pslfont\pslsize{27}\bfseries supervise research};
  \node[anchor=base west, inner sep=0pt, text=pslbleu]
    at ([xshift=63.4bp, yshift=-193.8bp]current page.north west)
    {\fontencoding{T1}\fontfamily{ptm}\pslsize{28}\itshape of Université PSL};

  \pslbox{61.5}{223}{406}{%
    \pslsize{14}\color{pslbleu}%
    Presented at École normale supérieure - PSL}

  \node[anchor=center, inner sep=0pt, text width=482.5bp, align=center]
    at ([xshift=295.25bp, yshift=-357bp]current page.north west)
    {\pslfont\pslsize{18}\bfseries
     Small-time local controllability of nonlinear ODEs};

  \pslbox{59.7}{459.5}{198}{%
    {\pslsize{12}\color{pslbleu}Defended by\par}
    {\pslsize{16}\bfseries Frédéric MARBACH\par}
    {\pslsize{12}December 17, 2026\par}}

  \pslbox{59.7}{550.8}{164}{%
    {\pslsize{12}\color{pslbleu}Field\par}
    {\pslsize{14}\bfseries Mathematics\par}}

  \fill[pslgris]
    ([xshift=274.9bp, yshift=-452.2bp]current page.north west)
    rectangle ++(266.5bp, -287.1bp);
  \pslbox{280.6}{460.9}{255}{%
    {\pslsize{12}\color{pslbleu}Jury members:\par}
    \vspace{12.8bp}
    \pslJure{Andrei AGRACHEV}{Professor, SISSA}{Reviewer}
    \pslJure{Lucie BAUDOUIN}{Research director, CNRS}{Examiner}
    \pslJure{Jean-Michel CORON}{Professor emeritus, Sorbonne Université}{Examiner}
    \pslJure{Matthias KAWSKI}{Professor, Arizona State University}{Reviewer}
    \pslJure{Jimmy LAMBOLEY}{Professor, ENS-PSL}{Examiner}
    \pslJure{Florentina NICOLAU}{Associate professor, ENSEA}{Examiner}
    \pslJure{Pierre ROUCHON}{Professor, Mines Paris - PSL}{Chair}
    \pslJure{Emmanuel TRÉLAT}{Professor, Sorbonne Université}{Reviewer}}

  \pslLogoCadre
\end{pslpage}


\newcommand{\pslRubrique}[1]{%
  {\pslsize{12}\color{pslbleuvif}#1\par}%
  \vspace{6.5bp}{\color{pslbleu}\hrule height 1.5bp}%
  \vspace{3bp}}

\begin{pslpage}
  \pslbox{58.9}{87.5}{476.4}{%
    \pslsize{12}\setlength{\parskip}{\baselineskip}%
    \spaceskip=\fontdimen2
    \pslRubrique{ABSTRACT}
    This manuscript concerns the \textbf{small-time local controllability
    of nonlinear ordinary differential equations}: when can the state of
    a system be steered, in arbitrarily short time, from an equilibrium
    to any nearby state, using a small control?

    We focus on systems whose linearization is not controllable, so that
    controllability is determined by nonlinear effects. Such effects can
    recover the directions missed by the linearization, but can also
    produce one-sided drifts which obstruct controllability. Which effect
    prevails may depend on the norm in which the control is required to
    be small.

    We encode these effects by formal Lie brackets, organized in bases
    which separate the \textit{good} brackets, generating two-sided
    motions, from the \textit{bad} ones, which may cause drifts. We then
    derive expansions of the state in such bases, and compare their
    competing terms through interpolation inequalities. Both
    \textbf{necessary conditions}, identifying the obstructions, and
    \textbf{sufficient conditions} for controllability follow from this
    approach.\par
    \vspace{34bp}
    \pslRubrique{ABOUT THIS TEXT}
    This text is the author's habilitation thesis. It is written both as a
    survey of ten papers and as an introduction to the subject for
    newcomers. It presents these results within a single framework,
    restating earlier obstructions in the more recent language of
    factor-parity Hall sets, illustrates them on elementary examples,
    explains the main ideas of the proofs, and relates them to classical
    conditions. An application to numerical splitting methods is also
    discussed.

    Labels of the form \M{JDE} refer to the author's own papers, listed at
    the end of the manuscript. They are numbered by the date they were
    first written; only the ten papers on which this text is based are
    listed, hence the gaps in the numbering.\par}
\end{pslpage}

\clearpage
\enlargethispage{2\baselineskip}
\setcounter{tocdepth}{2}
\begingroup
  \tableofcontents
\endgroup

\clearpage
\section{Introduction}

Many systems arising in physics, engineering, biology or economics evolve according to nonlinear ordinary differential equations: their \emph{state} $x(t) \in \R^d$ changes with time, while some external input $u(t) \in \R$, called a control, can be chosen in order to influence this evolution. The local controllability problem asks, roughly speaking, which nearby states can be reached by suitably choosing the control over a short time interval.

\funnysubsection{Two motivating examples}{There Will Be Signs}
\label{sec:intro-examples}

Let us start with two elementary systems which already spoil some of the plot.

\begin{example}
    \label{ex:W1}
    With $d = 2$, consider the system
    \begin{equation*}
        \begin{cases}
            \dot{x}_1 = u \\
            \dot{x}_2 = x_1^2.
        \end{cases}
    \end{equation*}
    Starting from the initial condition $x(0) = 0$, for any $T > 0$ and $u \in C^0([0,T];\R)$,
    \begin{equation*}
        x_2(T;u)=\int_0^T x_1(t)^2\dd t\geq0.
    \end{equation*}
    Hence, one can only reach targets with a non-negative second component.
    This system is the prototypical example of an \emph{obstruction} to controllability.
    It is the root of the first historical necessary condition exhibited by Sussmann in \cite[Proposition 6.3]{Sussmann1983}.
\end{example}

\begin{example}
    \label{ex:W2}
    With $d = 3$, consider the following system due to Jakubczyk:
    \begin{equation*}
        \begin{cases}
            \dot{x}_1 = u \\
            \dot{x}_2 = x_1 \\
            \dot{x}_3 = x_2^2 + x_1^3.
        \end{cases}
    \end{equation*}
    Starting from $x(0) = 0$, for any $T > 0$ and $u \in C^1([0,T];\R)$ such that $x_1(T) = x_2(T) = 0$, two integrations by parts, with vanishing boundary terms, give
    \begin{equation*}
    	 x_3(T;u) = \int_0^T x_2^2 + x_1^3 = \int_0^T (1+\dot{u}) x_2^2 \ge \left(1- \norm{\dot{u}}_{L^\infty} \right) \int_0^T x_2^2.
    \end{equation*}
    Therefore, controls with $\norm{\dot{u}}_{L^\infty} \le 1$ cannot reach targets of the form $(0,0,-\delta)$.

    Yet the conclusion changes if only the amplitude of the control is required to be small.
    Indeed, as in \cite[Section 6]{Sussmann1983}, using sufficiently oscillating controls, one can move in the direction $-e_3$.
    For instance, fix $\varphi \in C^\infty_c((0,T);\R)$ such that $\int (\varphi')^3 = -1$.
    Consider
    \begin{equation*}
        u^\varepsilon(t)
        =\varepsilon^{1-\theta} \varphi'' \left(\frac{t}{\varepsilon^\theta}\right)
        \quad \text{where} \quad
        \frac12<\theta<1 
        \quad \text{and} \quad
        0 < \varepsilon \ll 1.
    \end{equation*}
    One has $x_1(T;u^\varepsilon) = x_2(T;u^\varepsilon) = 0$ and $x_3(T;u^\varepsilon) = \varepsilon^{2+3\theta} \int \varphi^2 + \varepsilon^{3+\theta} \int (\varphi')^3 \sim - \varepsilon^{3+\theta} < 0$ as $\varepsilon \to 0$, since $\tfrac 12 < \theta$.
    Therefore, we can reach final states of the form $(0,0,-\delta)$ with controls which are small in $L^\infty$.
    Indeed, since $\theta < 1$, one has $\norm{u^\varepsilon}_{L^\infty} \to 0$.
\end{example}

These two examples already contain two recurrent themes of my work: nonlinear effects may create one-sided motions, and different nonlinear effects may compete differently depending on the norm in which the control is required to be small.

\subsection{Setting and basic controllability tests}
\label{sec:intro-setting}

We present the setting in which we study the local controllability of nonlinear ODEs.
See \cref{sec:intro-comments} for a discussion on the choice of this setting and \cite{AgrachevSachkov2004,Coron2007,Jurdjevic1997,Trelat2024} for context.

\paragraph{Scalar-input affine systems.}

Let $\Omega$ be an open neighborhood of $0$ in $\R^d$, and $\mathfrak{X}(\Omega)$ be the space of real-analytic vector fields on $\Omega$.
Throughout the manuscript, we consider systems of the form
\begin{equation} 
    \label{eq:syst}
    \dot{x}(t) = f_0(x(t)) + u(t) f_1(x(t)) 
\end{equation}
where the \emph{state} $x(t)$ belongs to $\Omega$, the control is a scalar input $u(t) \in \R$, the vector fields $f_0, f_1 \in \mathfrak{X}(\Omega)$, and we assume that $f_0(0)=0$, so that $0$ is an equilibrium of \eqref{eq:syst}.

For $T>0$, $u\in L^1((0,T);\R)$ and $p\in\Omega$, we denote by $x(t;u,p)$ the unique maximal solution starting from $p$, and simply by $x(t;u)$ when $p=0$.
We always take time and controls small enough that this solution is defined on $[0,T]$.

\paragraph{Small-time local controllability.}
We study the controllability of system \eqref{eq:syst} in the following senses.
For $T>0$ and $m \in \N$, let $W^{m,\infty}(0,T)$ be the usual Sobolev space equipped with its usual norm $\|u\|_{W^{m,\infty}}:=\|u\|_{L^\infty} + \dotsb + \|u^{(m)}\|_{L^\infty}$, and $W^{m,\infty}_0(0,T)$ its subspace of functions vanishing at $0$ and $T$, along with their derivatives up to order $m-1$.
We also let, for $m = -1$,
\begin{equation} 
	\label{def:norm_W-1}
    \|u\|_{W^{-1,\infty}} := \sup_{t \in [0,T]} \left| \int_0^t u \right|.
\end{equation}

\begin{definition}[STLC]
    \label{def:STLC}
    We say that system \eqref{eq:syst} is
    \begin{itemize}
        \item \emph{small-state-STLC} when, for all $T,\rho>0$, there exists $\delta>0$ such that, for all $x^\star \in B(0,\delta)$, there exists $u\in L^1(0,T)$ such that $x(T;u)=x^\star$ and $x([0,T];u) \subset B(0,\rho)$;
        \item \emph{$W^{m,\infty}_0$-STLC} when, for all $T,\rho>0$, there exists $\delta>0$ such that, for all $x^\star \in B(0,\delta)$, there exists $u \in W^{m,\infty}_0(0,T)$ such that $x(T;u)=x^\star$ and $\|u\|_{W^{m,\infty}} \leq \rho$;
        \item \emph{smoothly-STLC} when it is $W^{m,\infty}_0$-STLC for all $m \ge -1$.
    \end{itemize}
\end{definition}

In this terminology, \cref{ex:W1} is not STLC in any of the above senses, whereas \cref{ex:W2} is $L^\infty$-STLC but not $W^{1,\infty}_0$-STLC.

\paragraph{The Lie algebra rank condition.}
Let $\Lie (f_0,f_1) \subset \mathfrak{X}(\Omega)$ denote the Lie algebra generated by the vector fields $f_0$ and $f_1$ (see \cref{sec:kernel} for definitions).
It has been known since~\cite{Nagano1966} that a necessary condition for any of the controllability notions above is:
\begin{equation}
    \label{eq:intro-LARC}
    \Lie(f_0,f_1)(0)=\R^d.
\end{equation}
When this condition fails, the state is constrained to stay within a proper submanifold.
For example, in the system $\dot{x}_1 = u$, $\dot{x}_2 = 2 u x_1$, the quantity $x_2 - x_1^2$ is an integral of the motion (see \cite{FliessLevineMarinOllivierRouchon1997} for relations between \eqref{eq:intro-LARC} and first integrals).

For \emph{driftless} control systems, e.g., $\dot{x} = u f_1 + v f_2$, Chow and Rashevsky \cite{Chow1939,Rashevski1938} proved that $\Lie(f_1,f_2)(0) = \R^d$ is a necessary and sufficient condition for STLC.
For system \eqref{eq:syst}, condition \eqref{eq:intro-LARC} is necessary but not sufficient (both \cref{ex:W1,ex:W2} satisfy it).

\paragraph{The linear test.}
Consider the linearized system $\dot{x} = (D f_0(0)) x + u(t) f_1(0)$.
This system is of the form $\dot{x} = A x + b u$ for a matrix $A \in \mathcal{M}_{d\times d}(\R)$ and $b \in \R^d$.
It is thus controllable if and only if the pair $(A,b)$ satisfies Kalman's rank condition \cite{Kalman1960}.
When this linearized system is controllable, then the nonlinear system \eqref{eq:syst} is smoothly-STLC (see \M{JDE}).
This condition can be expressed in terms of Lie brackets (see \cref{sec:basic-symmetries}).

\subsection{Questions and roadmap}

The main focus of this manuscript is to understand what happens for systems which lie \emph{between} the two previous tests: they satisfy the Lie algebra rank condition \eqref{eq:intro-LARC}, so their trajectories are not confined to a proper submanifold, but they fail the linear test, so that controllability is decided by genuinely nonlinear effects, as in \cref{sec:intro-examples}.
The competition between these effects may depend on the norm in which the control is required to be small.

The approach developed in this manuscript is to encode these nonlinear effects by universal Lie brackets, organize them in a suitable basis, and then use this structure to compute the state and determine its controllability. 
This leads to the following questions.

\begin{itemize}
\item \cref{sec:Lie}. \textbf{How can we encode a control system intrinsically?}

We introduce the free Lie algebra $\mathcal{L}(X_0,X_1)$ of universal Lie brackets $b$.
Substituting $f_0$ and $f_1$ for its generators yields the concrete Lie brackets $f_b \in \mathfrak{X}(\Omega)$.
Under the Lie algebra rank condition, the kernel of the evaluation map $b \mapsto f_b(0) \in \R^d$ then characterizes the system locally, up to an analytic change of coordinates.

\item \cref{sec:Hall}. \textbf{Which basis of this free Lie algebra should we choose?}

There is no canonical basis of $\mathcal{L}(X_0,X_1)$.
Hall sets provide many possible ones, and this freedom can be exploited to construct bases which separate \emph{bad} brackets (which may cause obstructions to controllability) from \emph{good} ones (which can generate two-sided motions).

\item \cref{sec:computing-state}. \textbf{Can we compute the state from such a basis?}

We solve a universal control system driven by $X_0$ and $X_1$, and express its solution in the chosen basis using two families of universal coordinates $\xi_b(t,u)$ and $\eta_b(t,u) \in \R$, related by a triangular transformation, with the $\xi_b(t,u)$ given by explicit recursive formulas.
After substituting the actual vector fields, this yields truncated expansions of the form $x(t;u) \approx \sum_b \eta_b(t,u) f_b(0)$, with explicit remainder estimates.

\item \cref{sec:necessary}. \textbf{What causes obstructions to controllability?}

For every \emph{bad} bracket $b$, the coordinate $\xi_b(t,u)$ is nonnegative.
If the corresponding direction $f_b(0)$ cannot be compensated by the other terms in the state expansion, and this positivity dominates the remainder, it forces a one-sided drift and hence an obstruction to controllability.
Whether such a compensation is possible depends on the relative size of the competing terms, which we compare through interpolation inequalities involving the norm imposed on the control.

\item \cref{sec:sufficient}. \textbf{Conversely, when can nonlinear effects yield controllability?}

The key is to prescribe simultaneously, with either sign, the coordinates $\xi_b(t,u)$ of sufficiently many \emph{good} brackets, so that the corresponding directions $f_b(0)$ span the state space, while the remaining directions can be compensated.
We construct controls achieving this simultaneous prescription and use rescalings of time and control to deduce controllability of the original system.
\end{itemize}

The same free Lie algebra and universal control system are used in \cref{sec:applications} for an application to splitting methods.
Order conditions for splitting schemes can be reformulated as an exact controllability problem for a finite-dimensional truncation of this universal system.
The same \emph{bad} brackets then reappear as order barriers for splitting schemes.

Finally, \cref{sec:agrachev-good} comments on a different notion of good bracket due to Agrachev, and \cref{app:Hall-transfer} provides a technical lemma for transferring some of our older results into the newer framework used here.

\subsection{Rationale for the setting}
\label{sec:intro-comments}

This subsection collects a few comments on the setting considered here.
We recommend consulting it \emph{selectively}: reading answers to questions one did not have is a reliable way to catch a few new worries along the way.

\paragraph{Why control-affine systems on $\R^d$?}

At first sight, the form \eqref{eq:syst} might be perceived as rather restrictive.
In fact, many controlled physical systems naturally exhibit this structure, both for finite-dimensional states (attitude of a rigid spacecraft controlled by a thruster jet~\cite{BonnardCaillauTrelat2007}, balance systems such as an inverted pendulum on a cart~\cite[Example~2.1]{AarstromMurray2008}, chemical engineering systems \cite{XiangHu1998}) and infinite-dimensional states (a moving water tank~\cite{Coron2002,PetitRouchon2002}, a quantum particle in a moving potential well \cite{Rouchon2003} or in an electric field~\cite{BeauchardLaurent2010} or a laser pulse \cite{BaudouinSalomon2008}, crystal growth~\cite{DunbarPetitRouchon2003}, oil drilling \cite{SagertDiMeglioKrsticRouchon2013}, \dots).

It is also natural from a theoretical point of view. 
Starting from a nonlinear control system $\dot y=f(y,v)$, one may define an extended state $x=(y,v)$ and obtain
\begin{equation*}
    \dot{x}=f_0(x)+u f_1(x),
    \qquad
    f_0(y,v)=(f(y,v),0),
    \qquad
    f_1(y,v)=(0,1),
\end{equation*}
with $u=\dot v$.
The only price to pay is that $\dot{v} = u$, so there is a time derivative shift between these controls.
Interestingly, \cref{def:STLC} keeps good track of the functional norms in which the controls are measured, so that this mismatch can be automatically accounted for in our formalism.

Finally, since we will be working locally near the equilibrium $0$, there is no loss of generality in setting the system on $\R^d$ (as opposed to a more general manifold).

\paragraph{What about multi-input systems?}

The assumption that the control $u(t)$ is scalar-valued is restrictive with respect to applications (many systems, such as some mentioned above, do involve a single scalar control, but there are also many systems with multiple controls).
Many results below generalize immediately to the multi-input case but we restrict ourselves to the scalar-input case for pedagogical simplicity.
The notable exception is the case of necessary conditions for controllability, which are harder (although far from impossible) to generalize to the multi-input setting.
In this direction, see \cite{GiraldiLissyMoreau2019} concerning theoretical obstructions in a two-input case related to micro-swimmer models, \cite{Gherdaoui2025_Obs_ODE} for quadratic obstructions caused by symmetric drifts in all the controls, and our general result \cref{thm:necessary-all} which is natively a multi-input obstruction result.

\paragraph{Is it important to be at an equilibrium?}

Yes, the assumption that $f_0(0)=0$ is used.
Some aspects discussed in the sequel can be adapted to the setting where $f_0(0) \neq 0$, but there are differences (see \cite{BianchiniStefani1986} for sufficient conditions, and \cite{Stefani1986} for necessary conditions).

\paragraph{What about time-dependent systems?}
For a non-autonomous system of the form $\dot{y} = g_0(t,y) + u g_1(t,y)$, one may define an extended state $x = (y,t)$ and obtain
\begin{equation*}
	\dot{x} = f_0(x) + u f_1(x),
	\qquad 
	f_0(x) = (g_0(t,y), 1), 
	\qquad 
	f_1(x) = (g_1(t,y), 0).
\end{equation*}
The drawback is that $f_0(0,0) = (g_0(0,0), 1) \neq 0$, so we have the same difficulty as above.

\paragraph{Is analyticity required?}

The assumption that the vector fields are real-analytic is natural because our aim is to determine the controllability from the jets of the vector fields at~$0$.
In \cref{sec:computing-state}, it guarantees the convergence of some series involving arbitrarily long iterated brackets.
Yet, this assumption is not essential: using approximation arguments, we explained in \M[Section 11]{P2} how we can extend many sufficient or necessary conditions to larger classes of less regular, say $C^k(\Omega;\R^d)$, vector fields.

\paragraph{Why start from the initial condition $x(0) = 0$?}

\cref{def:STLC} is formulated as the possibility of achieving motions of the form $0 \leadsto x^\star$ (for $x^\star$ small enough).
This is not restrictive.
One could equivalently formulate it as the possibility of achieving motions of the form $x^\circ \leadsto 0$ (for $x^\circ$ small enough), or even $x^\circ \leadsto x^\star$.
Indeed, by \cite{Nagano1966}, any of these properties implies the Lie algebra rank condition \eqref{eq:intro-LARC}, and one can then use the usual reachability argument for the time-reversed system (see \cite[Thm.~5.3]{Grasse1992} or \cite[end of p.\ 4]{AgrachevGamkrelidze1993_Semigroups}).
        
\paragraph{Do the trajectories remain close to $0$?}

\cref{def:STLC} requires (explicitly or implicitly through the smallness of the control) that the intermediate states remain close to the equilibrium. 
This is an intended feature as we truly want to consider the infinitesimal controllability question.        
        
\paragraph{Why consider only small times?}
\cref{def:STLC} requires that the motions be achieved in arbitrarily small time.
When proving sufficient conditions, this gives stronger results (since a motion of the form $0 \leadsto x^\star$ done in time $T$ can also be done in time $T' > T$ by waiting longer initially at the equilibrium before leaving).
When proving necessary conditions, this provides an easier context by simplifying some of the combinatorics of the comparison of control functionals (see \cref{ex:easy}).
Working in small time also ensures convergence of some series (see \cref{sec:computing-state}).
Nevertheless, many of the methods discussed here can also be applied to study finite-time local controllability. 
See \cite{Brockett2013} and \cite{Hermes1996} for some results on local controllability in finite time.

\paragraph{Why change the norm of the control?}

The STLC notions used in the literature usually correspond to what we refer to as $L^\infty$-STLC (i.e.\ $m=0$ in \cref{def:STLC} above), where controls have to be arbitrarily small in $L^\infty$ norm (see e.g.~\cite[Definition 3.2]{Coron2007} or STLC$_\varepsilon$ in \cite{Kawski1987_Survey}). 
See also \cite{BoscainCannarsaFranceschiSigalotti2023} for a recent comparison of various controllability definitions.
Our results will thus \emph{contain} sufficient or necessary conditions for the usual notion.

For any $m\ge 1$, one has the implication chain
\begin{equation*} 
    \text{Smooth-STLC} \quad \Rightarrow \quad
    W^{m,\infty}_0\text{-STLC} \quad \Rightarrow \quad
    L^\infty\text{-STLC} \quad \Rightarrow \quad
    W^{-1,\infty}\text{-STLC},
\end{equation*}
where any converse implication fails in general (see \M[Appendix A.1]{P2}).

The last notion may look artificial, but for scalar-input systems it is equivalent to small-state-STLC (see \M[Section~8.2]{JDE}).
This is related to the fact that the norm~\eqref{def:norm_W-1} measures the size of the state for such systems (see \M[Lemma~20]{JDE}).

\bigskip

For $m\geq1$, $W^{m,\infty}_0$-STLC of \eqref{eq:syst} is equivalent to $L^\infty$-STLC of an extended system obtained by placing a chain of $m$ integrators before the control input.
This is a classical transformation in control theory.
Such extensions also play a central role in feedback linearization and differential flatness; see, for instance, \cite{FliessLevineMartinRouchon1999,NicolauRespondekLi2025}.

There are nevertheless several reasons to keep the $W^{m,\infty}_0$ formulation explicit.
First, the necessary conditions developed below naturally arise from interpolation inequalities, so the norm in which the control is small is part of the phenomenon itself.
Second, for systems driven by PDEs, the natural control norm is usually dictated by the well-posedness theory.
Third, most of our results already encompass $m=0$, so allowing $m$ to vary does not require a separate theory.
Fourth, varying $m$ can simplify the combinatorics of competitions between nonlinear terms and thereby make some phenomena easier to understand.
Finally, it leads to the notion of smooth-STLC, for which the classification of good and bad Lie brackets takes a particularly clean form.

\sectionwithpapers{Encoding a system}{G1}
\label{sec:Lie}

A first option to describe a control-affine system \eqref{eq:syst} in a neighborhood $\Omega$ of $0$ is to view it as two maps $f_0,f_1 : \Omega \to \R^d$.
Since these are real-analytic, the description reduces to their jets at $0$, which is already sparser, but still quite redundant.

Indeed, STLC is a notion which is clearly invariant under a local (real-analytic) change of coordinates, while the jets of $f_0, f_1$ are not.
The Lie-algebraic viewpoint presented in this section yields a coordinate-invariant\footnote{
In this manuscript, we will however not consider \emph{feedback equivalence}, another important class of transformations preserving STLC. 
Understanding how they interact with the notions below is a very promising line of research (see e.g.\ \cite{Brockett1978,Lewis2012,Nicolau2025,RespondekTall2006}).
} description of a control-affine system.

\subsection{The free Lie algebra}

Let $X := \{X_0,X_1\}$ be a set of two elements, which we see as \emph{non-commutative unknowns}.
The key idea here is that $X_0, X_1$ are placeholders for \emph{arbitrary} vector fields, yielding a theory that is somehow \emph{universal}, i.e.\ independent of any given control system.

\paragraph{Free algebra.}

We first consider the \emph{free algebra} $\mathcal{A}(X)$ generated by $X$ over the field $\R$.
Concretely\footnote{\label{foot:universal}For algebraists, these objects can also be defined by so-called \emph{universal properties}.}, it is the unital associative algebra of non-commutative polynomials over the alphabet $X$.
For example, it contains the following (distinct) elements:
\begin{equation*}
	1, \qquad 
	5 X_1, \qquad
	X_1 X_0, \qquad
	X_0 X_1, \qquad
	7 X_0 + 3 X_1^2 X_0 X_1.
\end{equation*}
This algebra is naturally graded by the \emph{degree} of monomials.
One can write $\mathcal{A}(X) = \oplus_{n \ge 0} \mathcal{A}_n(X)$, where $\mathcal{A}_n(X)$ is the $2^n$-dimensional vector subspace spanned by monomials of degree $n$.
For example,
\begin{equation*}
	1 \in \mathcal{A}_0(X) \quad \text{and} \quad 3 X_1 X_0 + X_1^2 \in \mathcal{A}_2(X).
\end{equation*}

\paragraph{Free Lie algebra.}

Our main object of study will be the \emph{free Lie algebra} $\mathcal{L}(X)$ generated by $X$ over the field $\R$.
Given two elements, $a, b \in \mathcal{A}(X)$, we can define their commutator $[a,b] := ab - ba$.
This operation is anti-symmetric, i.e.\ $[b,a] = - [a,b]$ and satisfies the Jacobi identity:
\begin{equation}
	\label{eq:jacobi}
	[a, [b, c]] = [[a, b], c] + [b, [a, c]].
\end{equation}
Then $\mathcal{L}(X)$ is\textsuperscript{\ref{foot:universal}} the smallest linear subspace of $\mathcal{A}(X)$ containing $X$ and closed under the Lie bracket~$[\cdot,\cdot]$.
For example, it contains the following elements:
\begin{equation*}
	X_0, \qquad 3 [X_1, X_0], \qquad [X_1, [X_1, X_0]], 
	\qquad 7 X_1 + [[X_1, X_0], X_0].
\end{equation*}
For $a \in \mathcal{L}(X)$, we define the linear map $\ad_a : b \mapsto [a,b]$.
For example, the Jacobi identity~\eqref{eq:jacobi} can be written as:
\begin{equation*}
	\ad_a([b,c]) = [\ad_a(b), c] + [b, \ad_a(c)],
\end{equation*}
so that $\ad_a$ is a \emph{derivation} on the Lie algebra $\mathcal{L}(X)$ (it satisfies the Leibniz identity).
This also allows some compact notation for more complex Lie brackets.
For example $\ad_{X_1}^3(X_0) = [X_1, [X_1, [X_1, X_0]]]$ and we will consider many more complex brackets such as
\begin{equation*}
	\ad_{\ad_{X_1}^3(X_0)}^2(X_0) \in \mathcal{L}(X).
\end{equation*}

\subsection{The system kernel}
\label{sec:kernel}

We relate the free Lie algebra to the control-affine system \eqref{eq:syst}.

\paragraph{Lie brackets of vector fields.}

Given $f, g \in \mathfrak{X}(\Omega)$, we define their Lie bracket by
\begin{equation}
	\label{eq:def-[f,g]}
	[f,g] := (Dg) f - (Df) g.
\end{equation}
Then $[f,g]\in\mathfrak{X}(\Omega)$, and this operation makes $\mathfrak{X}(\Omega)$ a Lie algebra.
We write $\ad_f : g \mapsto [f,g]$.
A fundamental consequence of \eqref{eq:def-[f,g]} for the sequel is that
\begin{equation}
	\label{eq:fg=0->[f,g]=0}
	f(0) = g(0) = 0 \quad \Rightarrow \quad [f,g](0) = 0.
\end{equation}
By the universal property of the free Lie algebra $\mathcal{L}(X)$, any $f_0,f_1\in\mathfrak{X}(\Omega)$ induce a unique Lie algebra homomorphism $\mathcal{L}(X)\to\mathfrak{X}(\Omega)$ mapping $X_i$ to $f_i$.
We denote the image of $b\in\mathcal{L}(X)$ by $f_b$.
It is obtained by substituting $f_i$ for $X_i$ in $b$.
For example,
\begin{equation*}
	f_{X_0} = f_0, \qquad 
	f_{[X_1, X_0]+2X_1} = [f_1, f_0]+ 2f_1, \qquad 
	f_{\ad_{X_1}^3(X_0)} = \ad_{f_1}^3(f_0).
\end{equation*}

\paragraph{A kernel of relations.}

Fix $f_0, f_1 \in \mathfrak{X}(\Omega)$ and consider, as in \cite{Krener1973,Sussmann1985}, the linear map
\begin{equation*}
E_f :
\begin{cases}
\mathcal{L}(X) & \to \R^d \\
b & \mapsto f_b(0).
\end{cases}
\end{equation*}
We define the \emph{system kernel} $K_f:=\ker E_f\subset\mathcal{L}(X)$, the set of relations among the evaluations at $0$ of the Lie brackets of $f_0,f_1$.
For instance, since $f_0(0)=0$, we have $X_0\in K_f$.

\begin{lemma}
	$K_f$ is a Lie subalgebra of $\mathcal{L}(X)$ of finite codimension.
\end{lemma}

Note that, unlike the Lie algebra homomorphism $b \mapsto f_b$, the map $E_f$ is only linear.
The closure of $K_f$ under Lie brackets rather stems from \eqref{eq:fg=0->[f,g]=0}, while $\codim K_f=\operatorname{rank}E_f\le d$.
However, $K_f$ need not be an ideal.
For \cref{ex:W1}, $E_f(X_0)=E_f([X_1,X_0])=0$, whereas $E_f(X_1)=e_1$ and $E_f([X_1, [X_1, X_0]])=2e_2$.

\paragraph{Kernel inclusions.}

Krener's theorem \cite{Krener1973} describes inclusions between system kernels (see also \M[Proposition 5.7]{G1}).
Consider two affine systems $\dot{x}=f_0(x)+u f_1(x)$ and $\dot{y}=g_0(y)+u g_1(y)$, defined in neighborhoods of $0$ in $\R^d$ and $\R^{d'}$, respectively.

\begin{proposition}
	\label{prop:krener}
	Assume that $E_f$ and $E_g$ are onto.
	Then the following are equivalent:
	\begin{enumerate}[label=(\roman*), leftmargin=2em]
		\item $K_f = \ker E_f \subset K_g = \ker E_g$.
		\item There exists a surjective linear map $L:\R^d\to\R^{d'}$ such that $E_g=L\circ E_f$.
		\item There exists an analytic submersion $\lambda$ from a neighborhood of $0$ in $\R^d$ to $\R^{d'}$ such that $\lambda(0)=0$ and
		$d\lambda(x)f_i(x)=g_i(\lambda(x))$ locally for $i\in\{0,1\}$.
		\item There exists an analytic submersion $\lambda$ from a neighborhood of $0$ in $\R^d$ to $\R^{d'}$ such that $\lambda(0)=0$ and, for all $u \in L^1(0,T)$ and $t \in [0,T]$, one has $y(t;u) = \lambda(x(t;u))$.
	\end{enumerate}
\end{proposition}

In \emph{(iii)}-\emph{(iv)}, one has $L=d\lambda(0)$.
In particular, under the same surjectivity assumptions, $K_f=K_g$ if and only if the two systems are locally analytically conjugate.
Indeed, equality forces $d=d'$, and the submersion $\lambda$ is then a local analytic diffeomorphism.

\funnysubsection{The realization problem}{A System Is Born}
\label{sec:realization}

By \cref{prop:krener}, a system with surjective evaluation map is determined by its kernel up to a change of coordinates. This led me to ask whether one could reverse the viewpoint: \emph{first prescribe the relations, then build the system}. 
We use this in \cref{sec:embedded}, to produce systems in which some brackets vanish.

\paragraph{The inverse problem.} 

One starts from a Lie subalgebra $K\subset\mathcal{L}(X)$ of codimension~$d$, or, more concretely, from a surjective linear map $E:\mathcal{L}(X)\to\R^d$ prescribing the desired values $f_b(0)=E(b)$, with $K = \ker E$ a Lie subalgebra. 
Both encode the same relations, but $E$ also identifies $\mathcal{L}(X)/K$ with the state space~$\R^d$.
Two such identifications differ by an element of $\operatorname{GL}_d(\R)$, which is the freedom in \cref{prop:krener} in the equality case.

\paragraph{Formal realization.}

There are two distinct issues: algebraic compatibility of the prescribed values, and convergence of the resulting series. The formal problem addresses the first one: choose the Taylor coefficients of $f_0,f_1$ so that $f_b(0)=E(b)$ for every $b$.

Guillemin and Sternberg proved in \cite{GuilleminSternberg1964} that any pair $(\mathcal{L}(X),K)$ as above, called a \emph{transitive pair}, admits such a realization by formal vector fields. Connecting this theory to control systems is a central contribution of \M{G1}.

The \emph{Blattner--Draisma formula}, extracted by Draisma \cite{Draisma2002} from Blattner's proof \cite{Blattner1970}, makes the construction explicit. 
Choose $b_1,\dotsc,b_d$ with $E(b_i)=e_i$, complete them by a basis of $K$, and order the resulting basis with $b_1<\dotsb<b_d$ first. 
The Poincaré--Birkhoff--Witt theorem gives a basis of $\mathcal{A}(X)$ made of the corresponding nonincreasing products. 
Let $\chi_i(a)$ be the coefficient of $b_i$ in the PBW expansion of $a\in\mathcal{A}(X)$. 
Since the chosen Lie basis starts with $b_1,\dotsc,b_d$ and is completed by elements of $\ker E$, one has $\chi_i(b)=E(b)_i$ for every $b\in\mathcal{L}(X)$.
Then the desired fields are, for $j \in \{ 0, 1\}$,
\begin{equation} 
	\label{eq:BD} 
	f_j(x)=\sum_{i=1}^d\sum_{m\in\N^d} \chi_i(b_d^{m_d}\dotsb b_1^{m_1}X_j) \frac{x_1^{m_1}}{m_1!}\dotsb\frac{x_d^{m_d}}{m_d!}e_i. 
\end{equation} 
For $m=0$, \eqref{eq:BD} gives $f_j(0)=E(X_j)$, and the higher-order terms supply
the derivatives enforcing $f_b(0)=E(b)$ for every bracket~$b$.
Thus $E_f=E$ and $\ker E_f=K$.

\begin{example}
	For instance, take $d=2$ and prescribe $E(X_1) = e_1$, $E([X_1, X_0]) = e_2$ and $E(b) = 0$ for all other brackets.
	Set $b_1=X_1$, $b_2=[X_1,X_0]$ and choose an ordered basis $b_1<b_2<X_0<\dotsb$, so \eqref{eq:BD} merely records which of $b_1,b_2$ appears as a singleton once $b_2^{m_2}b_1^{m_1}X_j$ is rewritten in nonincreasing order.
	For $X_j=X_1$ no rewriting is needed, so only $m=0$ contributes and $f_1=e_1$.
	For $X_j=X_0$, the sole swap producing a short singleton is $b_1X_0=X_0b_1+[b_1,X_0]=X_0b_1+b_2$, whence the term $x_1 e_2$.
	Thus $f_0 = x_1 e_2$.
\end{example}

\paragraph{Analytic realization.}
The remaining issue is convergence.
In \M{G1}, we obtained an exact characterization of when the formal realization above is analytic.

\begin{theorem}
    Let $E:\mathcal{L}(X)\to\R^d$ be a surjective linear map.
    There exist analytic fields $f_0,f_1$ near $0$ with $E_f=E$ if and only if:
    \begin{enumerate}[label=(\roman*), leftmargin=2em, itemsep=0pt]
        \item $\ker E$ is a Lie subalgebra of $\mathcal{L}(X)$;
        \item for each finite $F\subset\mathcal{L}(X)$, there exists $C_F>0$ such that, for $n\ge1$ and $b_1,\dotsc,b_n\in F$,
        \begin{equation*}
        \left\|E\left([b_1,[\dotsc,[b_{n-1},b_n]\dotsb]]\right)\right\|
        \leq C_F^n (n-1)!.
        \end{equation*}
    \end{enumerate}
\end{theorem}

Condition \emph{(i)} is the algebraic compatibility above, and \emph{(ii)} is the factorial growth expected from Cauchy estimates. 
Together they are also sufficient and make \eqref{eq:BD} converge. 
Starting from $K$ alone, one uses the quotient map and any norm on $\mathcal{L}(X)/K$.

\sectionwithpapers{Choosing a basis}{A1,P2,G1,ODD}
\label{sec:Hall}

Now that we know that the free Lie algebra $\mathcal{L}(X)$ will play an important role, we need to understand the algebraic bases of this vector space.
For the free algebra $\mathcal{A}(X)$, there is a canonical basis, made of the set $X^*$ of monomials (or \emph{words}) over $X$, for example: 
\begin{equation*}
	1, \qquad X_0, \qquad X_1, \qquad X_0^2, \qquad X_0 X_1, \qquad X_1 X_0, \qquad X_1^3 X_0, \qquad \dotsc
\end{equation*}
For $\mathcal{L}(X)$, there is no such canonical basis.
Antisymmetry and the Jacobi identity entail many relations between Lie brackets.
For example $[X_0, X_1] = - [X_1, X_0]$, so both cannot belong to a basis simultaneously.
We present a family of bases of $\mathcal{L}(X)$ called \emph{Hall sets}.

\subsection{The free magma}

In control theory, it is common to denote by $\Br(X)$ (for ``brackets'') the \emph{free magma} on the set $X$.
It can be defined by induction: $X_0, X_1 \in \Br(X)$ and if $a, b \in \Br(X)$, then the ordered pair $(a,b)$ belongs to $\Br(X)$. 
A good way to understand its elements is to view them as rooted binary trees, with leaves labeled by $X$.
For example:
\begin{equation*}
	X_0,\qquad
	X_1,\qquad
	\begin{tikzpicture}[baseline=-0.6ex,scale=.45,
	  every node/.style={inner sep=1pt}]
	  \node {$\bullet$}
	    child { node {$X_0$} }
	    child { node {$X_1$} };
	\end{tikzpicture},
	\qquad
		\begin{tikzpicture}[baseline=-0.6ex,scale=.45,
		  every node/.style={inner sep=1pt}]
		  \node {$\bullet$}
		    child { node {$X_1$} }
		    child { node {$X_0$} };
		\end{tikzpicture},
		\qquad
	\begin{tikzpicture}[baseline=-0.6ex,scale=.45,
	  every node/.style={inner sep=1pt}]
	  \node {$\bullet$}
	    child {
	      node {$\bullet$}
	      child { node {$X_1$} }
	      child { node {$X_0$} }
	    }
	    child { node {$X_0$} };
	\end{tikzpicture},
	\qquad
	\begin{tikzpicture}[baseline=-0.6ex,scale=.45,
	  every node/.style={inner sep=1pt}]
	  \node {$\bullet$}
	    child { node {$X_0$} }
	    child {
	      node {$\bullet$}
	      child { node {$X_0$} }
	      child { node {$X_1$} }
	    };
	\end{tikzpicture},
	\qquad\ldots
\end{equation*}
We will use parentheses to write these brackets in a more compact manner:
\begin{equation*}
	X_0, \quad
	X_1, \quad 
	(X_0, X_1), \quad
	(X_1, X_0), \quad
	((X_1, X_0), X_0), \qquad
	(X_0, (X_0, X_1)), \quad \dotsc
\end{equation*}
We will also reuse the notation $\ad_a : b \mapsto (a, b)$, this time as a map from $\Br(X)$ to itself.
In particular, we will often write the last bracket as $\ad_{X_0}^2(X_1)$.

Each $b \in \Br(X)$ has a \emph{length} $\abs{b}$: its number of leaves, so that $\abs{b} = 1$ when $b \in X$ and $\abs{(a,b)} = \abs{a} + \abs{b}$.
We will also need to count the occurrences of the letters $X_0$ and $X_1$ appearing in $b$, which we denote by $n_0(b)$ and $n_1(b)$.
For example, $n_0(\ad_{X_0}^2(X_1)) = 2$.

\paragraph{Evaluation.} 

There is a natural \emph{evaluation} mapping $\eval$ from $\Br(X)$ to $\mathcal{L}(X)$ (the unique magma homomorphism extending $\id_X$).
By induction on bracket length, set $\eval(X_i) = X_i$ and $\eval((a,b)) = [\eval(a), \eval(b)]$.
This evaluation is not at all injective.
For example, due to antisymmetry, 
\begin{equation*}
	\eval (X_0, X_0) = 0 \qquad \text{and} \qquad 
	\eval ((X_1, X_0), X_0) = [[X_1, X_0], X_0] = \eval (X_0, (X_0, X_1)).
\end{equation*}

\paragraph{Factors.}

Working in $\Br(X)$ encodes the full combinatorial structure of a bracket (which is partially lost after evaluation in $\mathcal{L}(X)$).
A piece of this structure that will play an important role in the sequel is given by its (left) \emph{factors}.
For $b \in \Br(X)$, we define by induction on length its \emph{factors} as
\begin{equation*}
    \Fac(b) :=
    \begin{cases}
        \varnothing, & \text{if } b \in X, \\
        \{ a \} \cup \Fac(c), & \text{if } b = (a,c).
    \end{cases}
\end{equation*}
For example, given $a_1, a_2 \in \Br(X)$, for $b = \ad_{a_2} \ad_{a_1}^2 (X_0)$, one has $\Fac(b) = \{ a_1, a_2 \}$.

\clearpage

\subsection{Hall sets}

Hall sets provide an \emph{algorithmic way} to select, among all brackets in $\Br(X)$, subsets whose evaluations form a basis of $\mathcal{L}(X)$.

\paragraph{The algorithm.}

Already at small lengths, such a selection process is necessary.
Among the 4 brackets of length 2, since $[X_0,X_0] = 0$, $[X_1,X_1] = 0$ and $[X_0,X_1] = - [X_1, X_0]$, a Hall set will select only one: either $(X_0,X_1)$ or $(X_1,X_0)$.
A Hall set then contains only~2 of the 16 possible brackets of length 3, matching the dimension of $\mathcal{L}(X)\cap\mathcal{A}_3(X)$, etc.

\bigskip

We follow Viennot's convention of \cite{Viennot1978}, and we give examples in \cref{sec:ex-Hall}.

\begin{definition}
	\label{def:Hall}
	A \emph{Hall set} is a totally ordered subset $(\B, <)$ of $\Br(X)$ such that:
	\begin{enumerate}[label=(H\arabic*), leftmargin=3em]
	\item \label{it:H1} $X \subset \B$;
	\item \label{it:H2} for all $a,b \in \Br(X)$, $(a,b) \in \B$ if and only if
	\begin{equation*}
		a, b \in \B, \qquad
		a < b, \qquad 
		(b \in X \quad \text{or} \quad b = (b',b'') \text{ with } b' \leq a);
	\end{equation*}
	\item \label{it:H3} for all $(a,b) \in \B$, $a < (a,b)$.
	\end{enumerate}
\end{definition}

The first axiom is the initialization, the second is the selection rule, while the third constrains the order to ensure the desired properties.
For instance, \ref{it:H1} implies that $X_0, X_1 \in \B$.
Choosing $X_1 < X_0$, condition \ref{it:H2} selects $(X_1,X_0) \in \B$.
By \ref{it:H3}, one must set $X_1 < (X_1, X_0)$, so that \ref{it:H2} implies that $(X_1, (X_1, X_0)) \in \B$.
If moreover one chooses that $(X_1, X_0) < X_0$, then $((X_1, X_0), X_0) \in \B$ by \ref{it:H2}.

\paragraph{The key property.}

We already illustrated on small lengths that \cref{def:Hall} selects brackets whose evaluations are independent in $\mathcal{L}(X)$ (and span its low degree subspace).
The key feature of Hall sets is that this property is true for the full set: their images under~$\eval$ are algebraic bases of $\mathcal{L}(X)$.
One has the following result due to Viennot in \cite{Viennot1978}.

\begin{proposition}
	\label{prop:viennot}
	Let $(\B,<)$ be a Hall set on $X$.
	Then $\eval(\B)$ is a basis of $\mathcal{L}(X)$.
\end{proposition}

From now on, we will most often identify elements of a Hall set with their image under~$\eval$.
This is harmless and lightens many equations.

\paragraph{Factorization.}

The Hall axioms impose much more than linear independence.
In particular, iterating the selection rule \ref{it:H2} along the right branch of a Hall element yields a canonical factorization, which will be an important structural tool in the sequel.

\begin{lemma}
    For $b \in \B$, there exist unique $r \in \N$, $m_1, \dotsc, m_r \geq 1$, $a_1 <  \dotsb < a_r \in \B$, and $X_i \in X$ such that
    \begin{equation}
        \label{eq:b-factorization}
        b = \ad_{a_r}^{m_r} \dotsb \ad_{a_1}^{m_1} (X_i).
    \end{equation}
    We call this expression of $b$ its \emph{factorization}, and one has $\Fac(b) = \{ a_1, \dotsc, a_r \}$.
    We call~$X_i$ the \emph{seed} of $b$ and we use the notation $\seed(b) := X_i \in X$.
    
    When $b \in X$, its factorization is just $b = X_i$, so $r = 0$, $\Fac(b) = \varnothing$ and $\seed(b) = b$.
\end{lemma}

In fact, the factorization of a Hall element is also a great way to write it.
For example, we will prove in \cref{sec:obs-results} obstruction results concerning the brackets
\begin{equation*}
	\ad_{((X_1, X_0), X_0)}^2(X_0)
	\quad \text{or} \quad 
	\ad_{(X_1, X_0)}^2 \ad_{X_1}^2(X_0)
	\quad \text{or} \quad 
	\ad_{\ad_{X_1}^3(X_0)}^2 (X_0), \quad 
	\dotsc
\end{equation*}

\subsection{Examples of Hall sets}
\label{sec:ex-Hall}

Viennot's definition (which was also known to Shirshov \cite{Shirshov1962}, albeit with an opposite convention) leaves considerable freedom in the choice of the order.
In fact, part of Viennot's contribution is the unification of previously separate constructions.

Let us give a few examples to illustrate what one can do with it.
Their detailed constructions will not be needed in the sequel, but the notation \eqref{eq:Mnu-Wk} is important.

\paragraph{Length-compatible Hall sets.}
Historically, Hall sets were introduced by Marshall Hall in \cite{Hall1950}, from ideas implicit in the work \cite{Hall1933} of Philip Hall concerning group theory.
In these constructions, as in Bourbaki \cite{Bourbaki1989}, the order satisfies the stronger condition
\begin{equation}
	\label{eq:H3-length}
	\forall a,b \in \B, \quad a < b \Rightarrow \abs{a} \leq \abs{b}. 
\end{equation}
We call Hall sets satisfying \eqref{eq:H3-length} \emph{length-compatible} Hall sets.
Shorter brackets come first, and one is free to order brackets of the same length.
This makes existence transparent: choose such an order on $\Br(X)$, start from $X$ by \ref{it:H1}, and add pairs $(a,b)$ by increasing length whenever they satisfy \ref{it:H2}.
Condition \ref{it:H3} is automatic since $\abs{a}<\abs{(a,b)}$.

\paragraph{The Lyndon basis.}
Another celebrated example is the Chen--Fox--Lyndon basis \cite{ChenFoxLyndon1958}, whose order comes from the lexicographic order on words.
A \emph{Lyndon word} is a nonempty word which is strictly smaller than each of its nontrivial cyclic rotations.
For example, with $X_1<X_0$, the words $X_1X_0$ and $X_1X_1X_0$ are Lyndon words, whereas $X_1X_0X_1$ is not.
A recursive bracketing of these words yields a Hall set, ordered by the words obtained by forgetting the parentheses.
Unlike length-compatible orders, this order can place arbitrarily long brackets before a letter: here $X_0$ is maximal.

\paragraph{A basis adapted to control theory.}
In \M{P2}, we understood that neither the length-compatible nor the Lyndon sets were adapted to the study of controllability, so we built a Hall set $\B^\star$, better suited to the formal expansions presented in \cref{sec:computing-state}.
Its order is defined using a sequence of rules.
First, as in the Lyndon set, $X_0$ is maximal (which reflects the particular role played by $f_0$).
Second, for other brackets, the order is not required to be compatible with length but rather with $n_1(b)$, so that the brackets are ordered according to the powers of the control, in the manner of a Taylor expansion.

For instance, $\B^\star$ contains
\begin{equation}
	\label{eq:Mnu-Wk}
	M_0 := X_1, \qquad
	M_{\nu+1} := (M_\nu, X_0), \qquad 
	W_k := \ad_{M_{k-1}}^2(X_0),
\end{equation}
for $\nu\geq0$ and $k\geq1$, with $M_0<M_1<\dotsb<W_1<W_2<\dotsb<X_0$.

The good brackets $M_\nu$ describe the linearized dynamics ($n_1(M_\nu) = 1$), while the bad brackets $W_k$ carry the quadratic obstructions ($n_1(W_k)= 2$).
More generally, in $\B^\star$, it is rather easy (at least for $n_1(b) \le 5$) to distinguish good and bad brackets\footnote{\label{foot:good}Our terminology is unrelated to Agrachev's notion of a ``good Lie bracket'' in \cite{Agrachev2024}; see \cref{sec:agrachev-good}.}.
The factor-parity Hall sets presented in \cref{sec:factor-parity} pursue this idea further, by organizing the whole basis according to the distinction between good and bad brackets.

\paragraph{Endless possibilities.}
In \M{A1}, we constructed several other Hall sets to understand how the choice of the Hall order affects the \emph{structure constants} of the associated basis (see \cref{sec:structure-constants}).
We constructed examples of Hall sets exhibiting the smallest possible worst-case growth, or conversely the largest possible worst-case growth.
Thus the Hall axioms allow very different \emph{quantitative} behaviors too.

\funnysubsection{Factor-parity Hall sets}{The Good, the Bad and the Parity}
\label{sec:factor-parity}

In \M{ODD}, we introduced Hall sets which distinguish \emph{good} and \emph{bad} brackets\textsuperscript{\ref{foot:good}} at every order, using the \emph{parity} of the multiplicities in their factorization.

\bigskip

We start from a partition $X=X_\good\sqcup X_\bad$ of the alphabet.
For our control system, we will take $X_\good=\{X_1\}$ and $X_\bad=\{X_0\}$.
Indeed, the control allows us to move in both directions along $\pm f_1$, whereas time only moves forward along $+f_0$.
The definition below also makes sense for larger alphabets, in particular with several control letters.

\begin{definition}
    \label{def:factor-parity}
    We say that a Hall set $(\B,<)$ is a \emph{factor-parity} Hall set if it admits a partition $\B=\B_\good\sqcup\B_\bad$ such that
    \begin{itemize}
        \item $\B_\good<\B_\bad$, i.e.\ every good bracket is smaller than every bad bracket;
        \item for every $b\in\B$, with factorization \eqref{eq:b-factorization},
        \begin{equation}
            \label{eq:factor-parity}
            b\in\B_\good
            \quad\Longleftrightarrow\quad
            \begin{cases}
                a_1,\dotsc,a_r\in\B_\good,\\
                \seed(b)\in X_\good\text{ or some }m_j\text{ is odd}.
            \end{cases}
        \end{equation}
    \end{itemize}
\end{definition}

The rule is recursive and recovers the prescribed partition on $X$.
For longer brackets, factor-parity is more subtle than a parity test on the total numbers $n_0(b)$ and $n_1(b)$ of letters: it looks recursively at the multiplicities of the Hall factors.
Brackets with the same multidegree may therefore have opposite status.

Such Hall sets exist for any partition of $X$, and one still has some freedom to tune their order.
In fact, we proved in \M{ODD} that one can impose any \ref{it:H3}-compatible order within $\B_\good$ and $\B_\bad$.
In the sequel of this manuscript, we will sometimes choose an order for which $X_0$ is maximal within $\B_\bad$, and such that
\begin{equation}
    \label{eq:good-degree-order}
    \forall a,b\in\B_\good,\qquad n_1(a)<n_1(b)\ \Rightarrow\ a<b.
\end{equation}

\begin{example}
    \label{ex:factor-parity-quadratic}
    Every factor-parity Hall set contains the brackets of \eqref{eq:Mnu-Wk}, with
    \begin{equation*}
        M_0<M_1<\dotsb<X_0,\qquad
        M_\nu\in\B_\good,\qquad W_k\in\B_\bad.
    \end{equation*}
    For $M_{\nu+1}$ and $W_k$, the single good factor has multiplicity one and two, respectively.
    The factor-parity rule \eqref{eq:factor-parity} also shows that, for $1\leq j\leq k$,
    \begin{equation*}
        \ad_{X_1}^{2k}(X_0),\qquad
        Q_{j,k,k}:=\ad_{M_{k-1}}^2\ad_{M_{j-1}}^2(X_0),\qquad
        \ad_{\ad_{X_1}^3(X_0)}^2(X_0),
    \end{equation*}
    also belong to every factor-parity Hall set and are bad.

    Under \eqref{eq:good-degree-order}, it also contains
    \begin{equation*}
        Q_{1,1,3}:=\ad_{M_2}\ad_{X_1}^3(X_0)\in\B_\good,
        \qquad
        Q_{1,2,2}:=\ad_{M_1}^2\ad_{X_1}^2(X_0)\in\B_\bad.
    \end{equation*}
    Both have $(n_1,n_0)=(4,3)$, but their good factors have different multiplicities.
    Counting letters alone cannot distinguish them.
    This is precisely the distinction between Kawski's controllable quartic example in \cite{Kawski1987_Necessary} and one of the quartic obstructions of \cref{thm:results-quartic}.
\end{example}

The analytic interpretation comes in \cref{lem:xi-bad>=0}: the coordinates of the second kind associated with bad brackets are nonnegative.
This is the main reason for defining badness recursively through the factorization rather than from letter counts alone.
Good brackets will instead provide the two-sided motions used in \cref{sec:sufficient}.

The rule also makes $\B_\good$ factor-stable, meaning that every factor of a good bracket is good.
Hence $\vect\B_\bad$ is a Lie subalgebra by \cref{lem:comp-fac-subalg} below.

\subsection{Structure constants}
\label{sec:structure-constants}

Let $(\B,<)$ be a Hall set on $X$.
By \cref{prop:viennot}, $\B$ is an algebraic basis of the vector space~$\mathcal{L}(X)$.
To use this basis effectively, one needs to understand how the Lie bracket acts on it: \emph{given $a < b \in \B$, what is the decomposition of $[a,b]$ on $\B$?}

Two aspects will matter later: qualitatively, which basis elements occur, to control the cross terms in our drift arguments; quantitatively, how large their coefficients are, to ensure convergence properties.
These questions are the main focus of \M{A1}.

\paragraph{Definition.}

Given  $z \in \mathcal{L}(X)$, we write
\begin{equation*}
	z = \sum_{b \in \B} \langle z, b \rangle_\B b
	\qquad \text{and} \qquad
	\norm{z}_\B := \sum_{b \in \B} \abs{\langle z, b \rangle_\B}.
\end{equation*}
The \emph{structure constants} of $\mathcal{L}(X)$ relative to $\B$ are the numbers $\langle [a,b], c \rangle_\B$ for $a,b,c \in \B$.

\paragraph{Qualitative properties.}

The first question is qualitative: which elements of $\B$ are involved in the decomposition of $[a,b]$ on $\B$, i.e.\ which structure constants are non-zero?

By \ref{it:H2}, when $a < b$ and ($b \in X$, or $b = (b',b'')$ with $b' \leq a$), $(a,b) \in \B$, so the decomposition of $[a,b]$ on $\B$ is simply itself.
Otherwise, one must iterate the Jacobi identity~\eqref{eq:jacobi}.
For example, in a length-compatible Hall set with $X_1<X_0$, let $a = X_1$ and $b=(X_0,\ad_{X_1}^2(X_0))$.
Then $(a,b)\notin\B$, while Jacobi gives
\begin{equation*}
	[a,b] = [[X_1,X_0], \ad_{X_1}^2(X_0)] + [X_0, \ad_{X_1}^3(X_0)],
\end{equation*}
where both terms on the right belong to $\B$.
One can prove that this algorithm always terminates (see \cite[Section 9]{Reutenauer2003} or \M[Section 2]{A1}).
It entails the following property.

\begin{lemma}
	For any $a < b \in \B$, if $(a,b) \notin \B$, then $[a,b] \in \vect \eval \{ (a',b') \in \B \mid a < a' \}$.
\end{lemma}

In \M{A1}, we developed new concepts (alphabetic subsets, relative folding) to better understand this algorithm.
In \M{G1}, we used them to prove the following structural lemma, which is used in Step \ref{it:proof-algebra} of \cref{sec:proof-drift}.

\begin{lemma}
	\label{lem:comp-fac-subalg}
	Let $B \subset \B$ with $\Fac(B) \subset B$.
	Then $\vect (\B \setminus B)$ is a Lie subalgebra of $\mathcal{L}(X)$.
\end{lemma}

\paragraph{Quantitative properties.}

The second question is quantitative: how large can the coefficients in the decomposition of $[a,b]$ on $\B$ be?
The naive algorithm first yields the following general bound (see \M[Theorem 2.1]{A1}).

\begin{proposition}
	For any $a < b \in \B$, one has $\norm{[a,b]}_\B \le 2^{2^{\frac{n(n+1)}{2}}}$ where $n := \abs{a} + \abs{b}$.
\end{proposition}

Using our new concepts, we obtained the following much sharper bound.

\begin{proposition}
	For any $a < b \in \B$, one has $\norm{[a,b]}_\B \le \lfloor e(\abs{b}-1)! \rfloor$.
\end{proposition}

This bound is valid for every Hall set and is optimal in this generality.
For particular Hall sets (e.g.\ length-compatible or Lyndon), we obtained sharper geometric bounds.
However, factorial growth is still \emph{too large} to ensure the convergence of the analytic vector-field series in \eqref{eq:ZMf0}.
What we need there is instead geometric growth in $n_0$ when $n_1$ remains bounded.
Exploiting this asymmetry between $X_0$ and $X_1$, we proved the following estimate, which is the one used to obtain convergence.

\begin{proposition}
	\label{prop:asym-growth}
	For any $M \ge 1$, there exists a constant $C_M \ge 1$ such that, for any $a < b \in \B$ with $n_1(b) \leq M$, one has $\norm{[a,b]}_\B \le C_M^{n_0(b)}$.
\end{proposition}

\sectionwithpapers{Computing the state}{P1,P2,H1}
\label{sec:computing-state}

From \cref{sec:Lie}, we know that the control-affine system \eqref{eq:syst} is characterized by the evaluations at~$0$ of the iterated Lie brackets of $f_0$ and $f_1$.
To establish controllability results, we started looking for a way to compute the state $x(t;u)$ from these values $f_b(0)$ for $b \in \B$, a basis of $\mathcal{L}(X)$.

\subsection{Linearization through observables}
\label{sec:koopman}

System \eqref{eq:syst} is a nonlinear ODE, which makes the explicit integration of the system difficult in the general case.
There is a very old idea due to Koopman \cite{Koopman1931} and Carleman \cite{Carleman1932} that one can somehow \emph{linearize} a nonlinear ODE by considering its effect on \emph{observables}.
The fundamental observation is that, for any \emph{observable} $\varphi \in C^\infty(\Omega;\R)$,
\begin{equation}
	\label{eq:ddt-phi-x}
	\frac{\dd}{\dd t} \varphi(x(t;u)) = (f_0(x(t;u)) + u(t) f_1(x(t;u))) \cdot \nabla \varphi(x(t;u))
\end{equation}
and this is a linear equation with respect to $\varphi$.

This gives the idea to consider the space of operators $\End(C^\infty(\Omega;\R))$.
In this space, one has for example the operators $f_0 \cdot \nabla$ and $f_1 \cdot \nabla$.
Fix $T > 0$ and $u \in L^1(0,T)$.
For $t \in [0,T]$, consider the operator $L_t \in \End(C^\infty(\Omega;\R))$ defined as
\begin{equation*}
	(L_t \varphi)(p) := \varphi(x(t;u,p)).
\end{equation*}
From \eqref{eq:ddt-phi-x}, we obtain (in some sense which can be made rigorous),
\begin{equation}
	\label{eq:Lt}
	\frac{\dd}{\dd t} L_t = L_t (f_0 \cdot \nabla + u(t) f_1 \cdot \nabla),
\end{equation}
where the product is here understood as a product in $\End(C^\infty(\Omega;\R))$ (so a composition of operators).
Hence $L_t$ satisfies a linear differential equation, in an infinite-dimensional space.
This operator formulation is also the starting point of the \emph{chronological calculus}~\cite{AgrachevGamkrelidze1979}.

From a PDE analyst's point of view, this idea is just the \emph{method of characteristics} but executed in the opposite direction: nonlinear ODE $\leadsto$ linear PDE.

\subsection{The universal control system}

The evolution equation \eqref{eq:Lt} is linear, but still involves the specific differential operators $f_0 \cdot \nabla$ and $f_1 \cdot \nabla$.
The \emph{universal control system} approach replaces them by the free non-commutative unknowns $X_0$ and~$X_1$.
The resulting formal equation can be solved once and then specialized to any pair of vector fields.

This approach originates in Chen's work~\cite{Chen1954} on iterated integrals of paths, was imported into control theory by Fliess \cite{Fliess1976} and developed by Kawski and Sussmann in \cite{Kawski2002_Combinatorics,KawskiSussmann1997}.
A closely related formalism is the \emph{chronological calculus} of Agrachev and Gamkrelidze~\cite{AgrachevGamkrelidze1979} which expresses the flow of a nonstationary vector field using time-ordered series whose homogeneous terms are universal noncommutative Lie polynomials.

\paragraph{Non-commutative formal power series.}
Let $\widehat{\mathcal{A}}(X)$ be the \emph{degree-completion} of the free algebra~$\mathcal{A}(X)$.
Elements of $\mathcal{A}(X)$ are polynomials, whereas elements of $\widehat{\mathcal{A}}(X)$ are power series.
One writes $a \in \widehat{\mathcal{A}}(X)$ as a series $a = \sum_n a_n$, with $a_n \in \mathcal{A}_n(X)$.
The coefficients may be arbitrarily large.
For example, 
\begin{equation*}
	\sum_{n \ge 0} (n!)^2 (X_1 + X_0)^n  \in \widehat{\mathcal{A}}(X).
\end{equation*}
For any $a \in \widehat{\mathcal{A}}(X)$ with $a_0=0$, one can use the usual series to define $\exp(a)$ and $\log(1+a)$ degree by degree in $\widehat{\mathcal{A}}(X)$.
For example, $\exp(X_0) = \sum_{n \ge 0} X_0^n / n! \in \widehat{\mathcal{A}}(X)$.

\paragraph{The formal differential equation.}
Given $T > 0$ and $u \in L^1(0,T)$, we consider the formal differential equation in $\widehat{\mathcal{A}}(X)$:
\begin{equation}
\label{eq:x-formelle}
	\dot{y}(t) = y(t) (X_0 + u(t) X_1)
	\quad \text{and} \quad 
	y(0) = 1.
\end{equation}
One can think of $y(t)$ as a universal formal propagator.

Its solution is defined degree by degree as $y(t) = \sum_n y_n(t)$, where $y_n(t) \in \mathcal{A}_n(X)$ and
\begin{equation}
\label{eq:x-rec}
	y_0(t) \equiv 1, \qquad
	y_{n+1}(0) = 0, \qquad
	\dot{y}_{n+1}(t) = y_n(t) (X_0 + u(t) X_1).
\end{equation}
In the particular case $u(t) \equiv 1$, we can solve \eqref{eq:x-rec} explicitly and obtain 
\begin{equation*}
	y(t) = \sum_{n \ge 0} \frac{t^n}{n!} (X_0+X_1)^n = \exp(t(X_0+X_1)).
\end{equation*}
Outside of the constant-control case, the computations quickly get tedious without appropriate tooling. 
For instance, if $u(t) = t$,
\begin{equation*}
	y(t) = 1 + \biggl(t X_0 + \frac{t^2}{2} X_1\biggr) + \biggl( \frac{t^2}{2} X_0^2 + \frac{t^3}{3} X_0 X_1 + \frac{t^3}{6} X_1 X_0 + \frac{t^4}{8} X_1^2 \biggr) + \dotsb
\end{equation*}

\subsection{Four expansions of the universal system}
\label{sec:compute-4}

We now discuss four complementary ways to compute the solution to \eqref{eq:x-formelle}.
The Chen series gives the most explicit coefficients, the Magnus series reveals the Lie structure of the logarithm, Sussmann's product provides recursively computable coordinates, and our last expansion is tailored to expansions in powers of the control.

For the sequel, the two main families of coordinates will be the $\xi_b$, whose values and signs can often be computed explicitly, and the $\eta_b$, better suited to our control expansions.

\paragraph{The Chen series.}
The most direct way to express the solution to \eqref{eq:x-formelle} is the Chen series \cite{Chen1954,Chen1957}, brought into control theory by Fliess \cite{Fliess1976,Fliess1981}, called Volterra series in~\cite{AgrachevGamkrelidze1979}.
Iterating \eqref{eq:x-rec}, we obtain
\begin{equation*}
	y(t;u) = \sum_{w \in X^*} \left(\int_0^t u_w\right) w 
\end{equation*}
where $\int_0^t u_\varnothing = 1$ by convention and for a word $w = a_1 \dotsb a_n$, we set
\begin{equation*}
\int_0^t u_w := \int_{0 < t_1 < \dotsb < t_n < t} u_{a_1}(t_1) \dotsb u_{a_n}(t_n) \dd t_1 \dotsb \dd t_n
\end{equation*} 
where $u_{X_0} := 1$ and $u_{X_1} := u$.
A strong advantage of this representation is that the coefficients $\int_0^t u_w$ are extremely simple to compute.
A strong drawback is that it under-exploits the underlying Lie-algebraic structure of the problem.

\paragraph{The Magnus series.}
In \cite{Magnus1954}, Magnus derived a formula to represent the solutions to linear differential equations as exponentials.

Since $y_0(t) = 1$, we can define $Z(t) := \log y(t) \in \widehat{\mathcal{A}}(X)$, so that $y(t) = \exp Z(t)$.
The deep structural observation is that $Z(t)$ is then actually a \emph{formal Lie series}, i.e.\ $Z(t) \in \widehat{\mathcal{L}}(X)$, the subspace of $a \in \widehat{\mathcal{A}}(X)$ such that $a_n \in \mathcal{A}_n(X) \cap \mathcal{L}(X)$ for each $n \ge 0$.
Magnus derived an explicit universal series for $Z(t)$ in terms of iterated integrals and Lie brackets; see \M[Section 2.3]{P1} for the precise (albeit nasty) formula.
The important point here is that the logarithm of the solution is a Lie series.

Once given a homogeneous basis $\B$ of $\mathcal{L}(X)$, one can express this as
\begin{equation*}
	y(t) = \exp (Z(t)) = \exp \left( \sum_{b \in \B} \zeta_b(t,u) b \right)
\end{equation*}
where the $\zeta_b$ are functionals (of $t$ and $u$) depending only on the basis $\B$.
They are called \emph{coordinates of the first kind}.

Expressing the state as the exponential of a Lie series yields a much sparser formula for $y(t)$.
The main drawback here is that the coefficients $\zeta_b$ are far from being easy to compute (there is no direct explicit formula).

\paragraph{Sussmann's infinite product.}
In a dual manner to the Magnus representation (exponential of a sum), Wei and Norman proposed in \cite{WeiNorman1964} a representation of solutions to linear systems as a product of exponentials.

Given a totally ordered homogeneous basis $(\B,<)$ of $\mathcal{L}(X)$, one can write
\begin{equation*}
	y(t) = \overleftarrow{\prod_{b\in \B}} \exp \bigl(\xi_b(t,u) b\bigr)
\end{equation*}
where the $\xi_b$ are functionals (of $t$ and $u$) depending only on the basis $\B$.
They are called \emph{coordinates of the second kind}.

Sussmann understood in \cite{Sussmann1986} that, if one computes the Wei--Norman representation in a Hall set, one can get extremely elegant recursive formulas for the $\xi_b$.
This is linked with an algebraic fact called \emph{Lazard elimination} \cite{Lazard1960}.
One has $\xi_b(0,u) = 0$ for all $b \in \B$ and
\begin{equation}
    \label{eq:xi-factorization}
	\dot{\xi}_{X_0} = 1, \qquad 
	\dot{\xi}_{X_1} = u, \qquad
	\dot{\xi}_b = \frac{(\xi_{a_r})^{m_r}}{m_r!} \dotsb \frac{(\xi_{a_1})^{m_1}}{m_1!} \dot{\xi}_{X_i}
\end{equation}
when $b = \ad_{a_r}^{m_r} \dotsb \ad_{a_1}^{m_1}(X_i)$ as in \eqref{eq:b-factorization}.

For instance, for the brackets $M_0 = X_1$, $M_{\nu+1} = \ad_{M_\nu}^1(X_0)$ and $W_k = \ad_{M_{k-1}}^2(X_0)$ of~\eqref{eq:Mnu-Wk}, denoting by $u_j$ the $j$-th iterated primitive vanishing at $0$ of the control $u$, one has
\begin{equation}
	\label{eq:xi-Mnu-Wk}
	\xi_{M_\nu}(t,u) = u_{\nu+1}(t)
	\qquad \text{and} \qquad 
	\xi_{W_k}(t,u) = \tfrac 12 \int_0^t u_k^2(s) \dd s.
\end{equation}
More generally, the following lemma motivates the parity rule in \cref{def:factor-parity}.

\begin{lemma}
	\label{lem:xi-bad>=0}
    In a factor-parity Hall set with $X_\good=\{X_1\}$ and $X_\bad=\{X_0\}$, every bad bracket satisfies $\xi_b(t,u)\geq0$ for all $t \in [0,T]$ and $u \in L^1(0,T)$.
\end{lemma}

\paragraph{Our intermediate formula.} 

For our main purpose, namely expansions of $x(t;u)$ in powers of the control, we introduced in \M[\S2.4]{P1} an intermediate representation.
It combines the classical variation-of-constants factorization of chronological calculus \cite{AgrachevGamkrelidze1979} with a Magnus expansion, in a form which we called \emph{Magnus in the interaction picture}.
Our motivation is that, even for real-analytic vector fields, and even after restricting to first order with respect to $u$, the usual Magnus series cannot be summed; see \cref{ex:no-trunc-zeta}.
Our formula is of the form:
\begin{equation*}
	y(t) = \exp(t X_0) \exp\bigl(\mathcal{Z}(t)\bigr)
	\quad \text{where} \quad 
	\mathcal{Z}(t) = \sum_{b \in \B \setminus \{ X_0 \}} \eta_b(t,u) b
\end{equation*}
where the $\eta_b$ are functionals (of $t$ and $u$) depending only on the basis $\B$.
We call them \emph{coordinates of the pseudo-first kind}.
The main advantage of this expansion is that it enjoys better convergence properties for our purpose; see \cref{cor:int-pic-conv}.

\subsection{From formal expansions to vector fields}

So far, everything has taken place in the algebra of formal power series.
At that level, \emph{there is no convergence issue}: all four formulas are exact identities, defined degree by degree, regardless of the size of their coefficients.

\bigskip

Our goal, however, is to use the linearization principle of \cref{sec:koopman} to substitute $f_0,f_1$ for $X_0,X_1$ and thereby obtain formulas for the actual state $x(t;u)$.
This changes the problem completely.
A Lie bracket of length $n$ may involve $n-1$ derivatives of the vector fields, and for analytic vector fields its size can naturally grow like $n!$.
The coefficients of the formal expansions must compensate this growth.

\paragraph{A systematic comparison.}

We devoted \M{P1} to this passage from formal identities to genuine vector fields.
For each of the four expansions, we proved finite-order approximation formulas and remainder estimates, and then studied what happens when one lets the truncation order tend to infinity.
We considered several regimes (nilpotent systems, matrices, analytic vector fields, \dots) and also truncations according to the powers of the control.
This analysis led both to convergence results and to counterexamples to convergence statements suggested in the literature.

For the purposes of this manuscript, the main conclusions are summarized in \cref{tab:convergence-expansions}.

\begin{table}[htbp]
\centering
\small
\renewcommand{\arraystretch}{1.7}
\setlength{\tabcolsep}{5pt}
\begin{tabular}{|l|c|c|c|c|}
\hline
& \textbf{Chen}
& \textbf{Magnus}
& \textbf{Sussmann}
& \textbf{Interaction} \\
\hline
Formula & $\sum (\int_0^t u_w) w$ & $\exp (\sum \zeta_b b)$ & $\overleftarrow{\prod}
    \exp(\xi_b b)$ & $\exp(tX_0) \exp(\sum \eta_b b)$ \\
\hline
Lie-intrinsic
& No & Yes & Yes & Yes \\
\hline
Coordinates & $\int_0^t u_w$ & $\zeta_b$ & $\xi_b$ & $\eta_b$ \\
\hline
Coordinates explicit
& Yes & No & Yes & No \\
\hline
Full series: matrices
& Global & Local & Local & Local \\
\hline
Full series: analytic fields
& Local & No & Local & No \\
\hline
Fixed control degree $n_1\leq M$
& Yes & No & Yes & Yes \\
\hline
\end{tabular}
\caption{Main convergence properties after substituting vector fields in the four formal expansions. Here ``local'' means under appropriate smallness assumptions.}
\label{tab:convergence-expansions}
\end{table}

Four points are worth emphasizing.

\begin{enumerate}
	\item \textbf{Nilpotence does not automatically imply convergence.}
	
	One might expect Lie-nilpotence to remove all convergence issues, since sufficiently long Lie brackets vanish.
	This is indeed true for the intrinsic Magnus and Sussmann expansions, already for smooth vector fields.
	
	It is false for Chen--Fliess.
	Its terms involve compositions of differential operators rather than only Lie brackets.
	In \M{P1}, we construct a $C^\infty$ vector field $f_0$ for which the Chen series diverges (even with $f_1 = 0$).
	
	The interaction picture exhibits yet another behavior.
	Under the natural \emph{semi-nilpotence} assumption, the corresponding finite Lie expansion is exact for analytic vector fields, but this statement can fail in the $C^\infty$ category.

\bigskip

	\item \textbf{Analyticity does not rescue the Magnus series.}

	For analytic vector fields, Chen--Fliess converges locally.
	It is tempting to expect the sparser, Lie-algebraic Magnus expansion to behave at least as well.
	
	It does not.
	In \M{P1}, we construct analytic $f_0,f_1$ for which the Magnus expansion diverges for arbitrarily small times and controls, even at the level of the flows.
	
	More strikingly for us, the difficulty persists after expanding with respect to the control: already the infinite series containing only the terms \emph{linear} in $u$ may diverge.

	\begin{counterexample}
		\label{ex:no-trunc-zeta}
		There exist $f_0, f_1 \in \mathfrak{X}(\Omega)$ with $f_0(0) = 0$ such that the series
		\begin{equation*}
			\sum_{n_1(b) = 1} \zeta_b(t,u) f_b 
		\end{equation*}
		does not converge in $C^0(\Omega;\R^d)$ for any $t > 0$ for the control $u(t) = t$.
	\end{counterexample}
	
	\item 
	\textbf{Truncating in the control restores convergence of our expansion.}
	
	This last failure is precisely why we introduced the interaction-picture expansion.
	Its full series does not converge in general either.
	However, for every fixed $M$, the infinite sum
	\begin{equation*}
	\mathcal{Z}_M(t,f,u)
	:=
	\sum_{1 \le n_1(b)\leq M}
	\eta_b(t,u) f_b
	\end{equation*}
	\emph{does} converge for analytic vector fields, despite containing arbitrarily long brackets.
	
	Moreover, truncating at $n_1(b)\leq M$ produces an error of order $M+1$ with respect to the control.
	Analogous convergent infinite subproducts and remainder estimates hold for Sussmann's expansion.
	For scalar-input systems, \M{P1} further gives sharper estimates involving the primitive of $u$, hence a negative Sobolev-type norm rather than the size of $u$ itself.
	
	This asymmetric convergence (bounded degree in $X_1$, but unbounded degree in $X_0$) is the one we will exploit throughout the sequel.
	
	\item 
	\textbf{The full Sussmann product nevertheless converges.}
	
	One question remained open after \M{P1}: does Sussmann's \emph{full} infinite product converge for analytic vector fields?
	
	We recently proved in \M{H1} that it does, locally, for an arbitrary Hall set.
	This is perhaps unexpected: even for matrices the product only converges locally, while analytic iterated Lie brackets can grow factorially.
	
	The proof cannot rely on estimates depending only on the bracket length.
	Instead, one must keep the complete Hall factorization of each bracket, tune the loss of analytic radius to this recursive structure, and compare it with the decay of the corresponding coordinate $\xi_b$.
	The final estimate is obtained through an energy (or partition-function) argument organized along Lazard elimination.
\end{enumerate}

\paragraph{Which expansion will we use?}

The full convergence theorem for Sussmann's product is conceptually satisfying, but the interaction-picture expansion is better suited to our controllability problem.
It gives an \emph{additive} expansion organized by powers of the control, with a quantitative remainder after every fixed degree.

We now turn to the resulting representation of $x(t;u)$.

\funnysubsection{Recovering the state from evaluated Lie brackets}{Back to the Origin}
\label{sec:compute-origin}

In \M[Section 8]{P1}, we establish the following formula, which is the starting point of our results.
Let us fix vector fields $f_0, f_1 \in \mathfrak{X}(\Omega)$ with $f_0(0) = 0$, and a Hall set $(\B,<)$ on $X$.

\begin{theorem}
	\label{thm:x=ZMf0}
	Let $M \ge 1$.
	For $T > 0$ and $u \in L^1(0,T)$ small enough,
	\begin{equation}
		\label{eq:x=ZM0}
		x(t;u) = \mathcal{Z}_M(t,f,u)(0) + \mathcal{O}\left(\|u_1\|_{L^{M+1}}^{M+1} + |x(t;u)|^{1+\frac 1 M} \right)
	\end{equation}
	where
	\begin{equation}
		\label{eq:ZMf0}
		\mathcal{Z}_M(t,f,u) = \sum_{1 \le n_1(b) \le M} \eta_b(t,u) f_b.
	\end{equation}
\end{theorem}

There are two error terms in \eqref{eq:x=ZM0}:
\begin{itemize}
\item The first term, of the form $\|\cdot\|^{M+1}$, is typical of writing a Taylor expansion of $x(t;u)$ with respect to $u$.
It comes from the fact that we have been forced to replace the (non-converging) full series $\mathcal{Z}(t,f,u)$ by its truncation $\mathcal{Z}_M$ to only brackets satisfying $1 \le n_1(b) \le M$.
Here, the exact norm used involves the primitive $u_1$ of $u$, so is a kind of $W^{-1,M+1}$ norm of $u$.
This weak norm is optimal for scalar-input systems, and helps us obtain sharp necessary conditions for STLC.
For multi-input systems, one must replace it with a stronger norm such as $\|u\|_{L^1}^{M+1}$.

\item The second term, of the form $\mathcal{O}(|x(t;u)|^{1+\frac 1 M})$ is highly unusual.
For small times, controls and states, it is $o(|x(t;u)|)$ so we will always be able to somehow ``absorb'' it in the left-hand side when studying STLC.

This term comes from writing $x(t;u) \approx e^{\mathcal{Z}_M(t,f,u)} e^{t f_0}(0)$, using that $e^{t f_0}(0) = 0$ and then replacing the time-1 flow $e^g(0)$ by $g(0) + \mathcal{O}(\|g\| |g(0)|)$ by Grönwall.
The advantage is that we have a formula from only the $f_b(0)$ (not the full $f_b$).

\end{itemize}

A difficulty is that the right-hand side of \eqref{eq:ZMf0} is \emph{not} a finite sum.
Already for $M = 1$, there is an infinite number of $b \in \B$ such that $n_1(b) = 1$.
For example, when $X_0 < X_1$, these are the $\ad_{X_0}^\nu(X_1)$ for $\nu \ge 0$.
Hence the sum is infinite, and contains arbitrarily long Lie brackets.
To prove its convergence, one must prove that the coefficients $\eta_b(t,u)$ are sufficiently small.
Using the asymmetric growth estimate of the structure constants relative to an arbitrary Hall set (\cref{prop:asym-growth}), we prove in \M{P1} the following estimate.

\begin{proposition}
	Let $M \ge 1$.
	There exists $C_M > 0$ such that, for any $T > 0$, $t \in [0,T]$, $u \in L^1(0,T)$, and any $b \in \B$ with $n_1(b) \le M$,
	\begin{equation*}
		\abs{\eta_b(t,u)} \le \frac{C_M^{\abs{b}}}{\abs{b}!} t^{n_0(b)} \norm{u}_{L^1}^{n_1(b)}.
	\end{equation*}
\end{proposition}

For $b \in \B$, $f_b$ is an iterated Lie bracket of length $\abs{b}$, so contains up to $\abs{b}-1$ derivatives of $f_0, f_1$.
For real-analytic vector fields, these grow roughly like $\abs{b}!$.
Hence, the previous result entails the absolute convergence of $\mathcal{Z}_M(t,f,u)$.

\begin{corollary}
	\label{cor:int-pic-conv}
	For $T > 0$ and $u \in L^1(0,T)$ small enough, the series \eqref{eq:ZMf0} converges absolutely in the sense of real-analytic vector fields.
\end{corollary}

\subsection{Relating two families of coordinates}

Equations \eqref{eq:x=ZM0}-\eqref{eq:ZMf0} achieve our goal: we have a formula to express $x(t;u)$, which depends on the vector fields only through the values of the $f_b(0)$, and on the control only through some universal coordinates $\eta_b(t,u)$ which we can study for all systems at once.

To gain some intuition on these coordinates, we compare them with the easily computable coordinates of the second kind $\xi_b$.
Equating the two expansions, we obtain 
\begin{equation}
	\label{eq:eta-xi-prod}
	\exp(t X_0) \exp \Big(\sum_{b\in \B \setminus \{ X_0\}} \eta_b(t,u) b \Big)
	=
	\overleftarrow{\prod_{b\in \B}} \exp \bigl(\xi_b(t,u) b\bigr).
\end{equation}
Since $\xi_{X_0}(t,u) = t$, assuming that $X_0$ is maximal in $\B$ lets us cancel $\exp(tX_0)$ from both sides.
This is compatible with the factor-parity rule, as explained in \cref{sec:factor-parity}.
The $\eta_b$ are then related to the $\xi_b$ through a kind of iterated Baker--Campbell--Hausdorff formula.
We proved in \M{P2} the following result.

\begin{lemma}
	\label{lem:eta=xi}
	Let $(\B,<)$ be a Hall set on $X$ in which $X_0$ is maximal.
	For all $b \in \B \setminus \{ X_0 \}$, $T > 0$, $u \in L^1(0,T)$ and $t \in [0,T]$,
	\begin{equation*}
		\eta_b(t,u) = \xi_b(t,u) +
	 	\sum_{\substack{q\ge2\\
	 	b_1\ge\cdots\ge b_q\in\B\setminus\{X_0\}}}
	 	c_b(b_1,\dots,b_q)
	 	\xi_{b_1}(t,u)\cdots\xi_{b_q}(t,u).
	\end{equation*}
	For each fixed $b$, the sum is finite.
	Moreover, if $c_b(b_1,\dotsc,b_q) \neq 0$, then $b$ occurs in the decomposition on the Hall basis $\B$ of an iterated Lie bracket involving each $b_i$ once.
	In particular, $n_0(b_1) + \dotsb + n_0(b_q) = n_0(b)$ and $n_1(b_1) + \dotsb + n_1(b_q) = n_1(b)$.
\end{lemma}

Thus the transformation is triangular in the control degree: the correction to $\xi_b$ only involves products of lower-degree coordinates.
In applications, it is often more important to know which products can occur than to compute all their coefficients.

\begin{example}
	As an example, such Hall sets contain the brackets $M_\nu$ and $W_k$ of \eqref{eq:Mnu-Wk}.
	For $W_2=\ad_{M_1}^2(X_0) = (M_1, M_2)$, the BCH formula
	\begin{equation*}
		\exp(A) \exp(B) = \exp(A+ B + \tfrac12 [A,B] + \dotsb)
	\end{equation*}
	used in \eqref{eq:eta-xi-prod} leads to
	\begin{equation*}
		\eta_{W_2}
		=
		\xi_{W_2}
		+\tfrac12\xi_{M_0}\xi_{M_3}
			\langle[M_3,M_0],W_2\rangle_{\B}
		+\tfrac12\xi_{M_1}\xi_{M_2}
			\langle[M_2,M_1],W_2\rangle_{\B}.
	\end{equation*}
	The Jacobi identity \eqref{eq:jacobi} gives $1$ and $-1$ for these two coefficients, and therefore
	\begin{equation}
		\label{eq:etaW2}
		\eta_{W_2}
		=
		\xi_{W_2}
		+\tfrac12 \xi_{M_0} \xi_{M_3}
		-\tfrac12 \xi_{M_1} \xi_{M_2}.
	\end{equation}
	Thus the positivity of $\xi_{W_2}$ does not directly imply that of $\eta_{W_2}$.
	However, each correction contains either $\xi_{M_0}$ or $\xi_{M_1}$, whose final values will later be related to the state.
\end{example}

\sectionwithpapers{Proving necessary conditions}{JDE,P2,INT,P2Q,ODD}
\label{sec:necessary}

As in the examples of \cref{sec:intro-examples}, the idea is to identify conditions under which the set of reachable states is contained in a half-space, because some component of the state is positive for any choice of the control.
We call this an \emph{obstruction to controllability}.

In a series of papers \M{JDE}, \M{P2}, \M{INT}, \M{P2Q}, \M{ODD} (2017--2026), we developed a systematic method to conjecture and prove obstructions to controllability, based on the notion of \emph{drift}, recovering all known obstructions under a common framework, and proving many new ones (see \cref{sec:obs-results}).

\funnysubsection{Drift obstructions to controllability}{Gone with the Drift}
\label{sec:obs-drift}

We fix some regularity index $m \ge -1$, and we study $W^{m,\infty}_0$-STLC (recall \cref{def:STLC}).
One can choose $m = 0$ if one is only interested in the historical $L^\infty$-STLC notion.
	
\paragraph{The geometric assumption.}
Let $(\B,<)$ be a factor-parity Hall set with $X_1$ good, $X_0$ bad and maximal.
Let $\bb \in \B$ (called the \emph{bad bracket}) and $\mathcal{N} \subset \B$ (called the \emph{neutralizing set}), chosen such that $\xi_\bb(t,u) \ge 0$ for all $t,u$.
Our necessary conditions have the form
\begin{equation}
	\label{eq:necessary}
	W^{m,\infty}_0\text{-STLC} \quad \Rightarrow \quad f_\bb(0) \in \mathcal{N}(f)(0) = \vect \{ f_a(0) \mid a \in \mathcal{N} \}.
\end{equation}
Recalling the coordinate-invariant \emph{system kernel} point of view of \cref{sec:kernel}, this can equivalently be stated as $\bb \in K_f + \vect \mathcal{N}$.

As an example, Sussmann's famous necessary condition of \cite{Sussmann1983} is of the form \eqref{eq:necessary} with $m = 0$, the bad bracket $\bb = \ad_{X_1}^2(X_0)$ and the neutralizing set $\mathcal{N} = \{ b \in \B \mid n_1(b) = 1 \}$.

\paragraph{The notion of drift.}

The proof consists in establishing that, if $f_\bb(0) \notin \mathcal{N}(f)(0)$, the state of the system \emph{drifts} in the direction of $f_\bb(0)$.
Roughly speaking, its component in this direction is bounded from below by the nonnegative coordinate $\xi_\bb$, up to a small loss and a superlinear remainder.
The precise notion is the following.

\begin{definition}
	We say that system \eqref{eq:syst} has ``\emph{a drift along $f_\bb(0)$ parallel to $\mathcal{N}(f)(0)$ as $T \to 0$ and $\|u\|_{W^{m,\infty}} \to 0$}'' when there exist $C,\beta > 0$ such that, for all $\varepsilon > 0$, for small enough $T > 0$ and $u \in W^{m,\infty}_0(0,T)$,
	\begin{equation}
		\label{eq:def-drift}
		\mathbb{P}x(T;u) \ge (1-\varepsilon) \xi_\bb(T,u) - C |x(T;u)|^{1+\beta},
	\end{equation}
	where $\mathbb{P} : \R^d \to \R$ is linear with $\mathbb{P} f_\bb(0) = 1$ and $\mathbb{P} f_a(0) = 0 $ for all $a \in \mathcal{N}$.
\end{definition}

The presence of a drift contradicts $W^{m,\infty}_0$-STLC because it forbids explicit movements.
Indeed, since $\xi_\bb(T,u)\ge0$, \eqref{eq:def-drift} yields $\mathbb{P}x(T;u)\ge-C|x(T;u)|^{1+\beta}$, so that $x^\star=-\delta f_\bb(0)$ is unreachable for $0<\delta\ll1$.
More generally, to first order, the reachable set lies in the half-space $\{\mathbb{P}x\ge0\}$.
A drift therefore provides not only an obstruction to STLC, but also a first-order description of the unreachable set, consistent with the local convexity of the reachable set of most known sufficient conditions based on tangent vectors \cite{Frankowska1986,Kawski1987_Survey}.

\begin{example} \label{ex:easy}
    To illustrate the definition, consider the system
    \begin{equation*}
        \begin{cases}
            \dot{x}_1 = u \\
            \dot{x}_2 = x_1 \\
            \dot{x}_3 = x_1^2 - x_2^2 - x_1^3 - 4 u x_1.
        \end{cases}
    \end{equation*}
	Written in the form \eqref{eq:syst}, $\ad_{f_1}^2(f_0)(0) = 2 e_3 \notin \vect \{ \ad_{f_0}^\nu(f_1)(0) \mid \nu \ge 0 \} = \R e_1 + \R e_2$.
    Hence this system fails Sussmann's necessary condition mentioned above.
    
    Using the notations $u_1$ and $u_2$ for the first and second primitives of $u$, explicit integrations lead to $x_1(t) = u_1(t)$, $x_2(t) = u_2(t)$ and
    \begin{equation*}
        x_3(t) = \int_0^t u_1^2 - \int_0^t u_2^2 - \int_0^t u_1^3 - 2 x_1^2(t).
    \end{equation*}
    By the Cauchy--Schwarz inequality $\norm{u_2}_{L^2}^2 \le T^2 \norm{u_1}_{L^2}^2$.

    Let $\mathbb{P} : x \mapsto \frac{1}{2} x_3$.
    Let $\bb = \ad_{X_1}^2(X_0)$.
	Since $\xi_\bb(t,u) = \frac 12 \int_0^t u_1^2$, we have
    \begin{equation*}
        \mathbb{P} x(T;u) \geq \left(1-T^2 - \|u_1\|_{L^\infty}\right) \xi_\bb(T,u) - x_1^2(T).
    \end{equation*}
    Thus, for small time and control, this estimate yields \eqref{eq:def-drift}.
    The term $-2x_1^2(t)$ in $x_3(t)$ produces the superlinear remainder $-x_1^2(T)$ above.
    Such a remainder cannot in general be avoided; allowing it makes the notion invariant under changes of coordinates.
\end{example}

\subsection{How to conjecture a drift?}

In \cref{ex:easy}, the drift was obvious by explicit integrability.
In general, we need a more robust approach to conjecture and prove drifts.
The method starts from the representation formula of \cref{thm:x=ZMf0} that we derived for the state, where $u_1$ is the primitive of $u$:
\begin{equation}
	\label{eq:x=ZMf0-bis}
	x(t;u) = \sum_{1 \le n_1(b) \le M} \eta_b(t,u) f_b(0) + \mathcal{O}\left(\|u_1\|_{L^{M+1}}^{M+1} + |x(t;u)|^{1+\frac 1 M} \right).
\end{equation}
One then chooses the parameters as follows.

\begin{enumerate}
	\item \textbf{Choice of the bad bracket $\bb$.}
	Guided by the intuition that $\eta_b(t,u) \approx \xi_b(t,u)$ of \cref{lem:eta=xi}, one first chooses a bad bracket $\bb$ for which $\xi_\bb(t,u) \ge 0$ for all $t, u$.
	By \cref{lem:xi-bad>=0}, in a factor-parity Hall set, it corresponds to choosing $\bb \in \B_\bad$.
		
	For example, the bracket $\bb = W_2 = \ad_{(X_1, X_0)}^2(X_0)$ identified by Kawski \cite{Kawski1987_Necessary} and at the heart of \cref{ex:W2} satisfies $\xi_\bb(t,u) = \frac 12 \int_0^t u_2^2$, where $u_2$ is the primitive of $u_1$.
	
	\item \textbf{Choice of the threshold $M$.}
	Then, one must determine the truncation index $M$ used in \eqref{eq:x=ZMf0-bis}.
	The requirement is to choose $M$ large enough such that 
	\begin{equation}
		\label{eq:coerc-interp}
		\| u_1 \|_{L^{M+1}}^{M+1} \lesssim \| u \|_{W^{m,\infty}}^{M+1-n_1(\bb)} \xi_\bb(t,u).
	\end{equation}
	Heuristically, this is an \emph{interpolation inequality}, which bounds the remainder by a product of the \emph{weak norm-like quantity} corresponding to the coercivity of $\xi_\bb$, and the \emph{strong norm} corresponding to the smallness hypothesis on the control.
	In $W^{m,\infty}_0$-STLC, we may assume that $\| u \|_{W^{m,\infty}}$ is small, so the remainder will be negligible with respect to $\xi_\bb$.
	
	For $\bb = W_2 = \ad_{(X_1, X_0)}^2(X_0)$ and $M = 2$, we used in \cref{ex:W2} the inequality
	\begin{equation*}
		\| u_1 \|_{L^3}^3 \lesssim \| u \|_{W^{1,\infty}} \xi_\bb(t,u) = \tfrac 12 \|u\|_{W^{1,\infty}} \| u_2 \|_{L^2}^2.
	\end{equation*}
	Writing $\varphi = u_2$, one can rather read this as:
	\begin{equation*}
		\| \varphi' \|_{L^3} \lesssim \| \varphi''' \|_{L^\infty}^{\frac 13} \| \varphi \|_{L^2}^{\frac 23}
	\end{equation*}
	which is exactly an interpolation inequality of Gagliardo--Nirenberg--Sobolev type.
	
	\item \textbf{Choice of the neutralizing set $\mathcal{N}$.}
	One must now decide what to do with the other brackets $a \in \B$ such that $n_1(a) \le M$.
	Brackets $a$ for which one expects that $\eta_a(t,u) = o(\xi_\bb(t,u))$ will anyhow end up being absorbed.
	The other ones must be added to the set $\mathcal{N}$ of neutralizing brackets.
	To understand whether $\eta_a(t,u) = o(\xi_\bb(t,u))$, a good rule of thumb is to rely again on the intuition that $\eta_a \approx \xi_a$, and to determine whether $\xi_a = o(\xi_\bb)$.
	
	One crude option is to choose $\mathcal{N} := \{ a \in \B \mid 1 \le n_1(a) \le M,\ a \neq \bb \}$.
	This leads to non-sharp necessary conditions, but is a first step in understanding whether the chosen bad bracket $\bb$ can indeed lead to a drift (under stringent conditions).
		
	For example, for $m = 0$ and the bad bracket $\bb = W_2 = \ad_{(X_1, X_0)}^2(X_0)$, Kawski proved in~\cite{Kawski1987_Necessary} that one could use the neutralizing set
	\begin{equation*}
		\mathcal{N} := \left\{ M_\nu,\ \ad_{X_0}^\nu(\ad_{X_1}^3(X_0)) \mid \nu \ge 0 \right\}.
	\end{equation*}
	This set does not contain the cubic bracket $a = \ad_{(X_1,X_0)} \ad_{X_1}^2(X_0)$.
	And indeed $\xi_a = \tfrac 12 \int u_1^2 u_2 \lesssim \|u\|_{L^\infty} \| u_2 \|_{L^2}^2$ so it is automatically absorbable.	
\end{enumerate}

\subsection{How to prove a drift?}
\label{sec:proof-drift}

Once $m$, $\bb$, $M$ and $\mathcal{N}$ are chosen, we explain what types of arguments are needed to establish the drift.
First, we assume that $f_\bb(0) \notin \mathcal{N}(f)(0)$.

\begin{enumerate}
	\item 
	
	\textbf{Projection.} Under this assumption, there exists a linear map $\mathbb{P} : \R^d \to \R$ such that $\mathbb{P} f_\bb(0) = 1$ and $\mathbb{P} f_a(0) = 0$ for all $a \in \mathcal{N}$.
	Applying $\mathbb{P}$ to \eqref{eq:x=ZMf0-bis},
	\begin{equation*}
		\mathbb{P}x(t;u) = \eta_\bb(t,u) + \sum_a \eta_a(t,u) \mathbb{P}f_a(0) +
		 \mathcal{O}\left(\|u_1\|_{L^{M+1}}^{M+1} + |x(t;u)|^{1+\frac 1 M} \right)
	\end{equation*}
	where the sum is indexed by $\{ a \in \B \mid 1 \le n_1(a) \le M,\ a \neq \bb \} \setminus \mathcal{N}$.
	The last term $|x(t;u)|^{1+1/M}$ is already of the form allowed in \eqref{eq:def-drift} with $\beta = \frac 1 M$.
	
	\item \label{it:proof-algebra}
	
	\textbf{Algebraic arguments.}
	Using \cref{lem:eta=xi}, we know that
	\begin{equation*}
		\eta_\bb = \xi_\bb + \sum_{q \ge 2} \text{(coefficients) } \xi_{b_1} \dotsb \xi_{b_q}.
	\end{equation*}
	An important step in the proof is to determine which coefficients are non-zero (i.e.\ which cross terms really appear).
	This is a purely algebraic step, totally independent of the considered system, fully depending on the structure constants of the Hall set.
	
	The important intuition is the following.
	Consider $B := \Fac^*(\bb)$, the set of iterated factors of $\bb$ (i.e.\ the closure under $\Fac$ of $\{\bb\}$).
	This is a factor-stable subset of $\B$.
	Hence, by \cref{lem:comp-fac-subalg}, $\vect (\B \setminus B)$ is a Lie subalgebra.
	Hence each cross term must involve at least one $\xi_a$ with $a \in \Fac^*(\bb) \setminus \{ \bb \}$.
	These are exactly the coordinates that the geometric step below will have to estimate.
	
	For example, for $\bb = W_2$, $\Fac^*(W_2) \setminus \{W_2\} = \{ M_0, M_1 \}$ and \eqref{eq:etaW2} shows that $\eta_{W_2}-\xi_{W_2}$ is a combination of $\xi_{M_0}\xi_{M_3}$ and $\xi_{M_1}\xi_{M_2}$, so that each cross term indeed involves either $\xi_{M_0} = u_1$ or~$\xi_{M_1} = u_2$.
	
	\item \textbf{Geometric arguments.}
	This step, in contrast, crucially concerns the considered system and the geometric assumption that $f_\bb(0) \notin \mathcal{N}(f)(0)$.
	In the system kernel vocabulary, this is $\bb \notin K_f + \vect \mathcal{N}$.
	The idea here is that this geometric assumption actually entails many other relations.
	
	For instance, it entails that $X_1 \notin K_f$. 
	Indeed, since $X_0 \in K_f$, if $X_1 \in K_f$, since $K_f$ is a Lie subalgebra, we would have $\bb \in K_f$.
	Geometrically, one has $f_1(0) \neq 0$.
	Using this information in \eqref{eq:x=ZM0} yields a bound on $\xi_{X_1}(t,u)$.
	
	More generally, for any $a \in \Fac^*(\bb) \setminus \{ \bb \}$, we obtain using similar arguments an estimate of the form
	\begin{equation*}
		\xi_a(t,u) = \mathcal{O}(|x(t;u)|) + \mathcal{O}(\text{higher order terms wrt $u$}).
	\end{equation*}
	These estimates play a key role in our method.
	We call them \emph{closed-loop estimates}, because they estimate some coordinates $\xi$ (related to the control) from the measurement of the state $x(t;u)$.
	
	For $\bb = W_2$, they are fully explicit.
	The geometric assumption entails that $f_{M_0}(0)$ and $f_{M_1}(0)$ are linearly independent.
	We deduce from \cref{thm:x=ZMf0} that
	\begin{equation}
		\label{eq:closed-loop-W2}
		|u_1(t)| + |u_2(t)| 
		= |\xi_{M_0}(t)| + |\xi_{M_1}(t)| 
		\lesssim |x(t;u)| + \|u_1\|_{L^2}^2 + t^{\frac12} \|u_2\|_{L^2}.
	\end{equation}
	
	Once substituted in the formula for $\eta_\bb - \xi_\bb$, the closed-loop estimates split the cross terms into two kinds: terms involving $|x(t;u)|$, which are absorbed by Young's inequality, and pure control remainders, which are left to the analytic step.
	
	For $\bb = W_2$, we obtain
	\begin{equation*}
		|\eta_{W_2} - \xi_{W_2}| 
		\lesssim |x(t;u)| \cdot \norm{u_2}_{L^2} + t \norm{u_2}_{L^2}^2 + \norm{u_1}_{L^2}^3.
	\end{equation*}
	By Young's inequality and smallness of $t$, the first two terms are bounded by $\varepsilon \xi_{W_2}(t,u) + C_\varepsilon |x(t;u)|^2$, which is of the form allowed in \eqref{eq:def-drift}.
	The last term is left to the analytic step.

	\item \label{it:proof-interpolation}

	\textbf{Analytic arguments.}
	It remains to absorb the pure control remainders: the main remainder $\|u_1\|_{L^{M+1}}^{M+1}$ and those left by the geometric step.
	They must be bounded by $\varepsilon \xi_\bb(t,u)$, since $\xi_\bb$ is the only coercive quantity at hand.
	This requires interpolation inequalities whose high-order factor is a norm of the control assumed to be small, and whose low-order factor is the coercive quantity $\xi_\bb$ itself.
	
	For $\bb = W_2$, the Gagliardo--Nirenberg inequality applied to $\varphi = u_2$ yields
	\begin{equation*}
		\|u_1\|_{L^3}^3 \lesssim \|u\|_{W^{1,\infty}} \|u_2\|_{L^2}^2
		= 2 \|u\|_{W^{1,\infty}} \xi_{W_2}(t,u).
	\end{equation*}
	This absorbs the main remainder when the control is small in $W^{1,\infty}$.
	
	More generally, when $\bb = \ad_{M_{\nu-1}}^{2k}(X_0)$, $\xi_\bb = \frac{1}{(2k)!} \int_0^t u_\nu^{2k}$, and so behaves like the $2k$-th power of a $W^{-\nu,2k}$ negative Sobolev norm.
	
	Outside of this specific family, one needs new ideas.
	For example, in \M{P2Q}, we consider the quartic bracket $\bb = Q_{1,2,2} := \ad_{M_1}^2\ad_{M_0}^2(X_0)$, for which
	\begin{equation*}
		\xi_\bb(t,u) = \tfrac14 \int_0^t u_1^2 u_2^2.
	\end{equation*}
	In~\M{INT}, I developed interpolation inequalities whose low-order factor is precisely such a product of derivatives.
	Applied to $\varphi = u_2$, they yield
	\begin{equation}
		\label{eq:INT-P2Q}
		\|\varphi'\|_{L^5} \lesssim \|\varphi'''\|_{L^\infty}^{\frac15} \|\varphi\varphi'\|_{L^2}^{\frac25},
		\qquad\text{hence}\qquad
		\|u_1\|_{L^5}^5 \lesssim \|u\|_{W^{1,\infty}} \xi_\bb(t,u).
	\end{equation}
	This absorbs the main remainder for $M = 4$ and controls small in $W^{1,\infty}$.
	
	More generally, the difficulty is to find an interpolation inequality adapted to the actual coercivity $\xi_\bb$ of the bad bracket.
\end{enumerate}

\subsection{Selected obstruction results}
\label{sec:obs-results}

Let us give some examples of what the method yields.
Here $\B$ denotes any\footnote{The obstruction results of \M{P2} and \M{P2Q} were originally stated and proved in the basis $\B^\star$, mentioned in \cref{sec:ex-Hall}, which is not a factor-parity Hall set.
However, since they concern bad brackets which belong both to $\B^\star$ and to any factor-parity Hall set $\B$, they take the same form in such a Hall set~$\B$.
Indeed, the relevant coordinates and neutralizing subspaces are unchanged, as justified in \cref{app:Hall-transfer}.} factor-parity Hall set with $X_1$ good and $X_0$ bad.
We use the brackets $M_\nu$ and $W_k$ of \eqref{eq:Mnu-Wk}, and write
\begin{equation}
    \label{eq:S_I}
    S_I(f)(0) := \vect \{ f_a(0) \mid a \in \Br(X),\ n_1(a) \in I \}
    \quad \text{and} \quad
    S_r(f)(0) := S_{\{r\}}(f)(0).
\end{equation}
In particular, $S_1(f)(0)$ is the controllable subspace of the linearized system.
For $r \ge 1$, $S_r(f)(0)$ is linked with the Taylor expansion of order $r$ of $x(t;u)$ with respect to $u$.

\bigskip

The results below are organized in three parts.
We first study the quadratic obstructions linked with the brackets $W_k$, keeping track of how the possible compensations depend on the norm imposed on the control.
We then move to higher-order bad brackets, where new positive coercivities lead to new interpolation problems.
Finally, we trade this fine description of the neutralizing sets for a result covering every bad bracket in a factor-parity Hall set, under stronger geometric assumptions.

\subsubsection{Quadratic obstructions}

The first obstruction was identified by Sussmann \cite[Proposition 6.3]{Sussmann1983}.
He proved that $L^\infty$-STLC requires $f_{W_1}(0) \in S_1(f)(0)$.
Kawski then identified the obstruction associated with $W_2$ and proved in \cite{Kawski1987_Necessary} the necessary condition
\begin{equation}
    \label{eq:results-W2}
    f_{W_2}(0) \in S_1(f)(0)
    + \vect \{ f_{\ad_{X_0}^\nu (P)}(0) \mid \nu \in \N \},
    \qquad P := \ad_{X_1}^3(X_0).
\end{equation}
Both of these results were obtained using the Chen--Fliess series.

\bigskip 

Motivated by these 1980s results on the first quadratic brackets $W_1$ and $W_2$, and by observations by Brockett \cite{Brockett2013} in 2013 on linear-quadratic systems, we set out to investigate whether \emph{all} quadratic brackets $W_k$ generated obstructions.
In our early work \M{JDE}, we obtained the following result.
This work introduced a few key concepts (allowing the norm of the control to vary, and using interpolation inequalities), but did not yet benefit from the framework presented above.
In particular, instead of the nice formula of \cref{thm:x=ZMf0}, we used explicit manipulations similar to a kind of finite Sussmann product.

\begin{theorem}
	\label{thm:JDE}
	Let $k \ge 1$.
	If \eqref{eq:syst} is $W^{2k-3,\infty}_0$-STLC, then $f_{W_k}(0) \in S_1(f)(0)$.
\end{theorem}

An easy takeaway message is: if \eqref{eq:syst} is smoothly-STLC, then $S_2(f)(0) \subset S_1(f)(0)$.
Years later, building upon the abstract framework exposed above, we derived in \M{P2} a much simpler proof of the following more general statement.

\begin{theorem}
	\label{thm:P2-Wk}
    Let $k \ge 1$ and $m \geq -1$.
    If \eqref{eq:syst} is $W^{m,\infty}_0$-STLC, then
    \begin{equation}
        \label{eq:results-quadratic}
        f_{W_k}(0) \in S_{\intset{1,\pi(k,m)}\setminus\{2\}}(f)(0),
        \qquad
        \pi(k,m) := 1+\left\lceil \frac{2k-2}{m+1} \right\rceil.
    \end{equation}
    Here $\pi(1,-1)=1$ and $\pi(k,-1)=+\infty$ for $k>1$.
\end{theorem}

For $m\geq0$, this cutoff is simply the smallest integer $M$ allowed by the interpolation requirement \eqref{eq:coerc-interp}.
With $m = 2k-3$, it recovers \cref{thm:JDE}.
For $m = 0$, it yields:
\begin{equation*}
    f_{W_k}(0) \in S_1(f)(0)+S_{\intset{3,2k-1}}(f)(0),
\end{equation*}
proving a conjecture of Kawski dating back to \cite[p.\ 63]{Kawski1986} in 1986.

Increasing the regularity of the control lowers the cutoff and reduces the possible compensations.
The cutoff $\pi(k,m)$ is optimal, but the list of neutralizing brackets within each stratum of fixed $n_1$ can be further reduced.
As examples, we recover exactly \eqref{eq:results-W2} for $W_2$ and give a similarly explicit list for $W_3$.

Let us give a typical example of a system to which such results apply.

\begin{example}
	Given $k, q \ge 3$, Kawski considered in \cite[System (32)]{Kawski1987_Survey} the system
	\begin{equation*}
	    \begin{cases}
	        \dot{x}_1=u \\
	        \dot{x}_2=x_1 \\
	        \dots \\
	        \dot{x}_{k}=x_{k-1}\\
	        \dot{x}_{k+1}=x_{k}^2- x_1^q.
	    \end{cases}
	\end{equation*}
	Written in the form \eqref{eq:syst}, it satisfies:
	\begin{equation*}
	    f_{M_{j-1}}(0)=e_j \text{ for } j \in \intset{1,k}, \quad f_{W_{k}}(0)=2 e_{k+1}, \quad 
	    f_{\ad_{X_1}^q(X_0)}(0)=- q! e_{k+1}
	\end{equation*}
	and $f_b(0)=0$ for any other $b \in \B$.
	
	Kawski proved in \cite[Proposition 5.1]{Kawski1987_Survey} that this system is not $L^\infty$-STLC when $q \ge 2^{k+1}$.
	\cref{thm:P2-Wk} entails that it is not $L^\infty$-STLC as soon as $q > 2k-1$.
	\cref{thm:P2-Wk} also allows much more general perturbations than the simple term $x_1^q$.
\end{example}

\subsubsection{Beyond the quadratic order}

Stefani generalized in \cite{Stefani1985} Sussmann's obstruction in a different direction: for all $r \geq 1$, $L^\infty$-STLC requires
\begin{equation}
	\label{eq:results-stefani}
    f_{\ad_{X_1}^{2r}(X_0)}(0) \in S_{\intset{1,2r-1}}(f)(0).
\end{equation}
We recover these conditions in \M{P2}, even for $W^{-1,\infty}$-STLC, with a 2-page proof.

\bigskip 

For the two families \eqref{eq:results-quadratic} and \eqref{eq:results-stefani} above, the coercive quantity $\xi_\bb$ is a power of a negative Sobolev norm, so classical Gagliardo--Nirenberg interpolation suffices.
Higher-order bad brackets can instead produce different positive functionals, and this is where new interpolation inequalities are needed.

First, in \M{P2}, we proved the following result related to a sextic bracket.

\begin{theorem}
	\label{thm:sextic}
    Let $P := \ad_{X_1}^3(X_0)$.
    If \eqref{eq:syst} is $L^\infty$-STLC, then
\begin{equation*}
    f_{\ad_P^2(X_0)}(0) \in
    \vect \{ f_a(0) \mid a \in \B,\ 1\leq n_1(a)\leq 7,\ a\neq \ad_P^2(X_0) \}.
\end{equation*}
\end{theorem}

This sextic obstruction involves the weird-looking quantity $\int_0^T (\int_0^t u_1^3)^2\dd t$.
It extends to arbitrary analytic vector fields a negative result observed in \cite[Section 6]{Kawski1987_Survey} for the example
\begin{equation*}
	\begin{cases}
		\dot{x}_1 = u \\
		\dot{x}_2 = x_1 \\
		\dot{x}_3 = x_1^3 \\
		\dot{x}_4 = x_3^2 - x_2^8.
	\end{cases}
\end{equation*}
By \cref{thm:sextic}, even if one replaced $x_2^8$ by $x_1^8$, this system would still not be $L^\infty$-STLC.

\bigskip

Second, in \M{P2Q}, we study the two-parameter family
\begin{equation}
	\label{eq:qjkk}
    Q_{j,k,k} := \ad_{M_{k-1}}^2\ad_{M_{j-1}}^2(X_0),
    \qquad 1\leq j\leq k.
\end{equation}
For $j<k$, its coordinate is $\xi_{Q_{j,k,k}}=\frac14\int_0^T u_j^2u_k^2$.
For $j=k$, it is $\frac1{24}\int_0^T u_j^4$.
Recall that $u_j$ denotes the $j$-th primitive of the control.

\begin{theorem}
    \label{thm:results-quartic}
    Let $1\leq j\leq k\leq 2j$ be integers.
    If \eqref{eq:syst} is $L^\infty$-STLC, then
	\begin{equation*}
	    f_{Q_{j,k,k}}(0) \in
	    \vect \{ f_a(0) \mid a\in\B,\ 1\leq n_1(a)\leq 2j+2k-1,\ a\neq Q_{j,k,k} \}.
	\end{equation*}
\end{theorem}

More generally, for $W^{m,\infty}_0$-STLC with $m\geq0$ and $k\leq 2j+m$, the cutoff is
\begin{equation*}
    M(j,k,m)=3+\left\lceil\frac{2(j+k-2)}{m+1}\right\rceil.
\end{equation*}
Again, this cutoff is determined from \eqref{eq:coerc-interp} and is optimal.
Apart from $j=k=1$, which is Stefani's quartic obstruction, these conditions are new.
When $k>2j+m$, an additional geometric assumption is needed (for example that $f_{W_j}(0) = 0$, see \M{P2Q}).
The product coercivity is precisely what motivates the interpolation inequalities of \cref{sec:interpolation}.

\begin{example}
	The following system is not $L^\infty$-STLC:
	\begin{equation*}
		\begin{cases}
			\dot{x}_1 = u \\
			\dot{x}_2 = x_1 \\
			\dot{x}_3 = x_1^2 x_2^2 - x_1^6.
		\end{cases}
	\end{equation*}
	Indeed, the relevant brackets are $f_{Q_{1,2,2}}(0) = 4 e_3$ and $f_{\ad_{X_1}^6(X_0)}(0) = - 6! e_3$.
\end{example}

\subsubsection{From families to a classification}

The preceding results give rather fine information for specific families of bad brackets.
Working precisely at low orders allowed us in particular to obtain in \M{P2Q} a precise classification of brackets up to degree four in $X_1$, which we present in \cref{sec:suff4}.

Motivated by the classification of brackets of arbitrary order, we started working in a complementary direction: obtaining coarser results, but valid for the full Hall set.
In~\M{ODD}, we introduced the factor-parity Hall sets of \cref{sec:factor-parity} to obtain such results.
Here is the necessary-condition side of this result, stated in our scalar-input setting.

\begin{theorem}
    \label{thm:necessary-all}
    Let $\B=\B_\good\sqcup\B_\bad$ be a factor-parity Hall set, with $X_1$ good and $X_0$ bad.
    Let $\bb\in\B_\bad$ and assume that
    \begin{equation}
    	\label{eq:necessary-no-other}
        \forall a\in\B_\bad\setminus\{\bb\},\qquad f_a(0)=0.
    \end{equation}
    If \eqref{eq:syst} is small-state-STLC, then
    \begin{equation*}
        f_\bb(0)\in\vect\{f_a(0)\mid a\in\B_\good\}.
    \end{equation*}
\end{theorem}

This result justifies the name $\B_\bad$, since all such brackets must satisfy some kind of compensation condition in $L^\infty$-STLC systems.
The proof involves finding a suitable \emph{sub-system}, as in \cref{sec:embedded}.
We will see conversely in \cref{thm:suff-all} that the brackets of $\B_\good$ are indeed good.

\begin{example}
	Consider the system
	\begin{equation*}
		\begin{cases}
			\dot{x}_1 = u \\
			\dot{x}_2 = x_1^3 \\
			\dot{x}_3 = u x_2^3.
		\end{cases}
	\end{equation*}
	The only non-zero brackets in $\B$ at $0$ are, using the notation $P := \ad_{X_1}^3(X_0)$,
	\begin{equation*}
		f_{X_1}(0) = e_1, \qquad
		f_{P}(0) = 6 e_2, \qquad 
		f_b(0) = - 72^2 e_3
	\end{equation*}
	for the bad bracket $b := \ad_P^2 \ad_{X_1}^4(X_0)$.
	Hence it is not $L^\infty$-STLC by \cref{thm:necessary-all}.
	Indeed,
	\begin{equation*}
		\frac{\dd}{\dd t} \Phi(x(t)) = 3 x_1^4 x_2^2
		\qquad \text{for} \qquad 
		\Phi(x) := x_1 x_2^3 - x_3
	\end{equation*}
	which corresponds to a drift since it entails that $-x_3 \ge -x_1 x_2^3$.
\end{example}

The previous example being of very small dimension, one could have guessed the nonlinear quantity $\Phi$ to prove the drift.
But luck is not always enough.

\begin{example}
	Consider the system
	\begin{equation*}
		\begin{cases}
			\dot{x}_1 = u \\
			\dot{x}_2 = x_1^3 \\
			\dot{x}_3 = x_1^8 x_2 \\
			\dot{x}_4 = x_1^3 x_2 x_3 \\
			\dot{x}_5 = x_1^3 x_4.
		\end{cases}
	\end{equation*}
	Is it $L^\infty$-STLC?
	Using the notation $P := \ad_{X_1}^3(X_0)$ and $h_j := \ad_P^j \ad_{X_1}^8(X_0)$, the only non-zero brackets in~$\B$ at $0$ are:
	\begin{equation*}
		f_{X_1}(0) = e_1, \quad 
		f_P(0) = 6 e_2, \quad 
		f_{h_1}(0) = 6\cdot 8! e_3, \quad 
		f_{h_3}(0) = -3 \cdot 6^3 \cdot 8! e_4, \quad 
		f_{h_4}(0) = 8 \cdot 6^4 \cdot 8! e_5.
	\end{equation*}
	Moreover, $X_1, P, h_1, h_3 \in \B_\good$ while $h_4 \in \B_\bad$.
	Thus it is not $L^\infty$-STLC!
	Indeed,
	\begin{equation*}
		\frac{\dd}{\dd t}\Phi(x(t))
		= x_1^8 x_2^4
		\geq 0
		\qquad \text{for} \qquad 
		\Phi(x) := x_2^3 x_3 - 3 x_2 x_4 + 3 x_5,
	\end{equation*}
	which is much harder to guess!
\end{example}

\subsection{New interpolation inequalities}
\label{sec:interpolation}

The need for interpolation inequalities mentioned above in Step \ref{it:proof-interpolation} of \cref{sec:proof-drift} led me to develop in \M{INT} the following generalization of the one-dimensional Gagliardo--Nirenberg inequalities of \cite{Gagliardo1959,Nirenberg1959}, in which the low-order Sobolev norm is replaced by a more general coercive quantity, expressed as the norm of a pointwise product.

\begin{theorem}
	\label{thm:interpolation}
    Let $p,q,r \in [1,\infty]$. 
    Let $\kappa \geq 1$, $0 \leq k_1 \leq \dotsb \leq k_\kappa \leq j < m$ be integers.
    Set $k^\star := (k_1+\dotsb+k_\kappa)/\kappa$.
    Assume that
    \begin{equation*}
    	\frac{j-k^\star}{m-k^\star} \leq \theta \leq 1
        \qquad \text{and} \qquad
        \frac1p-j = \theta\left(\frac1r-m\right)
        +(1-\theta)\left(\frac{1}{q\kappa}-k^\star\right).
    \end{equation*}
    Then, for $\varphi \in C^\infty_c(\R;\R)$,
    \begin{equation*}
        \|D^j\varphi\|_{L^p}
        \lesssim \|D^m\varphi\|_{L^r}^{\theta}
        \|D^{k_1}\varphi\dotsb D^{k_\kappa}\varphi\|_{L^q}^{(1-\theta)/\kappa}.
    \end{equation*}
\end{theorem}

For $\kappa=1$, this is precisely the celebrated usual inequality.
When $\kappa > 1$, heuristically, the product factor behaves like a derivative of (possibly fractional) order $k^\star$ measured in~$L^{q\kappa}$.
The relation between the exponents is forced by scaling invariance, and the lower bound on~$\theta$ by high-frequency oscillations.
On bounded intervals, the same estimate holds when the derivatives up to order $m-1$ vanish at one endpoint, or up to a lower-order correction term.

As an example, taking $\kappa = 2$, $(k_1,k_2)=(0,1)$, $(j,m)=(1,3)$ and $(p,q,r)=(5,2,\infty)$ gives $\theta=1/5$ and recovers exactly \eqref{eq:INT-P2Q}.
Increasing $\kappa$ yields funny-looking inequalities such as:
\begin{equation*}
	\norm{\varphi''}_{L^{12}}^{12} \lesssim \norm{\varphi'''}_{L^\infty}^6 \norm{\varphi \varphi' \varphi''}_{L^2}^2.
\end{equation*}

\bigskip

The proof is self-contained and inspired by Nirenberg's historical one, as rewritten recently in~\cite{FiorenzaFormicaRoskovec2021}.
First, I prove an additive version of the estimate on a fixed interval.
Second, using a Besicovitch argument, I find a covering of the full line by intervals on which the two terms of the additive estimate are of the same order.
Finally, I sum the contributions.

\bigskip

In \M{P2Q}, to study the quartic brackets, we only need the case $\kappa = 2$ above.
But it is clear that we could use \cref{thm:interpolation} to prove similar sharp results concerning obstructions to controllability caused by brackets of the form:
\begin{equation*}
	\bb = \ad_{M_r}^{2 m_r} \dotsb \ad_{M_0}^{2 m_0}(X_0)
	\quad \text{for which} \quad
	\xi_\bb(t,u) \propto \norm{u_{r+1}^{m_r} \dotsb u_1^{m_0}}_{L^2}^2.
\end{equation*}

In \M{INT}, I also mention possible applications of \cref{thm:interpolation} to the analysis of PDEs.

\funnysubsection{When interpolation fails}{Honey, I Shrunk the System}
\label{sec:embedded}

For small-state-STLC (equivalently, $m=-1$), estimate \eqref{eq:coerc-interp} may fail for all $M$, depending on the bad bracket $\bb$.
When this happens, we must deal differently with the truncation remainder $\|u_1\|_{L^{M+1}}^{M+1}$ of \eqref{eq:x=ZMf0-bis}.
The reduction used below eliminates this remainder at the cost of including all brackets with sufficiently large $n_1$ in the neutralizing set $\mathcal{N}$.

\bigskip

For example, for $\bb=W_2$, take $u_1(t) = \varepsilon \sin(2 \pi n t)$.
Then $\norm{u_1}_{L^\infty} = \varepsilon$, $\norm{u_1}_{L^{M+1}} \simeq \varepsilon$, but $\xi_{W_2}=\frac12\int_0^T u_2^2 = \mathcal{O}(\varepsilon^2 n^{-2})$ as $n \to \infty$, so that \eqref{eq:coerc-interp} cannot hold.

\paragraph{Semi-nilpotent systems.}
The remainder $\|u_1\|_{L^{M+1}}^{M+1}$ of \eqref{eq:x=ZMf0-bis} accounts for the terms $\eta_b(t,u)f_b(0)$ with $n_1(b)>M$, which we dropped from the full expansion.
Suppose momentarily that these terms vanish, i.e.\ that $f_b(0) = 0$ for all $b\in\Br(X)$ with $n_1(b) > M$.
We say that $f_1$ is \emph{semi-nilpotent of index $M+1$ at $0$ with respect to~$f_0$}.
We proved in~\M{P1} that, for such analytic vector fields,
\begin{equation}
	\label{eq:x=exactZM}
	x(t;u)=e^{\mathcal{Z}_M(t,f,u)}(0)
	=\mathcal{Z}_M(t,f,u)(0)+\mathcal{O}\left(\|u_1\|_{L^\infty}|x(t;u)|\right),
\end{equation}
where the first equality is exact, and the error comes from linearizing the time-one flow.

\paragraph{Shrinking the system.}
Of course, our system has no reason to be semi-nilpotent.
Assume that $\bb \notin K_f + \vect \mathcal{N}$ (equivalently, $f_\bb(0) \notin \mathcal{N}(f)(0)$).
We want to prove that system~\eqref{eq:syst} is \emph{not} STLC.
The idea is to look for a function $y=\lambda(x)$ of the state which evolves as an autonomous semi-nilpotent control system $\dot y=g_0(y)+ug_1(y)$.
If $\lambda$ is open, then, if $x$ could reach all small targets, so could $y$.
Hence it suffices to prove that $y$ is not STLC, using \eqref{eq:x=exactZM} for $g$.

Such a \emph{sub-system} is easy to build from the kernels.
Choose a Lie subalgebra $K\supset K_f$ containing all brackets with $n_1 > M$.
The realization theory of \cref{sec:realization} provides an analytic system with $K_g=K$, which is thus semi-nilpotent of index $M+1$.
Since $K_f\subset K_g$, \cref{prop:krener} provides an analytic submersion (hence open) $\lambda$ with $\lambda(0)=0$ and $y(t;u)=\lambda(x(t;u))$.
The only constraint is that the obstruction must survive this shrinking, i.e.\ that $\bb \notin K_g + \vect \mathcal{N}$.

\paragraph{Semi-nilpotent sub-systems \M{P2}.}
Assume that $f_{W_k}(0) \notin S_{\N^* \setminus \{ 2 \}}(f)(0)$.
Since $W_k$ has $n_1=2$, we apply the strategy above with $M=2$.
We take $K=K_f+I$, where $I$ is spanned by the brackets with $n_1\geq3$.
Since $n_1$ adds up under brackets, $I$ is an ideal, so~$K$ is a Lie subalgebra, and the resulting system $g$ is semi-nilpotent of index $3$.

The obstruction survives the shrinking.
Indeed, $I$ only contains brackets with $n_1\neq2$, so $K+\vect\{b\mid n_1(b)\neq2\}=K_f+\vect\{b\mid n_1(b)\neq2\}$, which still does not contain $W_k$.

We may now apply \eqref{eq:x=exactZM} to $y$ with $M=2$.
Its error term involves $\|u_1\|_{L^\infty}$, which is small precisely under $W^{-1,\infty}$-STLC.
The projection, algebraic and closed-loop steps of \cref{sec:proof-drift} then give $\mathbb{P}y\ge(1-\varepsilon)\xi_{W_k}-\varepsilon|y|$, without any interpolation step.
Hence $y$, and therefore $x$, is not $W^{-1,\infty}$-STLC, which proves the $m=-1$ case of \cref{thm:P2-Wk}.

\paragraph{Canonical sub-systems \M{ODD}.}
In the setting of \cref{thm:necessary-all}, one can shrink much further: instead of forgetting only the brackets with large $n_1$, we forget every bracket except those needed to build $\bb$, namely $H:=\Fac^*(\bb)$.
Since $H$ is factor-stable, by \cref{lem:comp-fac-subalg}, $K_H:=\vect(\B\setminus H)$ is a Lie subalgebra.
Its realization is explicit: it is the \emph{canonical system} $\Sigma_H$ of dimension $|H|$, defined by the recursive formula \eqref{eq:xi-factorization}, whose state is exactly $(\xi_a(t,u))_{a\in H}$.
For instance, for $H=\{M_0,M_1,W_2\}$, the system is $\dot y_1=u$, $\dot y_2=y_1$, $\dot y_3=\frac12y_2^2$.
Since the state is explicit, no expansion is needed.

To prove \cref{thm:necessary-all} by contraposition, assume \eqref{eq:necessary-no-other} and that $f_\bb(0) \notin\vect\{f_a(0)\mid a\in\B_\good\}$.
Under these assumptions, the algebraic \emph{observability} argument of \M{ODD} proves that $K_f \subset K_H$, so $\Sigma_H$ is a sub-system of ours.
By \cref{lem:xi-bad>=0}, $y_\bb(t;u)=\xi_\bb(t,u)\ge0$.
Thus neither $\Sigma_H$ nor our original system is small-state-STLC.

\clearpage

\sectionwithpapers{Proving sufficient conditions}{P2Q,ODD,SPL}
\label{sec:sufficient}

To prove a sufficient condition, we must construct controls which move the state in all directions around the equilibrium.
The expansions of \cref{sec:computing-state} suggest looking for brackets whose coordinates can take either sign, and requiring the remaining brackets to be compensated by these controllable directions.

This question has a long history, which \M{P2Q} and \M{ODD} build upon.
We first recall the main mechanisms behind the classical sufficient conditions, before describing what we added.
We assume that the Lie algebra rank condition $\Lie(f_0,f_1)(0)=\R^d$ holds.

\subsection{Input symmetries and dilations}
\label{sec:basic-symmetries}

Historically, the first sufficient conditions were obtained by computing the effect of basic transformations of the controls (``input symmetries'' or  ``input dilations'') on the final state.
We recall the notation \eqref{eq:S_I} for $S_I$.

\subsubsection{Kalman's condition}
\label{sec:kalman}

Let us return to this basic sufficient condition, already mentioned in \cref{sec:intro-setting}.
One considers the linearized system at the origin: $\dot{x} = (D f_0(0)) x + u(t) f_1(0)$.
This system is of the form $\dot{x} = A x + b u$ with $A = (Df_0(0)) \in \mathcal{M}_{d\times d}(\R)$ and $b = f_1(0) \in \R^d$.
It is thus controllable if and only if the pair $(A,b)$ satisfies Kalman's rank condition \cite{Kalman1960}:
\begin{equation}
	\label{eq:kalman}
	\vect \{ A^k b \mid 0 \le k \}
	= \vect \{ A^k b \mid 0 \le k \le d-1 \}
	= \R^d,
\end{equation}
where the first equality is just the Cayley--Hamilton theorem.
Since $f_0(0) = 0$, one checks that $A^k b = (-1)^k \ad_{f_0}^k(f_1)(0) = f_{M_k}(0)$ for the bracket $M_k$ of \eqref{eq:Mnu-Wk}.
Hence \eqref{eq:kalman} can equivalently be stated as:
\begin{equation}
	\label{eq:S1=Rd}
	S_1(f)(0) = \R^d.
\end{equation}
Using an inverse function theorem for the endpoint map, one obtains the following classical result (see e.g.\ \cite[Theorem 3]{Markus1965} for a historical version, or \M{JDE} for the smooth-STLC).

\begin{theorem}
	\label{thm:S1}
	If \eqref{eq:S1=Rd} holds, then \eqref{eq:syst} is smoothly-STLC.
\end{theorem}

\begin{example}
    The following system is smoothly-STLC:
    \begin{equation*}
        \begin{cases}
            \dot{x}_1 = u \\
            \dot{x}_2 = x_1 + x_3^2 \\
            \dot{x}_3 = x_2 + x_1^3.
        \end{cases}
    \end{equation*}
    Indeed, one checks that $f_{M_k}(0) = e_{k+1}$ for $k = 0, 1, 2$ (the linearized system is the canonical integrator $\dot{x}_1 = u$, $\dot{x}_2 = x_1$, $\dot{x}_3 = x_2$) so that $S_1(f)(0) = \R^3$ and \cref{thm:S1} applies.
\end{example}

One can understand and prove this result from our expansion of the state of \cref{sec:compute-origin}.
Take $M = 1$ in \cref{thm:x=ZMf0} and a control $\varepsilon \bar{u}$ for some fixed  $\bar{u} \in L^1(0,T)$ and $0 <\varepsilon \ll 1$.
Then \eqref{eq:x=ZM0} and \eqref{eq:ZMf0} entail
\begin{equation*}
	\begin{split}
		x(T;\varepsilon \bar{u}) 
		& = \sum_{n_1(b) = 1} \eta_b(T,\varepsilon \bar{u}) f_b(0) +  \mathcal{O}(\varepsilon^2) \\
		& = \varepsilon \sum_{k \ge 0} \frac{1}{k!} \int_0^T (T-t)^k \bar{u}(t)\dd t \cdot A^k b +  \mathcal{O}(\varepsilon^2),
	\end{split}
\end{equation*}
where we used that the only brackets with $n_1(b) = 1$ are the $(M_k)_{k \ge 0}$, that for these brackets $\eta_{M_k}(T,\varepsilon \bar{u}) = \varepsilon \eta_{M_k}(T,\bar{u}) = \varepsilon \xi_{M_k}(T,\bar{u}) = \varepsilon \bar{u}_{k+1}(T)$ by \eqref{eq:xi-Mnu-Wk}, and $f_{M_k}(0) = A^k b$.
If these vectors span $\R^d$, it then suffices to choose $\bar{u}$ satisfying a finite moment problem to achieve the desired motion, up to a small error, and conclude with a fixed-point argument.

\subsubsection{Hermes' condition}

A key feature of the linearized system is that replacing $u$ with $-u$ changes $x(T)$ to $-x(T)$.
This symmetry extends to all terms of odd degree with respect to the control.
For any $b \in \B$ with $n_1(b)$ odd, one has $\eta_b(T,-u) = - \eta_b(T,u)$.
It motivates the following condition, due to Hermes \cite{Hermes1982} and also proved by Sussmann in \cite[Thm.~2.1]{Sussmann1983}.

\begin{theorem}
    \label{thm:Hermes}
    Assume that, for every $k\geq1$,
    \begin{equation}
    	\label{eq:Hermes}
        S_{2k}(f)(0)\subset S_{\intset{1,2k-1}}(f)(0).
    \end{equation}
    Then \eqref{eq:syst} is smoothly-STLC.
\end{theorem}

The historical statement gives $L^\infty$-STLC, but one can enhance it to obtain smooth-STLC by adding integrators, as discussed in \cref{sec:intro-comments}.
A particularly simple situation occurs when $f_0$ is odd and $f_1$ is even (for instance $f_1\equiv e_1$). 
Then every bracket $f_b$ with $n_1(b)$ even is an odd vector field, hence $f_b(0)=0$.
Hence \eqref{eq:Hermes} is automatically satisfied.
Such systems are thus smoothly-STLC if and only if they satisfy the Lie algebra rank condition \eqref{eq:intro-LARC}.
This particular case goes back to Brunovský \cite{Brunovsky1976}.

\begin{example}
    The following system (from \cite[Example 3.2]{Hermes1982}) is smoothly-STLC:
    \begin{equation*}
        \begin{cases}
            \dot{x}_1 = u \\
            \dot{x}_2 = x_1^3 \\
            \dot{x}_3 = x_2 + x_1^4.
        \end{cases}
    \end{equation*}
    Indeed, $S_1(f)(0) = \R e_1$, $S_{2}(f)(0) = \{ 0 \}$ and $S_3(f)(0) = \R e_2 + \R e_3$ (since $f_P(0) = 6 e_2$ and $f_{(P,X_0)}(0) = 6 e_3$ for $P = \ad_{X_1}^3(X_0)$).
    So \cref{thm:Hermes} applies.
    
    The quartic term $x_1^4$, related to $\ad_{X_1}^4(X_0)$, is compensated by the cubic one.
\end{example}

For the proof, choose $M$ large enough such that $S_{\intset{1,M}}(f)(0) = \R^d$.
Apply \cref{thm:x=ZMf0} with a control $\varepsilon \bar{u}$ for some fixed $\bar{u} \in L^1(0,T)$ and $0 <\varepsilon \ll 1$.
Then \eqref{eq:x=ZM0} and \eqref{eq:ZMf0} entail
\begin{equation*}
	x(T;\varepsilon \bar{u}) 
	= \sum_{k=1}^{M} \varepsilon^k \sum_{n_1(b) = k} \eta_b(T, \bar{u}) f_b(0) + \mathcal{O}(\varepsilon^{M+1}) + o(|x(T;\varepsilon  \bar{u})|).
\end{equation*}
In this expansion, the terms with $k$ odd are associated with coordinates $\eta_b(T,\bar{u})$ for which we can prove that we can steer them simultaneously arbitrarily (no sign-constraint).
The terms with $k$ even may have sign-definite coordinates, but by the assumption \eqref{eq:Hermes}, they can be absorbed as lower-order terms with respect to the first family.
One concludes again using a fixed-point argument, or the \emph{tangent vectors} method  (see \cite{Frankowska1986,Kawski1987_Survey}).

\subsubsection{Sussmann's condition}

Stefani gave in \cite{Stefani1985} an example of a system whose controllability relies on the use of a bracket with $n_1 = 4$ and $n_0 = 2$ (so considered as bad by Hermes' condition).
Sussmann understood that Stefani's observation could be generalized to all brackets having even length $\abs{b} = n_0(b) + n_1(b)$.
The key mechanism is that, setting $\check{u}(t) := u(T-t)$, one can prove using the symmetries of the Chen series that the coordinates of the first kind\footnote{Using the inductive formula \eqref{eq:xi-factorization}, one can also prove that $\xi_b(T,\check{u}) = (-1)^{\abs{b}-1} \xi_b(T,u)$, for controls $u$ such that $\xi_a(T,u) = 0$ for all $a \in \Fac^*(b) \setminus \{b\}$, the set of iterated factors of $b$.} of \cref{sec:compute-4} satisfy $\zeta_b(T,\check{u}) = (-1)^{\abs{b}-1} \zeta_b(T,u)$.
Similarly to the fact that $u \mapsto -u$ changed the sign of the coordinates of the brackets with \emph{odd} $n_1(b)$, time reversal $u \mapsto \check{u}$ changes the sign of those with \emph{even} total length $\abs{b}$.

Sussmann used this property, and the dilations already mentioned in \cref{ex:W2}, to prove the following result (see \cite[Theorem 7.3]{Sussmann1987} or \cite[Theorem 3.29]{Coron2007}).

\begin{theorem}[Sussmann's $\mathcal{S}(\theta)$ condition]
    \label{thm:Stheta}
    Let $\theta\in[0,1]$ and set $\omega_\theta(b):=n_1(b)+\theta n_0(b)$.
    Assume that, for every $b\in\Br(X)$ with $n_1(b)$ even and $n_0(b)$ odd,
    \begin{equation}
        \label{eq:Stheta}
        f_b(0)\in\vect\{f_a(0)\mid a\in\Br(X),\ \omega_\theta(a)<\omega_\theta(b)\}.
    \end{equation}
    Then \eqref{eq:syst} is $W^{\lfloor1/\theta\rfloor-1,\infty}_0$-STLC.
    When $\theta=0$, it is smoothly-STLC.
\end{theorem}

This condition considers all brackets with $n_1(b)$ even and $n_0(b)$ odd to be bad, and requires them to be compensated by brackets of lower \emph{weight} $\omega_\theta$.
To understand this weight, take a smooth control $u$ supported in $(0,1)$ and set
\begin{equation*}
    u^\varepsilon(t):=\varepsilon^{1-\theta}u(t/\varepsilon^\theta),
    \qquad \text{so that} \qquad
    \eta_b(\varepsilon^\theta,u^\varepsilon)
    =\varepsilon^{\omega_\theta(b)}\eta_b(1,u).
\end{equation*}
A smaller weight gives a larger motion as $\varepsilon\to0$.
Thus \eqref{eq:Stheta} requires the potentially obstructing terms to act in directions which can be controlled more strongly.
Moreover, for $m\geq0$,
\begin{equation*}
    \|u^\varepsilon\|_{W^{m,\infty}}
    \lesssim\varepsilon^{1-(m+1)\theta}\|u\|_{W^{m,\infty}}.
\end{equation*}
This explains the link between admissible weights and control regularity.

Coming back to \cref{ex:W2}, the competition is between $P=\ad_{X_1}^3(X_0)$ and $W_2$, and
$\omega_\theta(P)<\omega_\theta(W_2)$ precisely when $\theta>1/2$.
This recovers the possibility of $L^\infty$-STLC despite the obstruction in $W^{1,\infty}_0$.

\bigskip 

In Sussmann's condition, reversibility of the coordinates is governed by two elementary parities: odd control degree \(n_1(b)\) is reversed by \(u\mapsto -u\), while even total length \(|b|\) is reversed by time reversal. 
Thus only brackets with \(n_1(b)\) even and \(n_0(b)\) odd remain to be compensated.
Deciding whether such brackets are genuinely good or bad requires looking at their internal structure.

\subsection{Good quartic brackets}
\label{sec:suff4}

By the linear test, all brackets with $n_1 = 1$ are good.
By the quadratic obstructions of \cref{thm:P2-Wk}, all brackets with $n_1 = 2$ are bad.
By the Hermes condition, all brackets with $n_1 = 3$ are good.
Thus, in the Taylor expansion of $x(T;u)$ with respect to $u$, the first class of brackets for which a detailed classification was interesting and missing was $n_1 = 4$.
Classifying such ``quartic'' brackets was the main goal of \M{P2Q}.

\paragraph{Early examples.}
Some good brackets with $n_1 = 4$ and $n_0$ odd had already been identified.
Two particularly instructive examples are given in the work of Hermes and Kawski \cite[Example~2.3]{HermesKawski1987}, and in Kawski's work \cite{Kawski1987_Necessary}:
\begin{equation}
    \label{eq:quartic-precursors}
    \begin{array}{ll}
    \displaystyle
    \left\{\begin{aligned}
        \dot x_1&=u\\
        \dot x_2&=x_1\\
        \dot x_3&=x_1^3x_2\\
        \dot x_4&=x_3
    \end{aligned}\right.
    &\qquad\qquad \displaystyle
    \left\{\begin{aligned}
        \dot x_1&=u\\
        \dot x_2&=x_1\\
        \dot x_3&=x_2\\
        \dot x_4&=x_1^3x_3
    \end{aligned}\right.
    \end{array}
\end{equation}
We use the notation $Q_{1,1,2} := \ad_{M_1} \ad_{X_1}^3(X_0)$ and $Q_{1,1,3} := \ad_{M_2} \ad_{X_1}^3(X_0)$ (see \eqref{eq:Qjkl} for the general formula).
In the first system, the direction $f_{Q_{1,1,2}}(0)=6e_3$ comes from Stefani's example \cite{Stefani1985}; the drift transports it to $f_{(Q_{1,1,2},X_0)}(0)=6e_4$.
Bianchini--Stefani and Hermes--Kawski incorporated such propagation into their sufficient conditions \cite{BianchiniStefani1986,HermesKawski1987}.
In the second system, $f_{Q_{1,1,3}}(0)=6e_4$ supplies the new direction itself.
Both final brackets have type $(n_1,n_0)=(4,3)$ and are uncompensated, so no $\mathcal S(\theta)$ condition applies.
Nevertheless, both systems are smoothly-STLC.

\paragraph{A list of good quartic brackets.}
Our aim in \M{P2Q} was to replace such examples by a complete quartic list of good brackets\textsuperscript{\ref{foot:good}}.
Choose a factor-parity Hall set $\B$ with $X_0$ maximal and satisfying~\eqref{eq:good-degree-order} and set $\B_4 := \{ b\in \B \mid n_1(b)=4\}$.
Define
\begin{equation}
    \label{eq:Qjkl}
    Q_{j,k,\ell}:=\ad_{M_{\ell-1}}\ad_{M_{k-1}}\ad_{M_{j-1}}^2(X_0)
    \qquad \text{for} \qquad 
    1\leq j\leq k\leq\ell.
\end{equation}
Recalling the factor-parity rule \eqref{eq:factor-parity}, $Q_{j,k,\ell}$ is bad if and only if $k = \ell$.

Since $X_0$ is maximal in $\B$, given any $b \in \B_\good$, $(b,X_0) = \ad^1_b(X_0) \in \B$ is also good since its good factor $b$ has odd multiplicity one.
We can iterate this operation $\nu$ times and we denote the resulting bracket by $\underline{\ad}_{X_0}^\nu(b) = (\dotsb(b,X_0), \dotsc, X_0)$.

The good quartic family is exactly
\begin{equation}
	\label{eq:B4good}
    \B_{4,\good} := \Big\{ \underline{\ad}_{X_0}^\nu(Q_{j,k,\ell}) \enskip \mid \enskip 1\leq j\leq k<\ell,\enskip \nu\geq0\Big\}.
\end{equation}
The associated coordinates of the second kind are, up to numerical constants, and denoting by $u_j$ the $j$-th primitive of $u$,
\begin{equation}
	\label{eq:xi-quartic}
    \xi_{\underline{\ad}_{X_0}^\nu(Q_{j,k,\ell})}(T,u)
    \propto \int_0^T (T-t)^\nu u_j^2(t) u_k(t) u_\ell(t) \dd t.
\end{equation}
When $k=\ell$, these are nonnegative, and give rise to the quartic obstructions of \cref{sec:obs-results}.
When $k<\ell$, they can take either sign, even when neither elementary input symmetry changes it.
We proved the stronger statement below.

\begin{theorem}
    \label{thm:suff4}
    Assume that $S_{\intset{1,4}}(f)(0)=\R^d$ and that
    \begin{align*}
        S_2(f)(0) & \subset S_1(f)(0), \\
        \B_{4,\bad}(f)(0) & \subset S_{\intset{1,3}}(f)(0).
    \end{align*}
    Then \eqref{eq:syst} is smoothly-STLC.
\end{theorem}

Compared with $\mathcal S(0)$, the gain is that all the brackets in $\B_{4,\good}$ may now provide new directions, including those with $n_0$ odd.
The list $\B_{4,\bad} = \B_4 \setminus \B_{4,\good}$ of bad brackets to be compensated is smaller than Sussmann's list of brackets of type $(4,\textrm{odd})$.
In particular, \cref{thm:suff4} applies to both systems in \eqref{eq:quartic-precursors} and handles more generally arbitrarily many such quartic directions at once.

\paragraph{A few words on the proof.}
For $\nu = 0$, taking $u=D^r\varphi$, with $\varphi$ compactly supported and $r$ large enough, turns the quartic coordinates \eqref{eq:xi-quartic} into functionals
\begin{equation*}
    \mathcal Q_{J,K,L}(\varphi)
    :=\int_\R(D^J\varphi)^2D^K\varphi D^L\varphi,
    \qquad 0\leq L<K\leq J.
\end{equation*}
We show that, with carefully chosen oscillations, and superpositions thereof, we can find functions $\varphi^\pm$ such that $\mathcal{Q}_{J,K,L}(\varphi^\pm) = \pm 1$ and $\abs{\mathcal{Q}_{J',K',L'}(\varphi^\pm)} \ll 1$ for other tuples.

A nice consequence of this formulation is that, if $\varphi, \psi$ have disjoint support, then $\mathcal{Q}_{J,K,L}(\varphi + \psi) = \mathcal{Q}_{J,K,L}(\varphi) + \mathcal{Q}_{J,K,L}(\psi)$: concatenation of controls restores additivity in this nonlinear setting.

Combining these ideas, we construct controls $u^\pm$ such that $\xi_{\underline{\ad}_{X_0}^\nu(Q_{j,k,\ell})}(T,u^\pm) = \pm 1$ and $\xi_b(T,u^\pm) = 0$ for all other $b \in \B_1 \cup \B_3 \cup \B_{4,\good}$ (up to a given fixed length).

One can then conclude the proof using classical control theory arguments, such as the tangent vectors method (see \cite{Frankowska1986,Kawski1987_Survey}).

\paragraph{Minor brackets and indirect compensation.}
The exact list of quartic brackets of $\B$ depends on the exact order of the chosen factor-parity Hall set.
We give a full list in~\M{P2Q}.
As an example, let us focus on the 14 brackets of $\B_4$ having $n_0 = 5$. 
They contain:
\begin{itemize}
\item 6 good brackets of the form \eqref{eq:B4good};
\item 2 bad brackets $Q_{1,3,3}$ and $Q_{2,2,2}$ studied in \eqref{eq:qjkk};
\item 6 additional bad brackets belonging to $(\B_\bad,\B_\bad)$, which we call \emph{minor}, among which, for example, $\underline{\ad}_{X_0}^4( \ad_{X_1}^4(X_0) )$, or $\underline{\ad}_{X_0}^2 (\ad_{W_1}^2(X_0))$ or $\ad_{(W_1,X_0)}^2(X_0)$.
\end{itemize}
Minor brackets are bad, but don't directly give rise to obstructions.
Indeed, their compensation follows from other necessary conditions.
This \emph{indirect compensation} is an important part of the classification.
An example of a system involving a minor bracket is:
\begin{equation*}
	\begin{cases}
		\dot{x}_1 = u \\
		\dot{x}_2 = x_1^2 \\
		\dot{x}_3 = x_2^2.
	\end{cases}
\end{equation*}
There clearly is an obstruction along $e_3$ (corresponding to $\ad_{W_1}^2(X_0)$), but its presence implies the existence of an even stronger drift along $e_2$ (corresponding to $W_1 = \ad_{X_1}^2(X_0)$).

There are two elementary mechanisms.
First, since $f_0(0)=0$, any relation at the equilibrium propagates through the drift:
\begin{equation*}
    f_b(0)=\sum_a\alpha_a f_a(0)
    \quad\Longrightarrow\quad
    f_{(b,X_0)}(0)=Df_0(0)f_b(0)
    =\sum_a\alpha_a f_{(a,X_0)}(0).
\end{equation*}
Second, smooth-STLC requires $S_2(f)(0)\subset S_1(f)(0)$ by \cref{thm:JDE}.
Given $A,B\in S_2(X)$, choose $L_A,L_B\in S_1(X)$ with $f_{A-L_A}(0)=f_{B-L_B}(0)=0$.
The bracket of two vector fields vanishing at $0$ also vanishes there (recall \eqref{eq:fg=0->[f,g]=0}), so
\begin{equation*}
    f_{[A,B]}(0)
    =f_{[A,L_B]+[L_A,B]-[L_A,L_B]}(0)
    \in S_{\intset{1,3}}(f)(0).
\end{equation*}
Further bracketing with $X_0$ preserves this inclusion.

Thus, in the smooth-STLC setting, the necessary conditions automatically complete themselves on the minor brackets.
Together with the quartic obstructions, they imply
\begin{equation}
    \label{eq:quartic-classification-necessary}
    \forall b\in\B_2\cup \B_{4,\bad},\qquad
    f_b(0)\in\vect\{f_a(0)\mid
    a\in\B,\ 1\leq n_1(a)\leq4,\ a\neq b\}.
\end{equation}
Conversely, if these bad evaluations all vanish and the Lie algebra rank condition is achieved by degree four, \cref{thm:suff4} gives smooth-STLC.
This is the sense in which~\M{P2Q} classifies all brackets up to quartic order, answering the question raised by Kawski in \cite[Section~4]{Kawski1987_Survey}.
It is not a necessary and sufficient condition for a general system: \eqref{eq:quartic-classification-necessary} allows compensation by other bad quartic brackets, whereas \cref{thm:suff4} requires lower-degree compensation.
We return to this distinction in \cref{sec:classification-limits}.

\funnysubsection{A sufficient condition at every order}{The Parity Strikes Back}
\label{sec:sufficient-all-orders}

To prove that $Q_{1,1,3}$ is good, a key idea in Kawski's construction of \cite{Kawski1987_Necessary} was to \emph{repeat a control pattern}.
From this idea, Agrachev and Gamkrelidze developed a general theory of \emph{fast-switching variations} in \cite{AgrachevGamkrelidze1993_Semigroups}, subsequently refined by Krastanov in \cite{Krastanov2009}.
We build upon these ideas to control all good brackets of a factor-parity Hall set.

\paragraph{Our result.}

Our result can be seen as a recursive version of the previously mentioned constructions, which we encode in factor-parity Hall sets of \cref{sec:factor-parity}.
For instance, once the bracket $Q:=Q_{1,1,2}$ is known to be good, so is
\begin{equation*}
    b:=\ad_Q^3(X_0)
    \qquad \text{for which} \qquad
    \xi_b(T,u)=\frac16\int_0^T\xi_Q(t,u)^3\dd t.
\end{equation*}
This bracket has $(n_1,n_0)=(12,7)$, hence is even--odd in the original letters.
But it is cubic in the intermediate quantity $\xi_Q$.
The relevant oddness is visible only on its factors.
In \M{ODD}, we proved that this recursive rule gives a sufficient condition at every order.

\begin{theorem}
    \label{thm:suff-all}
    Let $\B=\B_\good\sqcup\B_\bad$ be a factor-parity Hall set, with $X_1$ good and $X_0$ bad.
    Assume \eqref{eq:intro-LARC} and that there exists $\theta\in(0,1)$ such that
    \begin{equation}
        \label{eq:comp-all}
        \forall b\in\B_\bad,\qquad
        f_b(0)\in\vect\{f_a(0)\mid a\in\B_\good,\;
        \omega_\theta(a)<\omega_\theta(b)\}.
    \end{equation}
    Then \eqref{eq:syst} is $L^\infty$-STLC.
    In particular, it suffices that $f_b(0)=0$ for every $b\in\B_\bad$.
\end{theorem}

The theorem also holds for several controls, taking all control letters good and replacing~$n_1$ by their total multiplicity in $\omega_\theta$.
The main ingredient is a simultaneous controllability result at the universal level: for every finite factor-stable $G\subset\B_\good$, the canonical system governing $(\xi_b)_{b\in G}$ is small-time globally controllable.

\paragraph{A glimpse of the proof: one induction step.}
The proof proceeds by induction on the factors.
Let us explain how to go from the controllability of $Q = Q_{1,1,2} = \ad_{M_1} \ad_{X_1}^3(X_0)$ to the one of $b = \ad_Q^3(X_0)$.
Consider the system $(x_1,x_2,y,z) := (\xi_{X_1},\xi_{M_1},\xi_Q,\xi_b)$, 
\begin{equation*}
    \dot{x}_1=u, \qquad \dot{x}_2=x_1, \qquad
    \dot{y}=\tfrac16 x_2 x_1^3, \qquad \dot{z}=\tfrac16 y^3.
\end{equation*}
Admit that the previous induction step provides controls $u^\pm\in L^\infty(0,1)$ driving $(x_1,x_2,y)$ from $0$ to $(0,0,\pm1)$.
The return of $(x_1,x_2)$ to $0$ makes successive increments of $y$ additive.
Concatenate $N$ copies of $u^+$ followed by $N$ copies of $u^-$ to obtain $U_N$.
At every integer time, $(x_1,x_2)=0$, while $y$ successively takes the values $0,1,\dots,N,N-1,\dots,0$.
Within each block, the increment of $y$ is bounded independently of $N$.
Thus, on $[0,2]$,
\begin{equation*}
    \begin{aligned}
        \frac{y(Nt,U_N)}{N}
        &= \min(t,2-t) +\mathcal O(N^{-1}),\\
        \frac{z(2N,U_N)}{N^4}
        &=\frac16\int_0^2\left(\frac{y(Nt,U_N)}{N}\right)^3\dd t
        =\frac1{12}+\mathcal O(N^{-1}).
    \end{aligned}
\end{equation*}
The first estimate is uniform in $t$.
After rescaling $Y_N(t)=y(Nt)/N$, $Z_N(t)=z(Nt)/N^4$, the trajectories converge to those of the reduced system 
\begin{equation*}
	\dot{Y} = v, \qquad \dot{Z} = \tfrac16 Y^3,
\end{equation*}
with a virtual control $v=+1$ on $[0,1]$ then $-1$ on $[1,2]$.
In fact, choosing a different concatenation of elementary block controls, we can approximate any virtual control $v$.
Thus the controllability of the initial system can be deduced from the controllability of the reduced one.
In this reduced system, the bracket $b = \ad_Q^3(X_0)$ along $\partial_z$ has been replaced by $\ad_{X_1}^3(X_0)$ along $\partial_Z$, which is much simpler.
We can use Sussmann's classical sufficient condition to prove that the reduced system is controllable.

The general proof treats several coordinates simultaneously and absorbs the approximation errors by a fixed-point argument.

\paragraph{Earlier works.}

Both Agrachev--Gamkrelidze's and Krastanov's constructions start from a family $\Pi \subset \mathcal{L}(X)$.
The main requirement for the set $\Pi$ is that $S_\bad \subset \Lie(\Pi)$ where $S_\bad := \{ b \in \Br(X) \mid n_1(b) \text{ is even and } n_0(b) \text{ is odd}\}$ is the set of Sussmann-bad brackets.
A typical procedure to construct such a $\Pi$ is to obtain it from~$X$ by iterated Lazard elimination of an initial segment $E$ of a Hall set $\B$.

They derive sufficient conditions for STLC based on the compensations of sets of bad brackets which we denote by $\mathrm{AG}_\bad(\Pi)$ and $\mathrm{K}_\bad(\Pi)$.
These lists of bad brackets involve parity arguments depending on the choice of $\Pi$.
They contain substantially fewer bad brackets than $S_\bad$, but still many more than typical factor-parity Hall sets; see \eqref{eq:many-bad}.

\paragraph{What is gained over these previous conditions?}
As in the quartic case, indirect compensation matters.
The bad brackets requiring a \emph{direct} condition are only
\begin{equation*}
    \B_\bad^{\mathrm{irr}}
    := \B_\bad \setminus (\B_\bad, \B_\bad)
    =\{b\in\B_\bad\mid\Fac(b)\subset\B_\good\}.
\end{equation*}
Since the system kernel $K_f$ is a Lie subalgebra, a lower-weight compensation of the irreducible bad brackets propagates to all bad brackets.

By \eqref{eq:factor-parity}, every irreducible bad bracket belongs to $S_\bad$.
Consequently, Sussmann's condition $\mathcal S(\theta)$ implies our \eqref{eq:comp-all} for the same $\theta\in(0,1)$.
There is also a precise comparison with the later criteria.
When $\Pi$ is obtained by successive Lazard eliminations, \M{ODD} proves
\begin{equation}
	\label{eq:many-bad}
    \B_\bad^{\mathrm{irr}}
    \subset\operatorname{K}_\bad(\Pi)
    \subset\operatorname{AG}_\bad(\Pi)
    \subset S_\bad.
\end{equation}
The recursive construction thus reduces the family to be compensated.
Note that \cite{AgrachevGamkrelidze1993_Semigroups,Krastanov2009} however also allow more general generating families and more general weights.

\paragraph{Complementarity with the obstructions.}
Together with \cref{thm:necessary-all}, \cref{thm:suff-all} classifies a full Hall set in the following sense:
\begin{enumerate}
\item if all bad evaluations vanish, the system is $L^\infty$-STLC;
\item if all but one vanish, and the remaining bad lies outside the span of the good ones, it is not $L^\infty$-STLC.
\end{enumerate}
Unlike the quartic result, there is no restriction on the degree in the controls, and several inputs are allowed.
The price on the necessary-condition side is the strong assumption on the other bad brackets.
The next example explains why they cannot simply be ignored.

\subsection{Bad-bad competitions}
\label{sec:classification-limits}

Factor-parity Hall sets provide bases of $\mathcal{L}(X)$ which are classified into good/bad brackets.
\cref{thm:necessary-all} shows that each bad bracket generates an obstruction to STLC.
Meanwhile, \cref{thm:suff-all} illustrates that the good brackets can be used simultaneously to prove STLC.
This classification is however not the end of the story.

\paragraph{An example.}
Kawski had already identified in \cite[Section 5]{Kawski1987_Survey} that competitions between bad brackets could restore controllability, and that the smallest length to observe scaling-invariant competitions was 9.
In \M{P2Q}, we studied the following example, involving a competition between two bad quartic brackets.
For $\lambda>0$, consider
\begin{equation}
    \label{eq:sufficient-magnitude}
    \begin{cases}
    	\dot{x}_1 = u \\
    	\dot{x}_2 = x_1 \\
    	\dot{x}_3 = x_2 \\
    	\dot{x}_4 = x_1^2 x_3^2 - \lambda x_2^4.
    \end{cases}
\end{equation}
The only nonzero Lie brackets at the origin are the three linear directions and
\begin{equation*}
    f_{Q_{1,3,3}}(0)=4e_4 
    \qquad \text{and}\qquad
    f_{Q_{2,2,2}}(0)=-24\lambda e_4.
\end{equation*}
Both quartic brackets are bad and have type $(4,5)$.
No time or amplitude dilation changes their relative strength.
We proved the following result.

\begin{proposition}
    \label{prop:sufficient-magnitude}
    There exists $\lambda^*>0$ such that \eqref{eq:sufficient-magnitude} is:
    \begin{itemize}
    \item smoothly-STLC for $\lambda>\lambda^*$,
    \item not small-state-STLC for $\lambda\leq\lambda^*$.
    \end{itemize}
\end{proposition}

The threshold is a functional quantity.
For a trajectory returning the first three coordinates to zero, write $\varphi=x_3$.
Then $\varphi'=x_2$, $\varphi''=x_1$, $u=\varphi'''$, and
\begin{equation*}
    x_4(T)=\int_0^T(\varphi\varphi'')^2
    -\lambda\int_0^T(\varphi')^4.
\end{equation*}
Accordingly,
\begin{equation*}
    \lambda^*
    :=\inf_{\substack{\varphi\in W^{3,1}_0(0,1)\\\varphi\neq0}}
    \frac{\int_0^1(\varphi\varphi'')^2}{\int_0^1(\varphi')^4}.
\end{equation*}
Straightforward arguments prove that $\lambda^*$ is a finite positive value, and that the system satisfies the claimed dichotomy.

\paragraph{What is missing.}
For all $\lambda>0$, the nonzero brackets, their good or bad status, and even their oriented directions are identical.
Only their \emph{magnitudes} change, yet the system passes from noncontrollability to smooth-STLC.
The missing information is thus the quantitative comparison of two functionals of equal homogeneity.
Our classifications identify elementary controllable directions and elementary obstructions, but do not remove the need to understand their competitions.

\subsection{Complex-valued controls}

As spoiled in \cref{sec:intro-examples}, and theorized in \cref{sec:obs-drift}, obstructions to local controllability stem from the presence of a sign-definite quantity.
This is a phenomenon related to real numbers, which entirely disappears over the complex field $\C$.

In \M{SPL}, motivated by applications to the design of splitting methods for evolution equations (see \cref{sec:applications}), we were led to consider the case of complex-valued controls $u(t) \in \C$ and complex-valued states $x(t) \in \C^d$, with an evolution driven by holomorphic vector fields.
The input symmetries then offer much more freedom: replacing $u$ by $iu$ reverses the sign of every quadratic coordinate, since $\xi_{W_k}(t,iu) = - \xi_{W_k}(t,u)$.
More generally, multiplying $u$ by a suitable root of unity reverses the sign of a coordinate which is homogeneous of even degree with respect to the control.

This heuristic can be pushed to a complete characterization of controllable systems.

\begin{theorem}
    \label{thm:spl-complex}
    Let $f_0, f_1$ be holomorphic vector fields in a neighborhood of $0$ in $\C^d$, with $f_0(0) = 0$.
    Then the system $\dot x = f_0(x) + u f_1(x)$ with complex-valued controls is small-state-STLC if and only if $\Lie_\C(f_0,f_1)(0) = \C^d$.
\end{theorem}

The necessity of the rank condition is classical.
Its sufficiency is in sharp contrast with the real-valued setting of \cref{sec:necessary}.
We obtained three different proofs of this result, including one based on Sussmann's general sufficient condition \cite{Sussmann1987}, enriched with the new symmetries which are possible over $\C$.

\begin{example}
	As in \cref{ex:W1}, consider the system
    \begin{equation*}
        \begin{cases}
            \dot{x}_1 = u, \\
            \dot{x}_2 = x_1^2.
        \end{cases}
    \end{equation*}
    For complex-valued controls and states, this system is STLC.
    Setting $u(t) = \lambda (T- 2t)$ gives $x_1(T;u) = 0$ and $x_2(T;u) = \tfrac{1}{30} \lambda^2 T^5$, so that choosing $\lambda \in i \R$ allows us to reach targets of the form $(0,-\delta)$, which was impossible over the reals.
\end{example}

\sectionwithpapers{Splitting evolution equations}{SPL}
\label{sec:applications}

In June 2022, while listening to a talk given by Fernando Casas at the \emph{Normal Forms and Splitting Methods} conference in Pornichet, I noticed similarities between the difficulties encountered in the design of splitting methods for evolution equations, and the obstructions to controllability.
It turns out that there are deep links between these two subjects, which we explored with Karine Beauchard and Adrien Busnot Laurent in \M{SPL}.

\subsection{Numerical splitting methods}
\label{sec:spl-context}

Some evolution equations (ODEs, spatial discretizations of PDEs, or PDEs) of the form
\begin{equation*}
\dot{x}=f_0(x)+f_1(x)
\end{equation*}
are expensive to integrate in their coupled form, although each of the two parts generates a flow (or, in the irreversible case, a semigroup) that can be computed efficiently.

\paragraph{Examples.}
A standard example is the Schrödinger equation
\begin{equation*}
i\dot\psi=(-\Delta+V)\psi.
\end{equation*}
The kinetic propagator is diagonal in Fourier variables, whereas the potential propagator is a pointwise multiplication in physical space. Their separate evolutions can therefore be computed using FFTs and diagonal operations, while the exponential of the discretized full operator is generally much more expensive to apply.

Reaction--diffusion equations
\begin{equation*}
\dot \phi=\Delta \phi +R(\phi)
\end{equation*}
provide another classical example: the reaction flow reduces to independent ODEs at each spatial point, while the diffusion flow is given by the heat semigroup.
The latter is intrinsically irreversible: in Fourier variables its multiplier is $e^{-t|k|^2}$, which is unbounded with respect to $k$ for negative~$t$, so that the backward heat equation is ill-posed.
Truncating to frequencies $|k|\le K$ restores boundedness only formally, with amplification factors of order $e^{|t|K^2}$ that make negative substeps numerically unusable.

\paragraph{Splitting methods.}
Splitting methods exploit this structure by approximating the flow of the sum $f_0+f_1$ by a composition of the separate flows
\begin{equation}
    \label{eq:spl-scheme}
    e^{T(f_0+f_1)}
    = e^{\beta_r T f_1} e^{\alpha_r T f_0} \dotsb
      e^{\beta_1 T f_1} e^{\alpha_1 T f_0}
    + \mathcal{O}(T^{N+1}).
\end{equation}
Such a scheme, described by the list of coefficients $(\alpha_j,\beta_j)$, is said to be of \emph{order $N$} when~\eqref{eq:spl-scheme} holds for all vector fields $f_0$ and $f_1$ in finite dimension.
For PDEs, these algebraic order conditions are still relevant, but turning them into actual error bounds for unbounded operators requires additional regularity of the solution, see e.g.~\cite{JahnkeLubich2000,HansenOstermann2009}.
This universality is what turns the search for schemes into a question about the free Lie algebra, exactly as in \cref{sec:Lie}.

The classical examples are the Lie--Trotter splitting of order $1$,
\begin{equation*}
	e^{T(f_0+f_1)} = e^{Tf_1} e^{Tf_0} + \mathcal{O}(T^2)
\end{equation*}
and the Strang splitting of order $2$,
\begin{equation*}
	e^{T(f_0+f_1)} = e^{\frac T2 f_0} e^{T f_1} e^{\frac T2 f_0} + \mathcal{O}(T^3).
\end{equation*}

\paragraph{Schemes with nonnegative $\alpha_j$.}
When $f_0$ generates \emph{irreversible} dynamics, typically a diffusion, its flow is only defined for positive times, and its discretizations become severely unstable for negative ones.
One must therefore impose $\alpha_j \ge 0$.
By contrast, $f_1$ typically models a potential or a reaction term, whose flow is usually reversible, so nothing forbids negative $\beta_j$.
It has long been known that a splitting scheme with coefficients in $(\R^+,\R)$ cannot exceed order~$2$, see \cite{BlanesCasas2005,Sheng1989}.
This barrier and the strategies designed to circumvent it, such as complex coefficients or commutator flows, have structured an abundant numerical literature over the last thirty years.

\funnysubsection{Splitting schemes as controlled ODEs}{Found in Translation}
\label{sec:spl-dictionary}

The starting point of \M{SPL} is the following correspondence with the control system \eqref{eq:syst}.

\begin{center}
\begingroup
\renewcommand{\arraystretch}{1.35}
\begin{tabular}{@{}p{0.37\linewidth}@{\qquad}p{0.55\linewidth}@{}}
\hline
\textbf{Splitting scheme} & \textbf{Controlled ODE $\dot x = f_0(x) + u f_1(x)$} \\
\hline
Flow $e^{\alpha_j T f_0}$, with $\alpha_j \ge 0$
& Zero control during a time interval of length $\alpha_j T$ \\
Flow $e^{\beta_j T f_1}$
& Impulse control of mass $\beta_j T$ at time $t_j$ \\
Splitting scheme
& Control $u_{\alpha,\beta} := \sum_j (\beta_j T) \delta_{t_j}$, with $t_j = \sum_{i \le j} \alpha_i T$ \\
Exact flow $e^{T(f_0+f_1)}$
& Constant control $\bar{u} \equiv 1$ on $[0,T]$ \\
\hline
\end{tabular}
\endgroup
\end{center}

A splitting scheme \emph{is} thus a trajectory of \eqref{eq:syst} associated with an impulsive control, and the flow one wishes to approximate is the trajectory associated with the constant control $\bar{u} \equiv 1$.
The constraint $\alpha_j \ge 0$ is exactly what makes this an admissible trajectory: time flows forward.
Since we are interested in schemes of positive order, we may assume from the outset the necessary consistency condition $\sum_j \alpha_j = 1$.
This condition is already forced at order one (use $f_1 = 0$ in \eqref{eq:spl-scheme}). 
Under this condition, both the reference $\bar{u}$ and the impulsive $u_{\alpha,\beta}$ are controls defined on $[0,T]$.

\begin{example}
    \label{ex:spl-trotter-strang}
    The Lie--Trotter scheme $e^{Tf_1}e^{Tf_0}$ has $\alpha_1 = \beta_1 = 1$.
    It corresponds to the control $u = T \delta_T$, i.e.\ one waits along $f_0$ during the whole interval, then fires a single impulse of mass $T$ at the final time.
    
    The Strang scheme $e^{\frac T2 f_0} e^{Tf_1} e^{\frac T2 f_0}$ has $(\alpha_1,\beta_1) = (\frac12,1)$ and $(\alpha_2,\beta_2) = (\frac12,0)$.
    It corresponds to $u = T \delta_{T/2}$, the same total mass, fired at mid-time.
\end{example}

\begin{remark}
    Impulsive controls are not in $L^1(0,T)$.
    This requires some care to define the associated solutions to \eqref{eq:syst}, but this difficulty can be handled in many standard ways.
    We use the convention that $x(t_j) = x(t_j^+) = e^{\beta_j T f_1} x(t_j^-)$.
\end{remark}

The universal propagator $y(T;u) \in \widehat{\mathcal{A}}(X)$ of \eqref{eq:x-formelle} makes the correspondence precise.
On the one hand, $y(T;\bar{u}) = \exp\bigl(T(X_0+X_1)\bigr)$.
On the other hand, for the impulsive control $u_{\alpha,\beta}$ of the table above, the propagator is the corresponding product of exponentials of $\alpha_j T  X_0$ and $\beta_j T X_1$.
Substituting $f_i$ for $X_i$, one obtains that the scheme is of order $N$ if and only if these two elements of $\widehat{\mathcal{A}}(X)$ coincide modulo terms of degree $> N$.
In particular, in any Hall set, we can express this equality using the coordinates of the second kind.

\begin{proposition}
	\label{prop:scheme-xi}
	Let $(\B,<)$ be a Hall set on $X$.
	A scheme $(\alpha,\beta)$ with $\alpha_j \ge 0$ and $\sum_j \alpha_j = 1$ is of order $N$ if and only if
	\begin{equation}
	    \label{eq:spl-order-conditions}
	    \xi_b(1,u_{\alpha,\beta}) = \xi_b(1,\bar{u})
	    \qquad \text{for all } b \in \B \text{ with } \abs{b} \le N.
	\end{equation}
\end{proposition}

In \eqref{eq:spl-order-conditions}, we express the equality for $T = 1$.
It is equivalent to the same equality for any $T > 0$ by the time dilation properties of the family $(\xi_b)_{b \in \B}$.
The order conditions can therefore be seen as an \emph{exact} controllability problem, where one must find an impulsive control attaining the same final state as the reference control $\bar{u} = 1$.

\begin{example}
	\label{ex:order3}
	Up to degree 3, using the notation $U(t) := \int_0^t u$ for the primitive of the control, the conditions are summarized in the following table:
	\begin{center}
	\begingroup
	\renewcommand{\arraystretch}{1.5}
	\begin{tabular}{@{}cc@{\hspace{4em}}c@{\hspace{4em}}c@{\hspace{4em}}c@{}}
	\hline
	$b$ & $\abs{b}$
	& $\xi_b(1,u)$ 
	& $\xi_b(1,u_{\alpha,\beta})$ 
	& $\xi_b(1,\bar u)$ \\
	\hline
	$X_0$ & 1
	& $\int_0^1 \dd t$ 
	& $\sum_j \alpha_j$ 
	& $1$ \\
	$X_1$ & 1
	& $U(1)$ 
	& $\sum_j \beta_j$ 
	& $1$ \\
	$M_1$ & 2
	& $\int_0^1 U(t) \dd t$ 
	& $\sum_j \beta_j (\sum_{i>j} \alpha_i)$ 
	& $\tfrac12$ \\
	$M_2$ & 3
	& $\int_0^1 (1-t) U(t) \dd t$ 
	& $\tfrac 12 \sum_j \beta_j (\sum_{i > j} \alpha_i)^2$ 
	& $\tfrac16$ \\
	$W_1$ & 3
	& $\tfrac 12 \int_0^1 (U(t))^2 \dd t$ 
	& $\tfrac 12 \sum_i \alpha_i (\sum_{j < i} \beta_j)^2$ 
	& $\tfrac16$ \\
	\hline
	\end{tabular}
	\endgroup
	\bigskip
	\end{center}
	The first row simply recalls the standing normalization $\sum_j\alpha_j=1$.
	The remaining first-order condition is $\sum_j\beta_j=1$.
	Both Lie--Trotter and Strang satisfy these conditions, but only Strang satisfies the second-order condition.
	Neither satisfies the third-order conditions. 
	Hence Lie--Trotter is of order exactly $1$, whereas Strang is of order exactly $2$.
\end{example}

\subsection{Existence, order barriers, and commutator flows}
\label{sec:splitting-results}

Using arguments from control theory and the correspondence above, we recovered multiple known results concerning splitting methods, as well as new ones, sometimes answering conjectures from the community.

\paragraph{Real coefficients: positivity imposes an order barrier.}

It has long been known that $(\R^+,\R)$ numerical schemes (i.e.\ those with $\alpha_j \ge 0$ and $\beta_j \in \R$ for all $j$) cannot exceed order $2$ (see \cite{BlanesCasas2005,Sheng1989}).
We claim that this \emph{order barrier} has the same root cause as Sussmann's first obstruction to controllability of \cite{Sussmann1983}: the bad bracket $W_1 = \ad_{X_1}^2(X_0)$.
Let us do the computation, which is elementary and enlightening.
Let $u$ be an impulsive control as in \cref{sec:spl-dictionary}, so that its primitive $U(t) = \int_0^t u$ is a step function.
Assume that~$U$ satisfies the order conditions of \cref{ex:order3} for $M_1$ and $M_2$.
Then
\begin{equation}
    \label{eq:spl-excess}
    \xi_{W_1}(1,u) - \xi_{W_1}(1,\bar{u}) 
    = \frac 12 \int_0^1 U^2(t) \dd t - \frac 16 = \frac 12 \norm{U(t) - t}_{L^2(0,1)}^2 > 0.
\end{equation}
The scheme therefore always \emph{overshoots} along the direction $f_{W_1}$, and it does so strictly, since a step function is never equal to the ramp $t \mapsto t$.

\paragraph{Commutator flows: lifting the barriers one by one.}

For some systems, it is possible to compute numerically the flow of a Lie bracket, for instance $e^{T f_{W_1}}$ (this typically occurs for Hamiltonian systems, in which the geometric structure makes this flow easy to integrate; see \cite{BlanesCasas2005}).
Numerical analysts had noticed that adding such flows to the scheme~\eqref{eq:spl-scheme} allows one to go beyond the order barriers imposed by $\alpha_j \ge 0$ when using only $f_0$ and $f_1$.
Iterating this principle, we obtain the following result.

\begin{theorem}
    \label{thm:spl-commutators}
    Let $N \geq 1$.
    Real schemes using, besides $+f_0$, the flows of
    \begin{equation*}
        \pm f_1, \ \pm f_{W_1}, \ \dotsc, \ \pm f_{W_{N-1}}
    \end{equation*}
    reach order $2N$, and this order is optimal, the next obstruction being carried by $W_N$.
\end{theorem}

This result proves a conjecture of Chin dating back to 2004, see \cite{Chin2004}, for which only the cases $N \le 3$ were known.
For $N = 1$, one recovers the barrier of the previous paragraph when using only $+ f_0$ and $\pm f_1$.
The case $N = 2$ shows that adding $\pm f_{W_1}$ to the scheme can overcome the order $2$ barrier.
For example, one can explicitly check as in  \cite{Chin1997} that:
\begin{equation*}
	e^{\frac T6 X_1} e^{\frac T2 X_0} e^{\frac T3 X_1} e^{-\frac{T^3}{72} W_1} e^{\frac T3 X_1} e^{\frac T2 X_0} e^{\frac T6 X_1} = e^{T(X_0+X_1)}+\mathcal{O}(T^5).
\end{equation*}

The family $(W_k)_{k \ge 1}$ is exactly the one which already governed the quadratic obstructions of \M{JDE} and \M{P2} recalled in \cref{sec:obs-results}.
Each $W_k$ carries one obstruction; adding its flow as a new input removes this one, and only this one.
Our knowledge of the obstructions to controllability therefore explains the order restrictions, and tells which flows should be added in order to lift them.

\paragraph{Complex coefficients: schemes of arbitrary order.}

To bypass the order barrier, numerical analysts came up with a surprising idea: allowing complex coefficients in \eqref{eq:spl-scheme}, even for initially real-valued problems.
For parabolic equations, this is natural, since the heat semigroup extends to complex times with positive real part.
They constructed schemes with coefficients in $(\C^+,\C^+)$ up to order $14$ in \cite{Castella09smw,HansenOstermann2009-Analytic}, and even $44$ in \cite{BlanesCasasChartierMurua2013}.
Whether $(\R^+,\C)$ schemes exist at every order was left open in \cite[Remark 2.7]{BlanesCasasChartierMurua2013}.

In \M{SPL}, we provided a positive answer to this question: $(\R^+,\C)$ splitting schemes exist at every order $N$.
Consider the system whose state is the family of the $\xi_b(t,u)$ for all $\abs{b} \le N$ with $b \neq X_0$.
One can show that this is a control-affine system satisfying the Lie algebra rank condition.
By \cref{thm:spl-complex}, it is STLC with $L^1$ complex-valued controls.
Using approximation arguments, one can in fact also use impulsive controls in this theorem.
By \cref{prop:scheme-xi}, this yields the existence of a scheme of order $N$.

For example, one can explicitly check as in  \cite{Castella09smw} that:
\begin{equation*}
	e^{a T X_1} e^{\frac T4 X_0} e^{b T X_1} e^{\frac T4 X_0} e^{c T X_1} e^{\frac T4 X_0} e^{b T X_1} e^{\frac T4 X_0} e^{a T X_1} = e^{T(X_0+X_1)} + \mathcal{O}(T^5)
\end{equation*}
where
\begin{equation*}
	a := \frac{3+i}{30}, \qquad
	b := \frac{4-2i}{15}, \qquad
	c := \frac{4+3i}{15},
\end{equation*}
which thus corresponds to an $(\R^+,\C^+)$ scheme of order $4$.

\appendix 

\section{Appendix}

\subsection{Another notion of good Lie brackets}
\label{sec:agrachev-good}

In this manuscript, a \emph{good bracket} is an element $b$ of a Hall set $\B$ for which we can find universal controls achieving the two-sided motions of the associated coordinates, with the goal of proving a sufficient condition for STLC (a local notion).
Conversely, a \emph{bad bracket} is one whose coordinate is sign-definite, leading to a necessary condition for STLC.

\bigskip

In \cite{Agrachev2024}, Agrachev uses the name ``good Lie bracket'' for a very different notion, related to a different question.
We study small motions from an equilibrium, in small time and with small controls.
He studies a global problem on the group of diffeomorphisms: which transformations can be approximated using unrestricted $L^1$ controls?

Under his global existence assumptions, a field $V\in\overline{\Lie(f_0,f_1)}$ is called
\emph{good} if, for every $T>0$, its entire flow map $e^{TV}$ is a $C^\infty$ limit of time-$T$ controlled flow maps.
Thus the same control must work simultaneously for all initial points, large movements are allowed, and the opposite field $-V$ need not be good.

His main result characterizes the \emph{universal} good combinations.
For a scalar-input, in the completed free Lie algebra,
\cite[Theorem~4]{Agrachev2024} gives
\begin{equation*}
    \mathcal G_{\mathrm A}
    =\overline{\operatorname{conv}
      \{e^{s\ad_{X_1}}X_0 \mid s\in\R\}}+\R X_1,
\end{equation*}
with coefficientwise closure.
Already at this universal level, $X_0$ is bad for us but Agrachev-good.
Conversely, $M_2=((X_1,X_0),X_0)$ is good for us, whereas even
$X_0+M_2\notin\mathcal G_{\mathrm A}$.

For concrete fields, the evaluation $b\mapsto f_b$ passes to a
quotient of the free Lie algebra.
Relations may then produce additional Agrachev-good fields
\cite[\S5]{Agrachev2024}.
\begin{itemize}
	\item Take $\dot{x}_1 = u$, $\dot{x}_2 = x_1 + x_1^2$.
	For us $M_1$ is good.
	But here, $f_{M_1}=[f_1,f_0]=(1+2x_1)\partial_{x_2}$ and is \emph{not} Agrachev-good.
	Indeed, from $x_1=-1$, its flow decreases
	$x_2$ by $T$, whereas every controlled trajectory satisfies
	$x_2(T)-x_2(0)\ge -T/4$.
	
	\item Take $\dot{x} = (1-\cos x) + u$.
	For us, $W_1$ is bad.
	But here, $f_{W_1}=[f_1,[f_1,f_0]]=\cos x \partial_x$.
	This field \emph{is} Agrachev-good for this system.
	Indeed, one can approximate its flow by setting $u = +\pi/\varepsilon$ on $[0,\varepsilon]$, $u = -1$ on $[\varepsilon,T-\varepsilon]$ and $u = - \pi/\varepsilon$ on $[T-\varepsilon,T]$.
	Up to an $\mathcal{O}(\varepsilon)$ error, this control achieves the flow of $-\cos(x+\pi) \partial_x = \cos(x) \partial_x$.
\end{itemize}

\subsection{Transferring results between Hall sets}
\label{app:Hall-transfer}

The obstruction results of \M{P2} and \M{P2Q} were proved using the specific Hall set $\B^\star$ (mentioned in \cref{sec:ex-Hall}), which is not a factor-parity Hall set.
In \cref{sec:obs-results}, we stated them in an arbitrary factor-parity Hall set.
To do this, it is not enough that the bad bracket belong to both bases: one must also identify the span of the neutralizing brackets.
The following observation provides this identification.
This property is specific to Hall bases (and is blatantly false for more general bases).

\begin{lemma}
    Let $\B,\B'$ be Hall sets and $b\in\B\cap\B'$.
    For every $z\in\mathcal{L}(X)$,
    \begin{equation}
    	\label{eq:BB'}
        \langle z,b\rangle_\B=\langle z,b\rangle_{\B'}.
    \end{equation}
\end{lemma}

\begin{proof}
    Endow $\mathcal{A}(X)$ with the scalar product for which words are orthonormal, and denote by $\shuff$ the shuffle product (the sum of all interleavings preserving the order within each word).
    For $b\in\B$, let $S_b$ be the element dual to $b$ in the Poincaré--Birkhoff--Witt (PBW) basis formed by decreasing products of Hall elements.
    The dual factorization formula (see \cite[Theorem 5.3]{Reutenauer1993}), recalled and proved with our convention in \M[Appendix B]{ODD}, reads
    \begin{equation*}
        S_b=\left(\frac{S_{a_1}^{\shuff m_1}}{m_1!}\shuff\dotsb\shuff
        \frac{S_{a_r}^{\shuff m_r}}{m_r!}\right)X_i
    \end{equation*}
    for the factorization \eqref{eq:b-factorization}, where the last product is concatenation.
    This recursion depends only on the tree $b$, so $S_b$ is the same in both bases.
    Since a Lie element expands only on the one-factor PBW monomials, $\langle z,b\rangle_\B=\langle z,S_b\rangle$, which proves the claim.
\end{proof}

Write $\ell_b(z)$ for this common coefficient of \eqref{eq:BB'}.
Identifying elements of $\Br(X)$ with their evaluation in $\mathcal{L}(X)$, for $I\subset\N$, let $S_I(X) := \vect\{ a \in\Br(X) \mid n_1(a)\in I\}$.
By homogeneity, for any $C\subset\B\cap\B'$,
\begin{equation}
    \label{eq:Hall-common-complement}
    \vect\{a\in\B\setminus C\mid n_1(a)\in I\}
    =S_I(X)\cap\bigcap_{b\in C}\ker\ell_b
    =\vect\{a\in\B'\setminus C\mid n_1(a)\in I\}.
\end{equation}
This equality holds in the free Lie algebra, hence also after applying $E_f$.
Moreover, \eqref{eq:xi-factorization} shows that the coordinates $\xi_b$ of common trees are identical.

Take $\B'=\B^\star$ and $\B$ factor-parity, and recall that $P=\ad_{X_1}^3(X_0)$.
The brackets $M_\nu$, $W_k$, $\ad_{X_1}^{2r}(X_0)$, $Q_{j,k,k}$ and $\ad_P^2(X_0)$ belong to both sets, as follows from the Hall axioms and \cref{ex:factor-parity-quadratic}.
Using $C=\{Q_{j,k,k}\}$ or $C=\{\ad_P^2(X_0)\}$ in \eqref{eq:Hall-common-complement} transfers the quartic and sextic neutralizing spaces, with the same cutoffs and optimality.
The additional hypothesis of \M{P2Q} when $k>2j+m$ transfers in the same way: it involves complete $n_1$-layers with only $M_{k-1}$ removed.
Finally, for the choice made in \cref{sec:suff4}, the common good family $\B_{4,\good}$ gives the same span of $\B_{4,\bad}$ by taking $I=\{4\}$ and $C=\B_{4,\good}$.
Thus the quartic sufficient condition also keeps exactly the same hypotheses.


\begingroup
  \renewcommand{\refname}{My references}

\endgroup

\begingroup
  \renewcommand{\refname}{Other references}
  \bibliographystyle{plain}
  \bibliography{control,hdr}
\endgroup

\end{document}